\documentclass[hidelinks,onefignum,onetabnum]{siamonline250211}
\usepackage{array}
\usepackage{derivative}
\usepackage{amsfonts}
\usepackage{mathtools}
\usepackage{scalerel}
\usepackage{thmtools}
\usepackage{microtype}
\usepackage{thm-restate}
\usepackage{algorithmic}
\usepackage{booktabs,array}
\usepackage{graphicx}
\usepackage{placeins}
\usepackage{tikz}

\usetikzlibrary{arrows.meta}
\graphicspath{{figures/}}
\newcommand{\Bullet}[1]{\textbf{(#1)}}

\renewcommand{\t}{{\protect \scaleobj{0.8}{\top}}}
\newcommand{\nnz}{\mathrm{nnz}}
\newcommand{\Diag}{\operatorname{Diag}}
\newcommand{\diagvec}{\operatorname{diag}}
\newcommand{\Eq}{\coloneqq}

\newenvironment{Proof}[1]
  {\def\CurrentProofLabel{#1}\begin{proof}[Proof of \Cref{#1}]\phantomsection\label{#1:proof}}
  {\end{proof}}

\newbool{STATING}
\newbool{NOLINK}
\boolfalse{STATING}
\boolfalse{NOLINK}

\newcommand{\ProofLink}[1]{%
  \ifbool{NOLINK}{}{%
    {\normalfont
    \ifbool{STATING}
      {\hyperref[#1:proof]{proof}}
      {(from \Cref{#1:section})}}}}

\boolfalse{STATING}

\newcommand{\otwo}{{\odot 2}}

\newcommand{\ratematrix}{\mathcal R}
\newcommand{\generator}{-\mathcal R^\top}
\newcommand{\fullspace}{\Omega}
\newcommand{\subnetwork}{\mathcal I}
\newcommand{\I}{\mathcal I}
\newcommand{\exitR}{-\ratematrix_{\subnetwork,\subnetwork^c}}
\newcommand{\truncR}{R}
\newcommand{\exittime}{\tau}
\newcommand{\occupation}{Z}
\newcommand{\expectation}{\mathbb E}
\newcommand{\hittingtime}{T}
\newcommand{\exittransform}{G}
\newcommand{\occupationtransform}{F}
\newcommand{\currentdistribution}{\rho}
\newcommand{\visitscore}{v}
\newcommand{\cutloss}{\ell}
\newcommand{\rawL}{\widehat L}
\newcommand{\rawU}{\widehat U}
\newcommand{\factorL}{L}
\newcommand{\factorU}{U}
\newcommand{\upchain}{X^U}
\newcommand{\downchain}{X^L}
\newcommand{\twochain}{X^{LU}}
\newcommand{\originalpath}{\Gamma}
\newcommand{\uppath}{\Gamma^U}
\newcommand{\downpath}{\Gamma^L}
\newcommand{\twopath}{\Gamma^{LU}}
\newcommand{\highestindex}{\ell_{\max}}
\newcommand{\upboundary}{P^U}
\newcommand{\downboundary}{P^L}

\theoremstyle{plain}
\theoremheaderfont{\normalfont\sffamily}
\theorembodyfont{\normalfont}
\theoremseparator{.}
\theoremsymbol{}
\renewtheorem{definition}{Definition}[section]

\usepackage{orcidlink}
\usepackage{enumitem}

\newcommand{\Nq}{N_q}
\newcommand{\Contour}{\mathcal{C}}

\newcommand{\J}{\mathcal K}

\newcommand{\OurTitle}{Subnetwork sweeping of continuous-time Markov chains}
\newif\ifincludesupplement
\includesupplementtrue
\ifincludesupplement
  \let\MainCref\cref
  \let\MainEqref\eqref
\else
\fi
\headers{Subnetwork Sweeping}{A. Dendukuri and M. Fornace}
\title{\OurTitle}
\author{Aditya Dendukuri\orcidlink{0000-0001-7350-868X}\thanks{Lawrence Berkeley National Laboratory and University of California, Santa Barbara}
\and Mark Fornace\orcidlink{0000-0002-5829-5839}\thanks{Lawrence Berkeley National Laboratory}}

\booltrue{STATING}

\ifpdf
\hypersetup{
pdftitle={\OurTitle}, pdfauthor={Aditya Dendukuri and Mark Fornace} }
\fi

\makeatletter
\renewcommand\tableofcontents{%
  \if@twocolumn
    \@restonecoltrue\onecolumn
  \else
    \@restonecolfalse
  \fi
  \par\addvspace{\@sectionspace}%
  {\color{header1}\reset@font\normalsize\HLtext\contentsname\@mypunct\par}%
  \@mkboth{\MakeUppercase\contentsname}{\MakeUppercase\contentsname}%
  \addvspace{\@sectionspace}%
  \@starttoc{toc}%
  \if@restonecol\twocolumn\fi
}
\makeatother

\makeatletter

\providecommand*\@dottedtocline[5]{%
  \ifnum #1>\c@tocdepth \else
    \vskip \z@ \@plus.2\p@
    {\leftskip #2\relax \rightskip \@tocrmarg \parfillskip -\rightskip
     \parindent #2\relax\@afterindenttrue
     \interlinepenalty\@M
     \leavevmode
     \@tempdima #3\relax
     \advance\leftskip \@tempdima \null\nobreak\hskip -\leftskip
     {\normalfont\normalsize #4}\nobreak
     \leaders\hbox{$\m@th
        \mkern \@dotsep mu\hbox{.}\mkern \@dotsep mu$}\hfill
     \nobreak
     \hb@xt@\@pnumwidth{\hfil\normalfont\normalsize #5}\par}%
  \fi}

\newcommand*\l@section{\@dottedtocline{1}{0em}{1.5em}}
\newcommand*\l@subsection{\@dottedtocline{2}{1.5em}{2.3em}}
\newcommand*\l@subsubsection{\@dottedtocline{3}{3.8em}{3.2em}}
\newcommand*\l@paragraph{\@dottedtocline{4}{7.0em}{4.1em}}
\newcommand*\l@subparagraph{\@dottedtocline{5}{10em}{5em}}

\makeatother

\begin{document}
%\tableofcontents
%\clearpage

\maketitle

\begin{abstract}
This paper presents subnetwork sweeping, a method to simulate stiff and metastable continuous-time Markov chains by sampling exact first exits from adaptively chosen subnetworks.
By integrating, or \emph{sweeping}, over the internal dynamics, we bypass long sequences of jumps without enumerating the full state space.
As in finite-state projection, calculation is local to a finite subset but relies purely on linear solves (rather than exponentiation) and yields subnetworks which naturally adapt to the probability flow.
Resolvent calculations neatly allow for reconstruction of time-dependent distributions via numerical Laplace inversion and composition.
For populations of many walkers, we develop an unpivoted LU factorization to sample a two-stage Markov chain in two passes through the factors, processing all walkers concurrently.
Finally, we derive a submodular residence-time loss to efficiently guide the choice of which states to remove.
We demonstrate the accuracy and scalability of our methods on a variety of stochastic reaction networks and master equations.
\end{abstract}

\begin{keywords}
continuous-time Markov chains, first-exit distributions, stochastic simulation, finite-state projection, sparse linear algebra, balayage
\end{keywords}

\begin{MSCcodes}
60J27, 65C05, 65C40, 65F50
\end{MSCcodes}

\section{Introduction}
\label{sec:introduction}
Continuous-time Markov chains (CTMCs) on discrete state spaces arise in stochastic reaction kinetics, kinetic Monte Carlo, and random walks on large graphs.
However, the two standard simulation paradigms can break down on large, multiscale systems.
Trajectory methods such as Gillespie's stochastic simulation algorithm (SSA)~\cite{Gillespie1977} are unbiased and avoid enumerating the state space, but a trajectory trapped in a metastable basin may execute prohibitively many internal jumps before escaping.
Conversely, directly integrating the Kolmogorov forward (master) equation \cite{Munsky2006} avoids sampling noise, but the reachable state space is often far too large to store or evolve without manual truncation.

We develop subnetwork sweeping to address both bottlenecks by sampling first exits from a sequence of finite, adaptively chosen subnetworks.
For each chosen subnetwork, sweeping reproduces the first-exit distribution of the original chain exactly, and the resulting estimators are asymptotically unbiased, so independent walker populations can be simulated in parallel and combined without coordination. 
% Furthermore, each sweep averages over the internal trajectories consistent with its first exit, which can reduce variance relative to SSA.
Algorithmically, the required calculations consist only of inverse and resolvent actions; thus dense, structured, and sparse linear-algebra methods apply directly, and resolvent evaluations at different shifts can be performed in parallel.
% The choice of subnetwork affects the cost of simulation. 
% For each chosen subnetwork, sweeping reproduces the first-exit distribution of the original chain exactly.

\subsection{Method overview}
\label{subsec:overview}

\begin{figure} %[!htbp]
\centering
\includegraphics[width=0.9\textwidth]{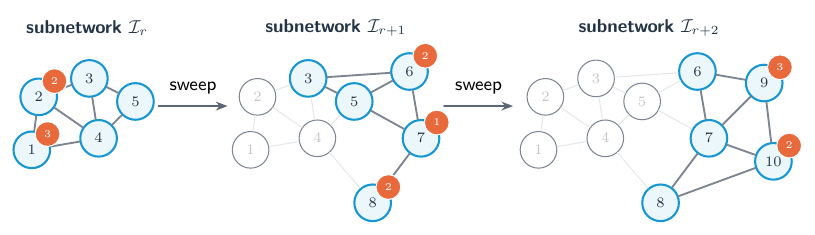}
\caption{Two iterations of subnetwork sweeping.
Blue nodes denote the active subnetwork, and orange markers show the walker population at each state.
Each sweep moves the walkers to the exterior of the subnetwork in one step according to the exact first-exit distribution of the process.
The next iteration adds the newly occupied exterior states and removes selected unoccupied states (gray).
} \vspace{-0.15in}
\label{fig:sweep-operator}
\end{figure}

At a high level, subnetwork sweeping advances a population of random walkers (individual trajectories) across the state space by repeating a simple iteration on an evolving active subnetwork (\cref{fig:sweep-operator}).
We initialize the subnetwork as a finite set of states containing the walkers' starting positions.
In a sweep, we solve local linear systems on the current subnetwork to jump every walker in a single step to the first state it visits outside the subnetwork, bypassing all intermediate transitions.
We then carry the subnetwork forward to the next sweep by adding the newly occupied states where the walkers landed and, if the subnetwork exceeds a prescribed size capacity, pruning the unoccupied states that contribute least to expected residence time.
We repeat this iteration until the stopping rule is satisfied.

On top of this basic skeleton, we develop three essential themes. 

\paragraph{Resolvent and Laplace time reconstruction}
Because each sweep integrates over internal transitions, recovering physical time requires tracking both when walkers reach a subnetwork and how long they spend inside it.
At zero Laplace shift, the local resolvent yields the conditional mean duration of each sweep, whose sum recovers exact expected hitting times (\cref{thm:mean-time-hitting}) and provides a fast first-moment clock for
trajectory ensembles.
To resolve full state distributions at a prescribed time without neglecting internal fluctuations, we compose conditional exit-time and occupation Laplace transforms across sweeps (\cref{thm:laplace-composition}) and invert the accumulated transform numerically along a complex contour.

\paragraph{LU chain sampling}
When walkers occupy only a few initial states, first-exit probabilities can be
computed with one linear solve per occupied state.
For populations spread across many states, we prove that the unpivoted LU factorization of the local rate matrix defines successive upward and downward Markov chains that sample the trajectory's peak index and last interior state (\cref{thm:factor-path-correspondence,thm:lu-factor-sampling}).
Merging walkers that reach the same state index allows two triangular passes to sweep the entire population in $O(\nnz(\factorL,\factorU))$ work independently of the number of occupied initial states, while reweighting the sampled factor paths estimates conditional Laplace transforms (\cref{prop:factor-path-transform}).

\paragraph{Linear algebra across computational regimes}
We show that the expected residence time lost when pruning unoccupied states is submodular and admits a rank-one single-state formula requiring only two linear solves and the inverse diagonal (\cref{lem:exact-cut-time,th:submodular}).
We tailor these solves and factorizations to three structural regimes: dense factorizations with low-rank updates when only a few states change between sweeps, level-ordered block-tridiagonal factorizations that reuse unchanged leading blocks, and sparse preconditioned Krylov solvers paired with a randomized inverse-diagonal estimator (\cref{prop:randomized-diagonal-main}).

% \subsection{Contributions}

% \begin{itemize}
% \item We compose Laplace transforms of the joint first-exit distributions across successive subnetworks to enable accurate reconstruction of time-dependent statistics.
% % This composition gives the distribution of physical time after the transitions inside each subnetwork have been removed.
% \item We prove that two chains obtained from an LU factorization sample the highest index and last interior state of the original stopped path.
% We use these chains to efficiently advance walker populations and compute resolvents.
% % Using these factors, we advance a population in two passes and avoid a separate triangular solution for every entrance state.
% \item We derive an exact submodular loss in expected residence time for selecting subnetworks.
% We develop a scalable randomized estimator for the diagonal of the relevant inverse.
% \item We give dense, block-tridiagonal, and sparse implementations that reuse computations when successive subnetworks overlap.
% \end{itemize}

\subsection{Related work}

Related methods fall broadly into three categories: accelerated trajectory simulation, finite-state projection of the forward equation, and algebraic state reduction in Markov chains.
In subnetwork sweeping, we bridge these perspectives by applying exact first-exit and state-reduction calculations iteratively across adaptive subnetworks.

\paragraph{Trajectory acceleration and first-passage sampling}
When trajectories are trapped in fast subscales, tau-leaping and partial-equilibrium methods accelerate simulation by approximating fast transitions~\cite{Gillespie2001,CAO20083472}, but rely on slowly varying propensities or clear separation of timescales.
To avoid approximation errors, exact first-passage and interface methods instead bypass step-by-step simulation using protective spatial domains~\cite{Oppelstrup2009}, short trajectories between milestone interfaces~\cite{BelloRivasElber2015}, or absorbing-chain reductions on local subspaces and trapping basins~\cite{Novotny1995,PuchalaFalkGarikipati2010}.
Similarly, kinetic path sampling uses iterative state elimination and backward randomization of transition counts to sample a trajectory's exit state and exit time from a basin~\cite{AthenesBulatov2014,SharpeWales2020}.
Instead of reducing a basin for a single trajectory or requiring predefined interfaces, our approach adapts the active subnetwork directly to a walker population using expected residence times and samples exact first exits across the ensemble.

\paragraph{Finite-state projection}
Operating on a finite active subnetwork connects our approach to finite-state projection (FSP), which restricts the forward equation to a finite subset~\cite{Munsky2006,MUNSKY2007818,Wolf2010,Dinh2016-me,CaoTerebusLiang2016,DendukuriChandrasekaranPetzold2026} and can be paired with fast--slow state aggregation~\cite{aggregation,peles}.
FSP methods typically evolve the truncated equation in time with matrix exponentials or Krylov subspaces~\cite{Sidje1998,Dinh2016-me}, enlarging the retained state set until the exiting probability mass is small~\cite[Theorem~2.2]{Munsky2006} or using growing truncations to bound exit and occupation measures~\cite{kuntz2010}.
In contrast, subnetwork sweeping carries the outgoing probability mass into subsequent subnetworks, yielding an $\ell_1$ bias in Laplace reconstruction that decays as the sweeping iteration is repeated. 
% For the mean Laplace reconstruction, the remaining $\ell_1$ bias equals the expected mass that has left the final sweep by the observation time (\cref{prop:laplace-reconstruction-bias}). 
% Continuing the sweep sequence can reduce this bias without increasing the subnetwork capacity.

\paragraph{Balayage, censored chains, and probabilistic factorizations}
In potential theory, mapping an interior distribution to its first-exit distribution on the exterior is known as \emph{balayage} (the adjoint of harmonic extension)~\cite{Norris1997}, which motivates our term \emph{subnetwork sweeping}.
Composing this boundary transfer with returns to the subnetwork eliminates the interior states by a Schur complement, defining stochastic complementation and the corresponding censored chain~\cite{Meyer1989}, where recent compression theory bounds the resulting perturbation of dynamical
    observables~\cite{Fornace2025}.
Performing the same elimination one state at a time yields algorithms for stationary distributions and waiting times~\cite{GrassmannTaksarHeyman1985,Sonin1999,TrygubenkoWales2006}, as well as triangular and RG factorizations with probabilistic interpretations~\cite{Heyman1995,Li2010}.
% Recent approximation theory for Markov-chain compression also quantifies how state reduction perturbs dynamical observables~\cite{Fornace2025}.
Uniquely, we use two passes through the unpivoted LU factors to sample first exits for an entire walker population, and compose local Laplace transforms across the sequence of adaptive subnetworks.

\section{Theory of the subnetwork sweep}
\label{sec:setup}

In this section, we develop the probabilistic and linear-algebraic basis of the sweep on a fixed finite subnetwork $\subnetwork$.
We first derive the first-exit distribution from the occupation matrix and interpret the resulting transfer as discrete balayage.
We then retain the exit time through conditional means and Laplace transforms that compose across sweeps.
Finally, we show that an unpivoted LU factorization defines a two-stage Markov chain with the same first-exit distribution and conditional exit-time transform.
Adaptive subnetwork selection and numerical implementation are deferred to \cref{sec:algorithms}.
Principal notation is summarized in \cref{tab:notation}, and additional bridge and occupation identities are collected in \cref{sec:conditional-bridges}.

% In this section, we develop our main theory for the sweeping map, leaving aside the questions of subnetwork optimization and computation strategies for now.
% Given a subnetwork, one sweep is characterized by the joint distribution of the exit time and first exterior state from a fixed finite subnetwork.
% In \cref{sec:sweep-map}, we derive this distribution and its marginals and use the occupation matrix and resolvent to recover conditional information within the sweep.
% Our principal notation is summarized in \cref{tab:notation}.

\subsection{The sweeping map}\label{sec:sweep-map}

Let $(X_t)_{t\geq0}$ be a nonexplosive continuous-time Markov chain on a discrete state space $\fullspace$, and let $\ratematrix$ denote its rate matrix, with $\ratematrix_{i,j}\leq0$ for $i\ne j$, $\ratematrix_{i,i}\geq0$, and $\ratematrix\mathbf1=0$.
The transition rate from $i$ to $j\ne i$ is $-\ratematrix_{i,j}$. The backward generator is $-\ratematrix$, and the column distribution $p(t)$ satisfies the forward equation $\odv{p(t)}{t}=\generator p(t)$.
For a finite proper subnetwork $\I\subset\fullspace$, the first exit time is $\exittime=\inf\{t\geq0:X_t\notin\I\}$, and the first hitting time of $i\in\fullspace$ is $\hittingtime_i=\inf\{t\geq0:X_t=i\}$.
We assume that the chain exits $\I$ almost surely from every state in $\I$.
At the instant of exit, the trajectory jumps from a \emph{last interior state} $X_{\exittime^-}\in\I$ to a \emph{first exterior state} $X_{\exittime}\in\I^c$.
The evolution before exit is governed by the principal submatrix $\truncR\Eq\ratematrix_{\I,\I}$.
% The almost-sure exit assumption makes $\truncR$ a nonsingular $M$-matrix by \cref{prop:truncated-rate-lu}.
Ordering the states in $\I$ partitions the rate matrix as
\begin{equation}\label{eq:rate-matrix-blocks}
 \ratematrix=
 \begin{bmatrix}
  \truncR & \ratematrix_{\I,\I^c}\\
  \ratematrix_{\I^c,\I}
 &\ratematrix_{\I^c,\I^c}
 \end{bmatrix}.
\end{equation}
Because $\ratematrix\mathbf1=0$, the row sums satisfy $\truncR\mathbf1=-\ratematrix_{\I,\I^c}\mathbf1$.
Hence $(\truncR\mathbf1)_j$ is the total rate from state $j\in\I$ to the exterior $\I^c$.
For $i,j\in\I$, the probability of occupying $j$ at time $t$ without having left $\I$ is given by the killed semigroup
\begin{equation}\label{eq:truncated-semigroup}
 \Pr(X_t=j,\ t<\exittime\mid X_0=i)
 =(e^{-\truncR t})_{i,j}.
\end{equation}
Integration of \cref{eq:truncated-semigroup} defines the \emph{occupation matrix} $\occupation\Eq\int_0^\infty e^{-\truncR t}\,\odif t=\truncR^{-1}$ (e.g., \cite{Norris1997,kuntz2010}), whose $(i,j)$ entry is the expected time spent at $j$ before leaving $\I$, starting from $i$:
\begin{equation}\label{eq:occupation-time}
 \occupation_{i,j}
 =\expectation\!\left[
   \left.\int_0^{\exittime}\delta(X_t=j)\,\odif t
   \right|X_0=i\right].
\end{equation}
Here and below, $\delta(A)$ is the $\{0,1\}$-valued indicator of the condition $A$.
\label{sec:discrete-balayage}

To leave $\subnetwork$ at time $t$ via an exterior state $k\in\subnetwork^c$, the chain must occupy some interior state $j\in\subnetwork$ just before $t$ and jump to $k$ at rate $-\ratematrix_{j,k}$, giving the joint exit density
\begin{equation}\label{eq:joint-exterior-exit}
 \odv{}{t}\Pr(\exittime\leq t,X_{\exittime}=k\mid X_0=i)
 =\bigl[e^{-\truncR t}(-\ratematrix_{\subnetwork,\subnetwork^c})\bigr]_{i,k}.
\end{equation}
Integrating \cref{eq:joint-exterior-exit} over $t \in [0,\infty)$ gives the first-exit distribution, the probability that a sweep moves a walker from $i \in \I$ to $k \in \I^c$:
\begin{equation}\label{eq:exterior-exit-distribution}
 \Pr(X_{\exittime}=k\mid X_0=i)
 =\bigl(-\occupation\ratematrix_{\subnetwork,\subnetwork^c}\bigr)_{i,k}.
\end{equation}

For a column probability distribution $\rho$ supported on $\subnetwork$, its sweep is the linear map
\begin{equation}\label{eq:sweeping-operation}
 \rho\longmapsto-\ratematrix_{\subnetwork,\subnetwork^c}^{\t}
   \occupation^{\t}\rho.
\end{equation}
The map in \eqref{eq:sweeping-operation} takes distributions on $\subnetwork$ to distributions on $\subnetwork^c$, including the jump across the boundary.
For any bounded function $f\colon\subnetwork^c\to\mathbb R$, consider the discrete Dirichlet problem $\ratematrix_{\subnetwork,:}u=0$ with $u_{\subnetwork^c}=f$.
Its interior solution is $u_{\subnetwork}=-\occupation\ratematrix_{\subnetwork,\subnetwork^c}f$.
By optional stopping~\cite{Norris1997}, $u_i=\expectation[f(X_{\exittime})\mid X_0=i]$ for $i\in\subnetwork$, and therefore $\expectation_{X_0\sim\rho}[f(X_{\exittime})]=\rho^{\t}u_{\subnetwork}=(-\ratematrix_{\subnetwork,\subnetwork^c}^{\t}\occupation^{\t}\rho)^{\t}f$.
The matrix $-\occupation\ratematrix_{\subnetwork,\subnetwork^c}$ therefore maps exterior data to interior expectations.
The transposed map \eqref{eq:sweeping-operation} performs the dual \emph{balayage} operation that transfers interior probability mass to $\subnetwork^c$.
Its block Gaussian elimination interpretation is given in \cref{sec:supplementary-theory}.

\subsection{Exit times and Laplace transforms} \label{sec:time-dependent}

Although the first-exit distribution \eqref{eq:exterior-exit-distribution} integrates out the time $\exittime$ spent inside $\I$, the full temporal statistics of the sweep are encoded in the resolvent $(sI+\truncR)^{-1}$.
Taking the Laplace transform of the joint exit density \eqref{eq:joint-exterior-exit} for $i\in\I$, $k\in\I^c$, and any $s\in\mathbb C$ where the expectation converges gives
\begin{equation}\label{eq:joint-exterior-transform}
 \expectation\!\left[e^{-s\exittime}\delta(X_{\exittime}=k)\mid X_0=i\right]
 =\bigl[-(sI+\truncR)^{-1}\ratematrix_{\I,\I^c}\bigr]_{i,k}.
\end{equation}
Evaluating \eqref{eq:joint-exterior-transform} at $s=0$ recovers the first-exit distribution \eqref{eq:exterior-exit-distribution}, differentiating at $s=0$ gives the exit-time moments, and analytically continuing the rational matrix $(sI+\truncR)^{-1}$ into $s \in \mathbb C$ enables numerical Laplace inversion.

To separate the motion inside $\I$ from the final jump to $\I^c$, we condition on the last interior state $X_{\exittime^-}=j\in\I$.
The chain jumps from $j$ to the exterior at total rate $(\truncR\mathbf1)_j$, so the joint density of $(\exittime,X_{\exittime^-})$ is
\begin{equation}\label{eq:joint-exit}
 \odv{}{t}\Pr(\exittime\leq t,X_{\exittime^-}=j\mid X_0=i)
 =(\truncR\mathbf1)_j(e^{-\truncR t})_{i,j},
\end{equation}
and integrating over $t\geq 0$ gives the marginal distribution of the last interior state:
\begin{equation}\label{eq:first-exit-identities}
 \Pr(X_{\exittime^-}=j\mid X_0=i)
 =(\truncR\mathbf1)_j\occupation_{i,j}.
\end{equation}
Dividing the time integral of \eqref{eq:joint-exit} by \eqref{eq:first-exit-identities} yields the conditional exit-time distribution within a single sweep.

\label{lem:conditional-exit-time:section}
\begin{restatable}[\ProofLink{lem:conditional-exit-time}]{lemma}{ConditionalExitTimeDistribution}
\label[lemma]{lem:conditional-exit-time}
Suppose that $\Pr(X_{\exittime^-}=j\mid X_0=i)>0$.
For $t\geq 0$, the conditional distribution of the exit time $\exittime$ given $X_0=i$ and $X_{\exittime^-}=j$ is
\begin{equation}\label{eq:conditional-exit-time-distribution}
 \Pr(\exittime\leq t\mid X_0=i,X_{\exittime^-}=j)
 =\frac{\bigl(\occupation(I-e^{-\truncR t})\bigr)_{i,j}}
        {\occupation_{i,j}}.
\end{equation}
\end{restatable}

Integrating the survival probability $1-\Pr(\exittime\leq t\mid X_0=i,X_{\exittime^-}=j)=(\occupation e^{-\truncR t})_{i,j}/\occupation_{i,j}$ over $t\geq 0$ yields the conditional mean duration of a single sweep:
\begin{equation}\label{eq:conditional-sweep-duration}
 \expectation[\exittime\mid X_0=i,X_{\exittime^-}=j]
 =\frac{(\occupation^2)_{i,j}}{\occupation_{i,j}}.
\end{equation}
When a trajectory is swept across a sequence of subnetworks $\I_1,\I_2,\ldots$ with occupation matrices $\occupation_r=(R^{(r)})^{-1}$ and initial and last interior states $(i_r,j_r)$, the tower property implies that these single-sweep conditional mean durations add to recover exact expected hitting times.

\label{thm:mean-time-hitting:section}
\begin{restatable}[\ProofLink{thm:mean-time-hitting}]{theorem}{MeanTimeHitting}
\label{thm:mean-time-hitting}
For a target state $x\in\fullspace$, let $K_x$ be the number of sweeps completed up to the first sweep whose exterior state reaches $x$, and suppose that $x\notin\I_r$ for all $r\leq K_x$. Assume that each subnetwork is selected before its sweep, using only the outcomes of the preceding sweeps and independent auxiliary randomness.
If $\expectation[\hittingtime_x]<\infty$, then
\begin{equation}\label{eq:expected-hitting-time}
 \expectation[\hittingtime_x]
 =\expectation\!\left[
   \sum_{r=1}^{K_x}
   \frac{(\occupation_r^2)_{i_r,j_r}}
        {(\occupation_r)_{i_r,j_r}}
  \right].
\end{equation}
\end{restatable}

To retain the full distribution of elapsed time rather than its mean, we take the Laplace transform of the single-sweep conditional exit density $(e^{-\truncR t})_{i,j}/\occupation_{i,j}$ and, for any observable $f\colon\fullspace\to\mathbb R$, the conditional Laplace transform of the accumulated integral $\int_0^{\exittime}e^{-st}f(X_t)\,\odif t$:
\begin{align}
 G(s)&\Eq\expectation[e^{-s\exittime}\mid X_0=i,X_{\exittime^-}=j]
 =\frac{((sI+\truncR)^{-1})_{i,j}}{\occupation_{i,j}},\label{eq:conditional-exit-transform}\\
 F(s)&\Eq\expectation\!\left[\int_0^{\exittime}e^{-st}f(X_t)\,\odif t\;\middle|\;X_0=i,X_{\exittime^-}=j\right]
 =\frac{\bigl((sI+\truncR)^{-1}\Diag(f|_{\subnetwork})\occupation\bigr)_{i,j}}
        {\occupation_{i,j}}.\label{eq:conditional-occupation-transform}
\end{align}
Because each subnetwork $\I_r$ is chosen from the endpoints of the preceding sweeps (and any independent algorithmic randomness) without observing the internal paths or holding times, the trajectory segments inside successive subnetworks are conditionally independent given the sequence $\mathcal B_N=(\I_r,i_r,j_r)_{r=1}^N$.
Consequently, the single-sweep transforms \eqref{eq:conditional-exit-transform}--\eqref{eq:conditional-occupation-transform} compose multiplicatively across sweeps.

\label{thm:laplace-composition:section}
\begin{restatable}[\ProofLink{thm:laplace-composition}]{theorem}{TrajectoryLaplaceComposition}
\label{thm:laplace-composition}
Let $G_r(s)$ and $F_r(s)$ denote the single-sweep conditional transforms \eqref{eq:conditional-exit-transform}--\eqref{eq:conditional-occupation-transform} evaluated at $(i_r,j_r)$ for $R^{(r)}$.
Given $\mathcal B_N=(\I_r,i_r,j_r)_{r=1}^N$, for $\operatorname{Re}s\geq0$,
\begin{equation}\label{eq:trajectory-composition}
 \expectation\!\left[
 \int_0^{\sum_{r=1}^N\exittime_r}e^{-st}f(X_t)\,\odif t
 \;\middle|\;\mathcal B_N
 \right]
 =\sum_{q=1}^N
 \left(\prod_{r=1}^{q-1}G_r(s)\right)F_q(s).
\end{equation}
\end{restatable}

\subsection{An LU chain representation}
\label{sec:factor-sampling}

Standard sampling from \cref{eq:exterior-exit-distribution} or \cref{eq:first-exit-identities} relies on the computation of one row of $\occupation=\truncR^{-1}$ for each occupied initial state.
Here, we show instead how to use an LU factorization to sample $X_{\exittime^-}$, and hence $X_{\exittime}$, without forming these rows.
The same factor paths may also be used to compute the conditional transform \eqref{eq:conditional-exit-transform}.

To begin, fix an ordering that identifies the states in $\I$ with $1,\ldots,n$.
Our starting point is the fact that $\truncR$ is a nonsingular $M$-matrix and therefore admits Gaussian elimination without pivoting in any state ordering.

\label{prop:truncated-rate-lu:section}
\begin{restatable}[\ProofLink{prop:truncated-rate-lu}]{lemma}{TruncatedRateLU}
\label[lemma]{prop:truncated-rate-lu}
For any finite proper subnetwork $\I$ from which $(X_t)_{t\geq 0}$ exits almost surely, the truncated rate matrix $\truncR=\ratematrix_{\I,\I}$ is a nonsingular $M$-matrix with $\occupation=\truncR^{-1}\geq 0$.
Unpivoted Gaussian elimination of $\truncR$ in any state ordering yields the unique factorization $\truncR=\rawL\rawU$, where $\rawL$ is unit lower triangular, $\rawU$ is upper triangular, and both $\rawL$ and $\rawU$ have strictly positive diagonal entries and nonpositive off-diagonal entries.
\end{restatable}

% For the notation below, suppose first that $\rawU\mathbf1>0$ entrywise. If $(\rawU\mathbf1)_a=0$, the upward chain can visit $a$ but cannot stop there. The downward chain then uses only indices with positive upper exit rates (\cref{sec:zero-factor-exits}).
From the triangular factors, we construct two auxiliary chains that sample the highest visited index and last interior state.
To simplify notation, suppose first that $\rawU\mathbf1>0$ entrywise.%
\footnote{This condition means that every index can occur as the highest index of a stopped path.
The construction remains valid when some row sums vanish by restricting the possible highest indices and the second factor chain to their positive support, as described in \cref{sec:zero-factor-exits}.}
Let $D=\Diag(\rawU\mathbf1)$ and rescale the factors by 
\begin{equation}\label{eq:factor-chain-rate-matrices}
 \factorL=\rawL D,
 \qquad
 \factorU=D^{-1}\rawU.
\end{equation}
These factors satisfy $\truncR=\factorL\factorU$, $\factorU\mathbf1=\mathbf1$, and $\factorL\mathbf1=\truncR\mathbf1$.
Now the factors $\factorU$ and $\factorL$ are themselves killed rate matrices, with row sums equal to their exit rates.
The \emph{LU chain} $\twochain=(\upchain,\downchain)$ concatenates their embedded jump chains, starting $\downchain$ at the exit index of $\upchain$.
By triangularity, $\upchain$ moves strictly upward from an initial state $i\in\subnetwork$ until exiting at a highest index $\ell$, after which $\downchain$ moves strictly downward from $\ell$ until exiting at a final interior state $j$.

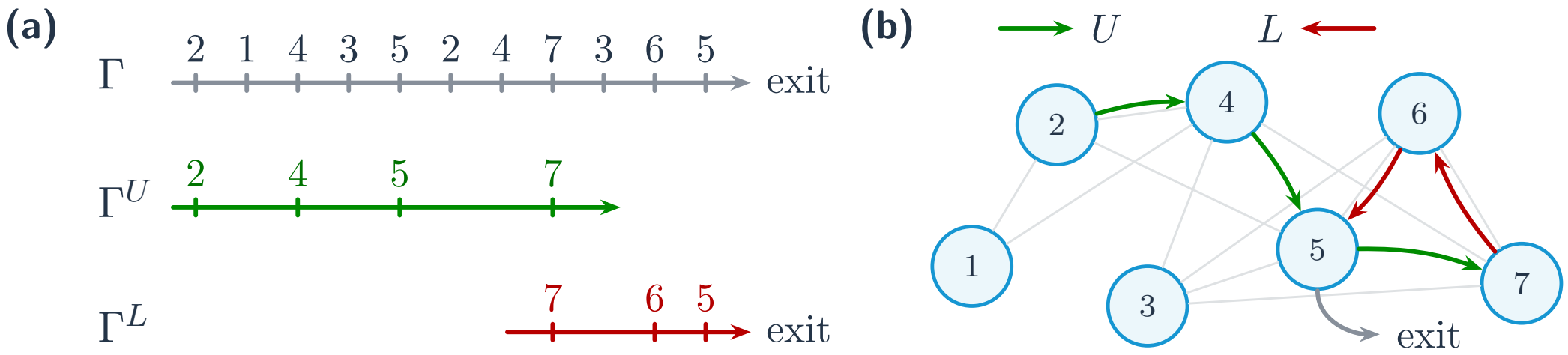
\begin{figure} %[!htbp]
  \centering
  \begin{tikzpicture}[
  x=1cm,
  y=1cm,
  line cap=round,
  line join=round,
  >={Stealth[length=1.8mm,width=1.35mm]},
  every node/.style={font=\sffamily\small},
  state/.style={circle,draw=mass,fill=mass!8,text=ink,line width=.9pt,
                minimum size=7mm,inner sep=0pt,font=\sffamily\scriptsize\bfseries},
  edge/.style={draw=ink!15,line width=.55pt},
  up/.style={draw=green!55!black,line width=1.1pt,->},
  down/.style={draw=red!72!black,line width=1.1pt,->},
  pathline/.style={draw=ink!55,line width=1.1pt,->},
  panel/.style={font=\sffamily\small\bfseries,text=ink}
]

\definecolor{ink}{HTML}{243447}
\definecolor{mass}{HTML}{1696D2}

% The original path and the two paths extracted from it.
\node[panel] at (-0.35,3.20) {(a)};

\begin{scope}[shift={(0.00,0.00)}]
  \node[anchor=west,text=ink,font=\normalsize] at (0.10,2.80) {$\originalpath$};
  \draw[pathline] (0.90,2.72) -- (6.00,2.72);
  \node[anchor=west,text=ink] at (6.00,2.75) {$\mathrm{exit}$};
  \foreach \x/\v in {1.10/2,1.55/1,2.00/4,2.45/3,2.90/5,3.35/2,3.80/4,4.25/7,4.70/3,5.15/6,5.60/5} {
    \draw[draw=ink!55,line width=1.1pt] (\x,2.65) -- (\x,2.79);
    \node[text=ink] at (\x,3.02) {$\v$};
  }

  \node[anchor=west,text=ink,font=\normalsize] at (0.10,1.70) {$\uppath$};
  \draw[up] (0.90,1.62) -- (4.85,1.62);
  \foreach \x/\v in {1.10/2,2.00/4,2.90/5,4.25/7} {
    \draw[draw=green!55!black,line width=1.1pt] (\x,1.55) -- (\x,1.69);
    \node[text=green!45!black] at (\x,1.92) {$\v$};
  }

  \node[anchor=west,text=ink,font=\normalsize] at (0.10,.60) {$\downpath$};
  \draw[down] (3.85,.52) -- (6.00,.52);
  \node[anchor=west,text=ink] at (6.00,.55) {$\mathrm{exit}$};
  \foreach \x/\v in {4.25/7,5.15/6,5.60/5} {
    \draw[draw=red!72!black,line width=1.1pt] (\x,.45) -- (\x,.59);
    \node[text=red!70!black] at (\x,.82) {$\v$};
  }
\end{scope}

% The same two paths on a state space ordered from left to right.
\node[panel] at (7.20,3.20) {(b)};

\begin{scope}[shift={(7.95,0.00)}]
  \node[state] (s1) at (0.00,1.10) {$1$};
  \node[state] (s2) at (0.75,2.35) {$2$};
  \node[state] (s3) at (1.55,.75) {$3$};
  \node[state] (s4) at (2.25,2.55) {$4$};
  \node[state] (s5) at (3.05,1.25) {$5$};
  \node[state] (s6) at (3.95,2.45) {$6$};
  \node[state] (s7) at (4.85,0.95) {$7$};

  \draw[edge] (s1) -- (s2);
  \draw[edge] (s1) -- (s4);
  \draw[edge] (s2) -- (s4);
  \draw[edge] (s2) -- (s5);
  \draw[edge] (s3) -- (s4);
  \draw[edge] (s3) -- (s5);
  \draw[edge] (s3) -- (s6);
  \draw[edge] (s3) -- (s7);
  \draw[edge] (s4) -- (s7);
  \draw[edge] (s5) -- (s6);
  \draw[edge] (s6) -- (s7);

  \draw[up,bend left=8] (s2) to (s4);
  \draw[up,bend left=8] (s4) to (s5);
  \draw[up,bend left=10] (s5) to (s7);

  \draw[down,bend left=9] (s7) to (s6);
  \draw[down,bend left=9] (s6) to (s5);
  \draw[pathline] (s5.south) to[out=-90,in=180] (3.60,0.50) node[right,text=ink] {$\mathrm{exit}$};

  \draw[up] (0.25,3.20) -- (0.90,3.20) node[right,text=ink] {$\factorU$};
  \draw[down] (3.55,3.20) -- (2.90,3.20) node[left,text=ink] {$\factorL$};
\end{scope}

\end{tikzpicture}
  \caption{The LU chain path construction.
  \Bullet{a} An original path $\originalpath=(2,1,4,3,5,2,4,7,3,6,5)$ can be decomposed into the LU path $\uppath=(2,4,5,7)$ and $\downpath=(7,6,5)$, where $\uppath$ records the highest index visited so far and $\downpath$ records the highest index yet to be visited.
  \Bullet{b} The same two paths on the state space, which has been ordered from left to right.
  Transitions of $\upchain$ increase the index and move rightward.
  Transitions of $\downchain$ decrease the index and move leftward.
  Walkers may be concurrently swept by sampling the LU chain, advancing each in at most $2n$ transitions by construction. 
  }
  \label{fig:two-stage-paths}
\end{figure}

We relate the LU path to a trajectory that may move in either direction inside $\I$.
Consider any finite interior path $\originalpath=(x_0,\ldots,x_m)$ of the original process $(X_t)_{t\geq 0}$ (\cref{fig:two-stage-paths}).
Define the \emph{increasing path} $\uppath$ of $\originalpath$ by starting at $x_0$ and retaining each subsequent state that strictly exceeds all previously retained states (the forward running maxima).
Define the \emph{decreasing path} $\downpath$ by retaining each state from the last visit to the global peak $\ell$ down to $x_m$ that strictly exceeds all states visited after it (the backward running maxima).

Write $\Pr_U(\gamma^U\mid i)$ for the probability that $\upchain$ started at $i$ follows the increasing path $\gamma^U=(i,\ldots,\ell)$ and exits at $\ell$, and $\Pr_L(\gamma^L\mid\ell)$ for the probability that $\downchain$ started at $\ell$ follows the decreasing path $\gamma^L=(\ell,\ldots,j)$ and exits at $j$.
Our factorization theorem identifies their joint distribution with the sequential path distribution of $\upchain$ followed by $\downchain$.

\begin{theorem}[\ProofLink{thm:factor-path-correspondence}]
\label{thm:factor-path-correspondence}
For any increasing path $\gamma^U=(i,\ldots,\ell)$ and decreasing path $\gamma^L=(\ell,\ldots,j)$ sharing the highest index $\ell$,
\begin{equation}\label{eq:factor-path-correspondence}
 \Pr(\uppath=\gamma^U,\downpath=\gamma^L\mid X_0=i)
 =
 \Pr_U(\gamma^U\mid i)
 \Pr_L(\gamma^L\mid\ell).
\end{equation}
\end{theorem}

Summing \eqref{eq:factor-path-correspondence} over intermediate indices between the endpoints gives the stage-exit probability matrices
\begin{equation}\label{eq:factor-chain-exit-distributions}
 \upboundary_{i,\ell}=(\factorU^{-1})_{i,\ell},
 \qquad
 \downboundary_{\ell,j}=(\factorL^{-1})_{\ell,j}(\truncR\mathbf1)_j,
 \qquad i,\ell,j\in\{1,\ldots,n\}.
\end{equation}
Summing over $\ell$ gives the last-interior-state probability $\Pr(X_{\exittime^-}=j\mid X_0=i)=\sum_{\ell=1}^n\upboundary_{i,\ell}\downboundary_{\ell,j}=\occupation_{i,j}(\truncR\mathbf1)_j$.
Jumping from the sampled state $j$ to $k\in\subnetwork^c$ with probability $-\ratematrix_{j,k}/(\truncR\mathbf1)_j$ therefore reproduces the first-exit distribution without forming any row of $\occupation=\truncR^{-1}$.

\begin{corollary}[\ProofLink{thm:lu-factor-sampling}]
\label{thm:lu-factor-sampling}
Starting from any $i\in\subnetwork$, the LU chain $\twochain$ samples a last interior state $j$ with $(\truncR\mathbf1)_j>0$ almost surely.
Given $j$, drawing $k\in\subnetwork^c$ with probability $-\ratematrix_{j,k}/(\truncR\mathbf1)_j$ gives the exact first-exit distribution
\begin{equation}\label{eq:lu-factor-sampling-distribution}
 \Pr(X_{\exittime}=k\mid X_0=i)
 =\bigl(-\occupation\ratematrix_{\subnetwork,\subnetwork^c}\bigr)_{i,k}.
\end{equation}
\end{corollary}

When the underlying chain is reversible, a diagonal similarity transformation makes $\truncR$ symmetric positive definite, so $\factorL$ and $\factorU$ follow from a single Cholesky factorization (\cref{sec:reversible-factors,sec:reversible-computation}).

For a Laplace parameter $s\in\mathbb C$, let $\mathcal E_{\mathrm{LU}}$ be the set of $s$ for which
$\det(\truncR_{1:q,1:q}+sI_q)=0$ for some $q$ in the fixed state ordering.
Outside of this set, the unpivoted factorization $\truncR+sI=\rawL_s\rawU_s$ exists with $\rawL_s$ unit lower triangular.
The set is finite because each determinant is a monic polynomial in $s$, and it contains no nonnegative real $s$, since every leading principal submatrix is a nonsingular $M$-matrix.
Next, let $\factorL_s=\rawL_s D_s$ and $\factorU_s=D_s^{-1}\rawU_s$ for any invertible diagonal matrix $D_s$; in computation, one may take $D_s=I$.
For an LU chain path $\gamma=(\gamma^U,\gamma^L)=(a_0,\ldots,a_p;b_0,\ldots,b_q)$ with highest index $a_p=b_0=\ell$ and endpoint $b_q=j$, define the resolvent path weight
\begin{equation}\label{eq:factor-path-weight}
 p_s(\gamma)
 \Eq
 \left[\prod_{r=0}^{p-1}
  \frac{-(\factorU_s)_{a_r,a_{r+1}}}{(\factorU_s)_{a_r,a_r}}\right] \cdot 
 \frac{1}{(\factorU_s)_{\ell,\ell}} \cdot 
 \left[\prod_{r=0}^{q-1}
  \frac{-(\factorL_s)_{b_r,b_{r+1}}}{(\factorL_s)_{b_r,b_r}}\right] \cdot 
 \frac{(\truncR\mathbf1)_j}{(\factorL_s)_{j,j}}.
\end{equation}
The weight is invariant under the aforementioned diagonal scaling: it cancels in each upper-factor ratio and telescopes along the lower path, leaving a factor $(D_s)_{\ell,\ell}^{-1}$ that cancels the scaling of $1/(\factorU_s)_{\ell,\ell}$.
At $s=0$, evaluating with the normalized factors of \eqref{eq:factor-chain-rate-matrices} shows that $p_0(\gamma)$ is the LU chain path probability. 
(When some entries of $\rawU\mathbf1$ vanish, the same identity holds on the support $\J=\{a:(\rawU\mathbf1)_a>0\}$ via \cref{sec:zero-factor-exits}.)
Finally, for every path with $p_0(\gamma)>0$, let $\Lambda_s(\gamma)\Eq p_s(\gamma)/p_0(\gamma)$ be its resolvent path ratio.

\begin{proposition}[\ProofLink{prop:factor-path-transform}]
\label{prop:factor-path-transform}
For $s\in\mathbb C\setminus\mathcal E_{\mathrm{LU}}$ and $i,j\in\subnetwork$ with $\Pr(\downchain\text{ exits at }j\mid \upchain_0=i)>0$,% averaging $\Lambda_s(\twopath)$ over LU chain paths ending at $j$ recovers the conditional exit-time resolvent ratio:
\begin{equation}\label{eq:factor-path-transform}
 \expectation[\Lambda_s(\twopath)\mid \downchain\text{ exits at }j,\upchain_0=i]
 =\frac{((sI+\truncR)^{-1})_{i,j}}{\occupation_{i,j}}.
\end{equation}
For real $s\geq0$ and every path $\gamma=(\gamma^U,\gamma^L)$ with $p_0(\gamma)>0$,
\begin{equation}\label{eq:factor-path-conditional-transform}
 \Lambda_s(\gamma)
 =\expectation[e^{-s\exittime}\mid
 X_0=i,\uppath=\gamma^U,\downpath=\gamma^L].
\end{equation}
\end{proposition}

For LU path sampling, the contour nodes must lie outside $\mathcal E_{\mathrm{LU}}$ to avoid zero pivots in the fixed-order factorization.
The resolvent ratio in \eqref{eq:factor-path-transform} extends the conditional transform to all shifts for which $sI+\truncR$ is invertible.

In summary, \eqref{eq:factor-path-conditional-transform} averages $e^{-s\exittime}$ over all original trajectories whose increasing and decreasing paths equal $\gamma$.
Consequently,
\begin{equation}\label{eq:factor-path-conditional-mean}
 -\left.\odv{}{s}\Lambda_s(\gamma)\right|_{s=0}
 =\expectation[\exittime\mid X_0=i,\uppath=\gamma^U,\downpath=\gamma^L].
\end{equation}
Averaging \eqref{eq:factor-path-conditional-mean} over LU paths from $i$ ending at $j$ gives $(\occupation^2)_{i,j}/\occupation_{i,j}$ by \eqref{eq:conditional-sweep-duration}.

Conditioning on the highest visited index $\ell$ splits the mean duration into upper- and lower-factor contributions. 
Define
\begin{equation}\label{eq:factor-duration-definitions}
 t^U_{i,\ell} \Eq -\left.\odv{}{s}\log\bigl((\rawU_s^{-1})_{i,\ell}\bigr)\right|_{s=0},
 \qquad
 t^L_{\ell,j} \Eq -\left.\odv{}{s}\log\bigl((\rawL_s^{-1})_{\ell,j}\bigr)\right|_{s=0}.
\end{equation}

\begin{theorem}[proof in \cref{sec:factor-conditional-duration}]
\label{thm:factor-sweep-duration}
Suppose that $\Pr(X_{\exittime^-}=j\mid X_0=i)>0$.
The conditional mean duration is $\expectation[\exittime\mid X_0=i,X_{\exittime^-}=j]=\expectation[t^U_{i,\ell}+t^L_{\ell,j}]$, where $\ell$ has the conditional distribution in \eqref{eq:conditional-highest-index}.
\end{theorem}

In fact, we show in \cref{sec:factor-conditional-duration}  that $t^U_{i,\ell}$ and $t^L_{\ell,j}$ are just the expected physical times before and after the last departure from $\ell$, respectively (given $i$, $\ell$, and $j$). 
% The proof and formulas for evaluating the two terms from the factors at $s=0$ are in \cref{sec:factor-conditional-duration}.
% Their sum averages to the exact conditional sweep duration, although the individual terms are algebraic derivative contributions rather than holding times of the auxiliary chains. 
% Explicit formulas and their derivation are given in \cref{sec:factor-conditional-duration}.
% \cref{alg:factor-path-transform} gives the sampling calculation for the transform.

\section{Algorithms for subnetwork sweeping}
\label{sec:methodology}
\label{sec:algorithms}

We now turn the theory of \cref{sec:setup} into a full iterative simulation algorithm (\cref{alg:subsweep-iteration}).
At sweep $r$, the walker population is represented by an integer count vector $c_r$ on $\fullspace$, where $c_r(i)$ is the number of walkers at state $i$ and $m=\sum_i c_r(i)$ is the total walker count.
Each iteration encloses the occupied support $\operatorname{supp}(c_r)$ in a finite subnetwork $\I_r$, factors or preconditions the local rate matrix $R^{(r)}=\ratematrix_{\I_r,\I_r}$ once, and sweeps all walkers to their first exterior states in $\I_r^c$ to form $c_{r+1}$.

% One factorization serves every state occupied by the current population.
% We sample distinguishable walkers independently when their identities are required and advance population counts collectively otherwise.
% The sampled first exterior states determine the population for the next sweep.

% In this section, we define the subnetwork at sweep $r$ to be $\I_r$ and $R^{(r)}=\ratematrix_{\I_r,\I_r}$.

\begin{algorithm}[H]
\caption{Subnetwork sweeping}
\label{alg:subsweep-iteration}
\begin{algorithmic}[1]
\REQUIRE Initial walker states and a stopping rule
\STATE Initialize $r\gets1$.
\WHILE{the stopping rule is not satisfied}
\STATE Choose a finite subnetwork $\I_r$ containing the current walker states.
\STATE Sample the walkers' first exterior states.
\STATE Move the walkers to the sampled states.
\STATE Increment $r\gets r+1$.
\ENDWHILE
\end{algorithmic}
\end{algorithm}

The four subsections below describe our algorithms for population sweeping, adaptive subnetwork selection, reconstruction in physical time, and the linear algebra used in dense, block-tridiagonal, and sparse regimes.

\subsection{Sweeping the current population} \label{sec:sweeping-current-population}

To ensure that every sweep in \cref{alg:subsweep-iteration} is well defined, each subnetwork $\I_r$ must be a finite proper subset of $\fullspace$ that contains all currently occupied states and from which the chain exits with probability one:
\begin{equation}\label{eq:random-subnetwork-assumptions}
 \operatorname{supp}(c_r)\subseteq\I_r\subset\fullspace,
 \qquad
 \Pr(\exittime_{\I_r}<\infty\mid X_0=i)=1
 \text{ for all } i\in\I_r.
\end{equation}
We choose $\I_r$ using the history up to the start of sweep $r$ and any independent randomization, before sampling the exits from $\I_r$.
For a first-hitting calculation, we keep the target outside the active subnetwork and stop each walker when it reaches the target.
The almost-sure exit condition requires an exit path from every state in the subnetwork, which excludes any closed class contained entirely within it.
% The two ways to sample first exits in \cref{alg:subsweep-iteration} differ in when they group walkers.
We provide two ways to sample the first-exit step in \cref{alg:subsweep-iteration}: (1) by solving directly for each occupied starting state's exit distribution, or (2) by passing the entire population through the triangular LU factors.
\paragraph{Standard sweeping}
In this approach, we first group walkers in terms of their initial states. 
Conditional on each occupied state, we compute first-exit probabilities using \eqref{eq:exterior-exit-distribution} and dispatch each group of walkers to exterior states via one multinomial draw (\cref{alg:subsweep-standard}).

\paragraph{LU sweeping}
In this approach, we pass the walkers upward through $\factorU$ and then downward through $\factorL$ using the triangular chains of \cref{sec:factor-sampling}. 
When walkers from different initial states reach the same index, they have the same probabilities of moving or stopping, so a single multinomial draw dispatches the entire group. 
After the downward pass, one final draw at each occupied last interior state dispatches walkers to their exterior destinations (\cref{alg:subsweep-lu}).

\label{prop:two-stage-lu-sweep:section}
\begin{proposition}[\ProofLink{prop:two-stage-lu-sweep}]
  \label{prop:two-stage-lu-sweep}
  Given a subnetwork $\I_r$ satisfying \eqref{eq:random-subnetwork-assumptions} and initial count vector $c_r$, LU sweeping (\cref{alg:subsweep-lu}) reproduces the count distribution of independent first-exit draws for the walkers in $c_r$.
  Given $\factorL$ and $\factorU$, the algorithm requires $O(\nnz(\factorL,\factorU)+\nnz(\ratematrix_{\I_r,\I_r^c}))$ work, counting each binomial draw as one operation, independently of $m$ and $d=|\operatorname{supp}(c_r)|$.
\end{proposition}

Standard sweeping requires one linear solve per occupied initial state (scaling as $O(d\,\nnz(\factorL,\factorU)+m)$ once factored), but benefits from batched BLAS triangular solves when $d$ is small; LU sweeping eliminates the factor of $d$ and becomes faster when the population is spread across many initial states (\cref{tab:sweep-complexity}).

\subsection{Adaptive subnetwork selection and pruning}
\label{sec:state-shedding}

After sweep $r$ transfers the population into $\I_r^c$, our algorithm must choose $\I_{r+1}\supseteq\operatorname{supp}(c_{r+1})$.
Because every subnetwork satisfying \cref{eq:random-subnetwork-assumptions} yields an exact first-exit step, the choice of $\I_{r+1}$ is purely a question of efficiency rather than accuracy.
% Many subnetwork-selection rules are possible provided they satisfy \eqref{eq:random-subnetwork-assumptions}.
We start with the occupied states and retain as candidates all states from the preceding subnetwork.
If the candidate set exceeds capacity, we prune unoccupied states according to their loss in expected residence time.
When only a few states change, the retained overlap permits exact low-rank updates of the required factors and inverse data.

Let $\currentdistribution$ be the current walker distribution supported on $\I$, and consider removing a single unoccupied candidate state $j\in\I\setminus\operatorname{supp}(\currentdistribution)$.
A trajectory that never visits $j$ before leaving $\I$ is unaffected by its removal, whereas a trajectory that hits $j$ before exiting $\I$ now exits the reduced subnetwork $\I\setminus\{j\}$ at the hitting time $\hittingtime_j$, forfeiting the remaining residence time it would have accumulated inside $\I$ starting from $j$.
This observation yields an exact rank-one formula for the single-state residence-time loss.

\label{lem:exact-cut-time:section}
\begin{restatable}[\ProofLink{lem:exact-cut-time}]{proposition}{ExactCutTimeLoss}\label[proposition]{lem:exact-cut-time}
For any unoccupied state $j\in\subnetwork\setminus\operatorname{supp}(\currentdistribution)$, the loss in expected residence time caused by removing $j$ from $\subnetwork$ is
\begin{equation}\label{eq:exact-cut-time}
 \expectation[\exittime\mid X_0\sim\currentdistribution]
 -\expectation[\exittime_{\subnetwork\setminus\{j\}}\mid X_0\sim\currentdistribution]
 =\Pr(\hittingtime_j<\exittime\mid X_0\sim\currentdistribution)\,\expectation_j[\exittime]
 =\frac{(\currentdistribution^{\t}\occupation)_j(\occupation\mathbf1)_j}{\occupation_{j,j}}.
\end{equation}
\end{restatable}

Evaluating \eqref{eq:exact-cut-time} for every candidate state requires two linear solves, which compute the expected visit vector $\currentdistribution^{\t}\occupation$ and mean residence vector $\occupation\mathbf1$, together with the inverse diagonal $\diagvec(\occupation)$.
\Cref{sec:complexity} gives efficient recipes for these calculations in the dense, block-tridiagonal, and sparse regimes.

% (\cref{sec:shedding-algorithms,alg:exact-shedding,alg:symmetric-shedding,alg:entry-shedding}).

\newcommand{\ResTime}{\mathcal{T}}
\newcommand{\ResidenceLoss}{\mathcal{L}}
\label{th:submodular:section}
For a set $A$ of removed states, define the remaining expected residence time and its loss by
\begin{equation}\label{eq:residence-time-set-function}
 \ResTime(A)=\expectation[\exittime_{\subnetwork\setminus A}\mid X_0\sim\currentdistribution],
 \qquad
 \ResidenceLoss(A)=\ResTime(\emptyset)-\ResTime(A).
\end{equation}
For $k$ removals, our objective is thus $\min\{\ResidenceLoss(A):A\subseteq\subnetwork\setminus\operatorname{supp}(\currentdistribution),\ |A|=k\}$.
For all $A\subseteq B$ and $j\notin B$, the loss is submodular, so $\ResidenceLoss(A\cup\{j\})-\ResidenceLoss(A)\geq\ResidenceLoss(B\cup\{j\})-\ResidenceLoss(B)$.
Intuitively, both factors in \eqref{eq:exact-cut-time} decrease on a smaller remaining subnetwork: trajectories are less likely to reach $j$ before exiting, and those that do accumulate less residence time thereafter.

\begin{restatable}[\ProofLink{th:submodular}]{theorem}{SubmodularPruningLoss} \label{th:submodular}
The residence-time loss $\ResidenceLoss(A)$ in \eqref{eq:residence-time-set-function} is nonnegative, increasing, and submodular for $A\subseteq\subnetwork\setminus\operatorname{supp}(\currentdistribution)$.
\end{restatable}

Let $\cutloss_j\Eq\ResidenceLoss(\{j\})$ be the single-state loss in \eqref{eq:exact-cut-time}.
Submodularity and $\ResidenceLoss(\emptyset)=0$ give % the separable upper bound
\begin{equation}\label{eq:pruning-loss-upper-bound}
 \ResidenceLoss(A)\leq\sum_{j\in A}\cutloss_j.
\end{equation}
Therefore, simply selecting the $k$ smallest single-state losses $\cutloss_j$ minimizes this upper bound among all sets of size $k$.

\subsection{Reconstruction of time-dependent statistics}
\label{sec:time-reconstruction}

By construction, every sweep samples the exact boundary states $(i_r,j_r)$, but integrates out the random holding time $\exittime_r$ spent inside $\I_r$.
Nevertheless, the results of \cref{sec:time-dependent} provide two ways to recover physical time across iterations of \cref{alg:subsweep-iteration}, trading computational cost against temporal resolution: a fast \emph{mean-time} approximation that uses only the first conditional moment at $s=0$, and \emph{Laplace reconstruction}, which inverts the composed conditional transforms numerically (and in parallel) along a contour $s\in\Contour$.

% The composition theorems of \cref{sec:time-dependent} support two complementary ways to track physical time across iterations of \cref{alg:subsweep-iteration}.

\paragraph{Mean-time trajectory propagation}
\label{sec:mean-time-calculation}

At the lowest cost, each walker increments its clock after sweep $r$ by the exact conditional mean duration $\mu_r\Eq\expectation[\exittime_r\mid i_r,j_r]=(\occupation_r^2)_{i_r,j_r}/(\occupation_r)_{i_r,j_r}$ from \eqref{eq:conditional-sweep-duration} (or, analogously, $-\Lambda_s'(\gamma_r)|_{s=0}$ from \eqref{eq:factor-path-conditional-mean} under LU chain sampling).
By \cref{thm:mean-time-hitting}, summing $\mu_r$ across sweeps recovers \emph{exact} expected hitting times $\expectation[\hittingtime_x]$ with no temporal bias.
When used to interpolate trajectories at a fixed observation time $t$, replacing the random increment $\exittime_r$ by its conditional mean $\mu_r$ neglects variation in how long each sweep takes.
This first-moment approximation requires only solves at $s=0$.

\paragraph{Population distribution reconstruction via Laplace inversion}
\label{sec:laplace-reconstruction}

Let $p(t)$ be the column vector with entries $p_k(t)=\Pr(X_t=k)$.
For a population of $m$ walkers, let $\widehat\rho^{(r)}=c_r/m$ be the empirical distribution of their starting states in sweep $r$.
Let $b^{(r)}(s)$ be the vector obtained by weighting each component $\widehat\rho_k^{(r)}$ by the Laplace transform of the time at which the walker reaches $k$ to begin sweep $r$, conditional on starting that sweep at $k$.
Then the transforms compose as in \cref{thm:laplace-composition}, with arrivals grouped by state.
Thus $b^{(r)}(0)=\widehat\rho^{(r)}$, and because all walkers start the first sweep at time zero, $b^{(1)}(s)=\widehat\rho^{(1)}$.

Applying the local resolvent gives $x^{(r)}(s)$, the Laplace transform of the probabilities of occupying each state in $\I_r$ during sweep $r$, measured from the start of the simulation. Multiplying by the boundary rates gives the transform of the exit-time density by destination $g^{(r)}(s)$, so we have
\[
 x^{(r)}(s)=\bigl(sI+(R^{(r)})^{\t}\bigr)^{-1}b^{(r)}(s),
 \qquad
 g^{(r)}(s)=-\ratematrix_{\I_r,\I_r^c}^{\t}x^{(r)}(s).
\]
In particular, $g_k^{(r)}(0)$ is the probability that a walker drawn from the current entrance population exits to $k$.
For each sampled exit state $k$, we update the entrance weight for the next sweep by
\begin{equation}\label{eq:density-transform-recursion}
 b_k^{(r+1)}(s)=\widehat\rho_k^{(r+1)}\frac{g_k^{(r)}(s)}{g_k^{(r)}(0)}.
\end{equation}
The ratio is the transform of the total time elapsed through sweep $r$ for the incoming mixture represented by $b^{(r)}$, conditional on exiting to $k$.
We multiply this transform by the observed fraction of walkers exiting to $k$. This carries the elapsed time into the next sweep while keeping the number of entrance states at most $m$.
All other components of $b^{(r+1)}(s)$ are zero, and at $s=0$ the update gives $b^{(r+1)}(0)=\widehat\rho^{(r+1)}$.
With the incoming weights and subnetwork held fixed, the mean of $\widehat\rho_k^{(r+1)}$ is $g_k^{(r)}(0)$, so the mean of the update is $g_k^{(r)}(s)$. The transform is zero at states with zero exit probability.

Each $x^{(r)}(s)$ contributes to the reconstructed distribution over the time spent in sweep $r$.
Extending these vectors by zero outside their respective subnetworks and summing gives $\widehat p_N(s)=\sum_{r=1}^N x^{(r)}(s)$.
Its inverse Laplace transform $p_N(t)$ is the reconstruction after $N$ sweeps. On a deformed Bromwich contour $\Contour$, we approximate $p_N(t)$ by $\operatorname{Re}\sum_{\nu=1}^{\Nq}\omega_\nu(t)\widehat p_N(s_\nu)$ using nodes $s_\nu\in\Contour$.
Because $\widehat p_N(s)$ is assembled from the resolvents $(sI+(R^{(r)})^{\t})^{-1}$, its possible poles lie in $\bigcup_{r=1}^N-\sigma(R^{(r)})$ and have strictly negative real parts, since each $R^{(r)}$ is a nonsingular $M$-matrix (\cref{prop:truncated-rate-lu}).
Consequently, every vertical line $\operatorname{Re}s=\gamma$ with $\gamma\geq0$ is a valid Bromwich contour.
For $t>0$, a Talbot deformation preserves the Bromwich integral if all poles remain on the enclosed side of the contour and the contributions from the connecting arcs vanish in the limit~\cite[section~1]{talbot}. We evaluate the accuracy of the Talbot quadrature as a function of the number of nodes in \cref{fig:talbot-vs-fsp}.

We compare the reconstruction with the full chain by tracking when walkers leave each subnetwork, following a similar idea in FSP error analysis~\cite[Theorem~2.2]{Munsky2006} and~\cite{DendukuriChandrasekaranPetzold2026}.
Let $P_{i,j}(t)=\Pr(X_t=j\mid X_0=i)$ and $\Phi(s)=\int_0^\infty e^{-st}P(t)\,\odif t$ for $\operatorname{Re}s>0$.
Write $g^{(r)}(t)$ for the exit-time density vector in physical time, whose Laplace transform is $g^{(r)}(s)$.
% Conditional on the information available at that point, the expected fraction of walkers exiting to each state $k$ is $g_k^{(r)}(0)$, the exit probability at Laplace parameter zero.

\label{prop:laplace-reconstruction-bias:section}
\begin{proposition}[\ProofLink{prop:laplace-reconstruction-bias}]
\label{prop:laplace-reconstruction-bias}
% Suppose the full chain is nonexplosive and each state has finitely many outgoing transitions.
% Assume $\expectation[\widehat\rho^{(1)}]=p(0)$ and exact local calculations.
Given $\expectation[\widehat\rho^{(1)}]=p(0)$, subnetworks chosen as in \cref{sec:sweeping-current-population}, fixed $N$, and $t\geq0$,
\begin{equation}\label{eq:laplace-mean-bias}\begin{aligned}
 p(t)-\expectation[p_N(t)]
 &=\int_0^t P(t-u)^{\t}\expectation[g^{(N)}(u)]\,\odif u, \\
% \end{align}
% and
% \begin{align}
  % 
 \bigl\|p(t)-\expectation[p_N(t)]\bigr\|_1
 &=\int_0^t\mathbf1^{\t}\expectation[g^{(N)}(u)]\,\odif u
 =\expectation[1-\mathbf1^{\t}p_N(t)].
\end{aligned}
\end{equation}
\end{proposition}

At time $t$, the $\ell_1$ bias of the mean reconstruction equals the expected probability mass of walkers that have already completed sweep $N$. The reconstruction is asymptotically unbiased as this expected missing mass tends to zero, and the missing mass in an individual run provides a clear diagnostic for choosing $N$.
Our proof also covers almost surely finite stopping rules. If the rule uses the final exit draws, the next sweep's arrival-time distribution, with transform $b^{(N+1)}(s)$, takes the place of the final exit-time density.
For fixed subnetworks with all boundary destinations propagated, dividing $p_N(t)$ by its mass gives the distribution of $X_t$ conditional on the chain having yet to complete sweep $N$. The bias identity above applies before this normalization.

\subsection{Linear-algebraic regimes and complexity} \label{sec:complexity}
Subnetwork sweeping requires closely related linear-algebraic operations on $\truncR=R^{(r)}$.
Sweeping the walkers (\cref{sec:sweeping-current-population}) uses selected rows of $\truncR^{-1}$ or the LU factors of $\truncR$, subnetwork pruning (\cref{sec:state-shedding}) uses two linear solves and the inverse diagonal $\diagvec(\occupation)$ in \eqref{eq:exact-cut-time}, and Laplace reconstruction (\cref{sec:time-reconstruction}) uses shifted solves with $sI+\truncR^{\t}$ at $\Nq$ quadrature nodes.
The costs in \cref{tab:sweep-complexity} exclude the factorization at $s=0$ and the setup for the contour solves.
For dense Laplace reconstruction, we compute an $O(n^3)$ Hessenberg reduction of $-\truncR^{\t}$ once per sweep and reuse it across the quadrature nodes. Factoring and solving the shifted Hessenberg system then costs $O(n^2)$ per node.
For sparse Laplace reconstruction, we reuse KLU's symbolic analysis across nodes and compute a numerical factorization at each node.
% For a subnetwork of $n$ states with $m$ walkers occupying $d$ unique initial states and $\Nq$ quadrature nodes, \cref{tab:sweep-complexity} summarizes the post-factorization costs of our proposed algorithms.
We tailor the underlying factorizations and solves to three structural regimes, with detailed algorithms given in \cref{sec:computational-details}.
% Boundary sampling uses rows of $\truncR^{-1}$ or the LU factors of $\truncR=R^{(r)}$. Reconstruction uses resolvent solves with $sI+\truncR^{\t}$ at $\Nq$ quadrature nodes, and subnetwork pruning uses the inverse diagonal $\diagvec(\truncR^{-1})$ in \eqref{eq:exact-cut-time}.
% We tailor these operations to three structural regimes.
% Unpivoted dense LU chain sampling uses the stored subnetwork row order. Block-tridiagonal factorization groups states by level. The sparse pruning calculation uses Krylov iterations, and the sparse direct resolvent solves use KLU. Detailed algorithms appear in \cref{sec:computational-details}.
% \begin{enumerate}[label=\alph*., font=\bfseries]

\paragraph{Dense regime} For the unshifted solves at $s=0$, we compute a dense LU factorization of $\truncR$ (or a Cholesky factorization after reversible scaling) in $O(n^3)$ time and reuse it within the sweep.
When only $p \ll n$ states change between sweeps, we retain the previous factorization and use the Woodbury identity to update the inverse actions and inverse diagonal in $O(p n^2)$ time (\cref{sec:factor-reuse}).

\paragraph{Block-tridiagonal regime} Many chemical reaction networks and lattice processes have an integer-valued level that changes by at most $\pm 1$ at each transition.
Examples of such levels include a particular species count (in a chemical reaction network), the number of up spins (in Glauber dynamics), or the number of base pairs (in a secondary structure chemical master equation).
This physical structure may be directly exploited in our linear algebra.

Concretely, ordering states by such a level gives a block-tridiagonal rate matrix and block-bidiagonal factors.
If the largest block has width $w$, factorization costs $O(nw^2)$ and a solve with $h$ right-hand sides costs $O(hnw)$.
When consecutive subnetworks share an unchanged prefix of levels, only the changed suffix needs to be refactored (\cref{sec:block-factorization}).

\paragraph{Sparse regime} We use sparse LU to compute first-exit probabilities. For subnetwork pruning, we use preconditioned Krylov iterations to approximate the inverse actions needed to compute residence-time loss.
To avoid $n$ linear solves for $\diagvec(\occupation)$, we use the positive vectors $q=\truncR^{-1}\mathbf1$ and $r=\truncR^{-\t}\mathbf1$ to form the diagonally balanced matrix $\tilde{\truncR}=D\truncR D^{-1}$ with $D=\Diag(\sqrt{r_j/q_j})$.
The symmetric part $S=\tfrac12(\tilde{\truncR}+\tilde{\truncR}^{\t})$ is positive definite (\cref{lem:m-matrix-diagonal-scaling}).
For reversible chains, the stationary measure provides this symmetrization directly.

We then estimate $\diagvec(\occupation)$ for subnetwork pruning using Gaussian probes~\cite{Fornace2024}, combining the two-sample approximate Cholesky preconditioner \textnormal{AC(2)}~\cite{GaoKyngSpielman2026} with a Lanczos matrix-square-root approximation~\cite{Higham2008} (\cref{sec:sparse-inverse-diagonal}).
% We then estimate $\diagvec(\occupation)$ using Gaussian probes~\cite{Fornace2024}. The calculation uses the two-sample approximate Cholesky preconditioner AC(2)~\cite{GaoKyngSpielman2026} and a Lanczos matrix-square-root approximation~\cite{Higham2008}.
% The estimator is used to choose which states to remove from the subnetwork.
% Our full approach is described in \cref{sec:sparse-inverse-diagonal}.
% \end{enumerate}

\begin{table} %[!htbp]
  \centering
  \caption{Post-factorization work for one sweep on an $n$-state subnetwork with $m$ walkers, $d$ occupied initial states, and $\Nq$ Laplace quadrature nodes. Here $\nnz(L,U)=\nnz(L)+\nnz(U)$. Costs involving $\ratematrix_{\I_r,\I_r^c}$ are omitted.
  }
  \label{tab:sweep-complexity}
  \begin{tabular}{lll}
  \toprule
  Quantity computed & Sampling through $L,U$ & Solving with $\truncR$\\
  \midrule
  First-exit samples stored as counts
  & $O(\nnz(L,U))$
  & $O(d\,\nnz(L,U)+m)$\\
  First-exit samples with walker identities
  & $O(\nnz(L,U)+mn)$
  & $O(d\,\nnz(L,U)+m)$\\
  Conditional transforms at $\Nq$ shifts
  & $O\!\left(\Nq(\nnz(L,U)+mn)\right)$
  & $O\!\left(\Nq\,d\,\nnz(L,U)\right)$\\
  Distribution reconstruction
  & $O\!\left(\Nq\,\nnz(L,U)\right)$
  & $O\!\left(\Nq\,\nnz(L,U)\right)$\\
  \bottomrule
  \end{tabular}
\end{table}

\label{prop:randomized-diagonal-main:section}
\begin{proposition}[\ProofLink{prop:randomized-diagonal-main}]
\label{prop:randomized-diagonal-main}
With an $n\times h$ matrix $\Xi$ of independent standard Gaussian entries and $x^{\odot 2}$ denoting the entrywise square of $x$, the estimator
\begin{equation}\label{eq:main-randomized-diagonal-estimator}
  \widehat d\Eq h^{-1}
   (\tilde{\truncR}^{-1}S^{1/2}\Xi)^{\odot 2}\mathbf1
\end{equation}
is unbiased, i.e., $\expectation[\widehat d]=\diagvec(\occupation)$, and satisfies $(1-\epsilon)\diagvec(\occupation)\leq\widehat d\leq(1+\epsilon)\diagvec(\occupation)$ entrywise with probability at least $1-\delta$ for $0<\epsilon<1$ and $0<\delta\leq 1/2$ whenever $h\geq c\epsilon^{-2}\log(n/\delta)$ for a universal constant $c>0$.
\end{proposition}

On the event in \cref{prop:randomized-diagonal-main}, the relative error for each positive residence-time loss is at most $\epsilon/(1-\epsilon)$.
In practice, we apply $S^{1/2}$ and $\tilde{\truncR}^{-1}$ in \eqref{eq:main-randomized-diagonal-estimator} via Lanczos and preconditioned Krylov iterations (\cref{sec:sparse-inverse-diagonal}). These iterations introduce numerical error in addition to the sampling error captured by the bound.
% Assuming exact matrix actions, \Cref{prop:randomized-diagonal-main} controls the inverse-diagonal error, and hence the error in the single-state residence-time losses in \eqref{eq:exact-cut-time}, with a logarithmic number of probes for fixed accuracy and confidence. 
% (The work per probe also depends on the Lanczos depth and any iterative solves used to approximate those actions.)
Since these estimates are used only to select the pruned states in \eqref{eq:pruning-loss-upper-bound}, this approximation error affects only the efficiency of simulation and not the first-exit calculations.
% exact under \cref{eq:random-subnetwork-assumptions}.
% Selecting the $k$ smallest estimated losses then minimizes the estimated version of the separable upper bound \eqref{eq:pruning-loss-upper-bound}. Errors in these estimates can change which states are pruned and thus the cost of later sweeps. The first-exit calculation remains exact on the selected subnetwork .

% In the dense regime, one LU factorization, or one Cholesky factorization after reversible scaling, is shared across all right-hand sides and updated when the subnetwork changes locally.
% In the block regime, an integer-valued level gives a block-tridiagonal ordering; block factors, selected inverse rows, and the inverse diagonal are retained on every unchanged prefix.
% In the sparse regime, preconditioned Krylov solves provide the required actions of $\truncR^{-1}$ and $\truncR^{-\t}$.
% The inverse diagonal used to evaluate residence-time losses is estimated simultaneously with Gaussian probes, an approximate Cholesky preconditioner, and Lanczos application of a matrix square root~\cite{Higham2008}.
\section{Numerical experiments}
\label{sec:experiments}
\raggedbottom

In this section, we evaluate the empirical accuracy and scalability of subnetwork sweeping.
Overall, our benchmarks demonstrate large speedups from sharing factorizations across walkers, integrating over fast internal cycles, and exploiting matrix structure.
We compare against the stochastic simulation algorithm (SSA) and finite-state projection (FSP) methods when appropriate.

\begin{itemize}
\item Experiments on the Oregonator system show that sharing subnetwork calculations reduces wall time per walker by more than two orders of magnitude as the number of walkers grows. 
Ordering the states by level also brings the measured growth of LU factorization time close to quadratic (\cref{fig:oregonator-summary}).
\item In Michaelis--Menten kinetics, the marginals reconstructed by Laplace inversion agree closely with a reference computed on the full reachable state space.
In separate scaling tests, faster reactions and a larger reachable state space dramatically increase the cost of SSA and FSP, respectively.
In contrast, the runtime for subnetwork sweeping varies by less than a factor of two in each test (\cref{fig:michaelis-menten}).
\item For the bacteriophage-$\lambda$ switch, sweeping estimates a rare lytic-state probability with lower empirical variance than SSA at the same walker count.
Against an FSP reference on 82,071 states, the fastest measured settings with root mean square error below $4\times10^{-5}$ took $0.60$~s for sweeping and $5.42$~s for SSA per estimate (about $9\times$ faster for sweeping, \cref{fig:phage-lambda}(e)--(f)).
\item On a 9,500-state DNA folding subnetwork, randomized estimation with 64 threads evaluates residence-time loss about $490\times$ as fast as a serial dense rebuild.
For RNA duplexes, dense sweeping with 100 walkers and capacity 1,000 advances the simulation clock by up to $10^6$ times as fast as the SSA baseline (\cref{fig:reversible-laplacian}).
\end{itemize}

All benchmarks were run in serial except where explicitly specified otherwise.
See \cref{sec:supplementary-experiments,tab:experiment-setup} for benchmark settings, error definitions, and computational details.

\subsection{Shared computation and structured factorization (Oregonator)}

\begin{figure} %[!htbp]
\centering
\includegraphics[width=\textwidth]{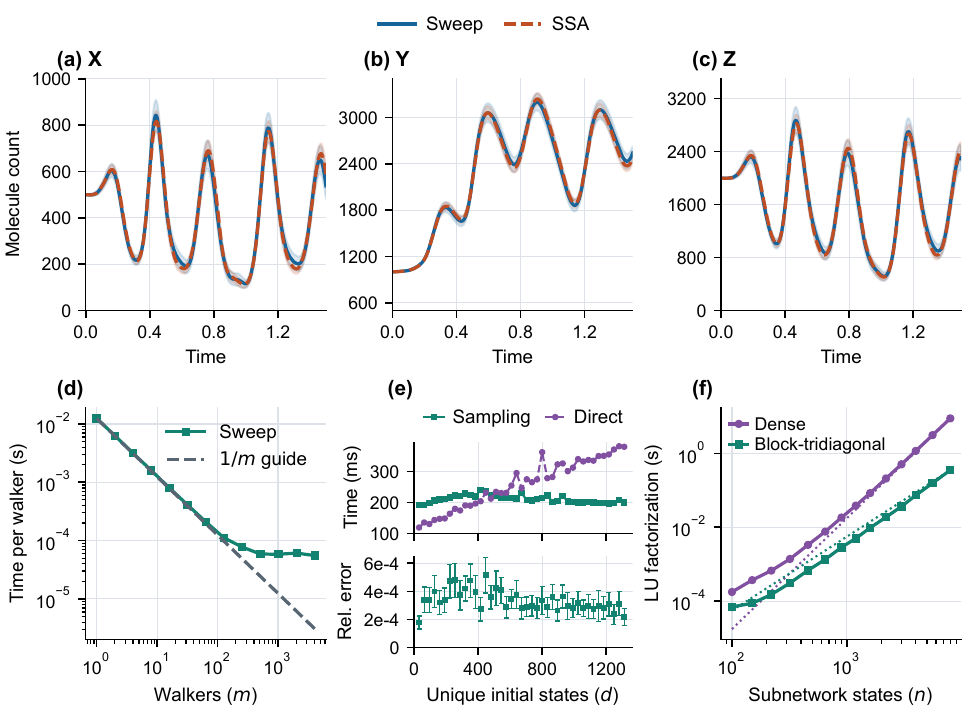} \vspace{-0.2in}
\caption{Oregonator validation and computational scaling.
\Bullet{abc} Means and pointwise 95\% confidence intervals for mean-time sweep trajectories and SSA trajectories across species $X$, $Y$, and $Z$.
\Bullet{d} Wall time per walker for sweeps starting from the same 120-state subnetwork and adapting it to the sampled exits. The dashed $1/m$ guide is anchored at the one-walker time.
\Bullet{e} Runtime of LU resolvent sampling versus direct resolvent solves (top) and mean relative transform error of sampling (bottom) as a function of the number of unique initial states $d$ on a fixed subnetwork.
\Bullet{f} LU factorization runtime versus subnetwork size $n$ for dense and level-ordered block-tridiagonal matrices; dotted lines indicate cubic and quadratic reference scaling.
}
\label{fig:oregonator-summary}
\end{figure}

The Oregonator is a stiff nonlinear oscillator that produces repeated pulses by the following reactions~\cite{Field1974-sk}:
\[
Y \xrightarrow{2Y} X,\qquad
X+Y \xrightarrow{0.1XY} \emptyset,\qquad
X \xrightarrow{104X} 2X+Z,\qquad
2X \xrightarrow{0.008X(X-1)} \emptyset,\qquad
Z \xrightarrow{26Z} Y.
\]
The mean-time estimates reproduce the timing and amplitude of the pulses in \cref{fig:oregonator-summary}(a)--(c).
The relative RMS differences from SSA, defined in \eqref{eq:numerical-error-measures}, range from $0.014$ to $0.035$ across the three species.

Sharing the cost of building and factoring the subnetwork reduces the time per walker as the ensemble grows, until the work done separately for each walker begins to dominate (\cref{fig:oregonator-summary}(d)).
When walkers occupy many distinct initial states, the cost also depends on how we use the factors. The direct method batches one right-hand side per initial state in BLAS triangular solves, which is effective when there are few such states. Passing the population through the factors becomes faster at 512 distinct initial states in this benchmark, with mean relative transform error below $6\times10^{-4}$ (\cref{fig:oregonator-summary}(e)).

Level ordering also makes the factorization itself cheaper. It gives the rate matrix a block-tridiagonal structure, reducing the measured runtime exponent from $2.92$ for dense LU to $2.28$ for block-tridiagonal LU (\cref{fig:oregonator-summary}(f)).

\subsection{Stable sweep runtimes across rates and substrate counts (Michaelis--Menten)}

\begin{figure} %[!htbp]
\centering
\includegraphics[width=\textwidth]{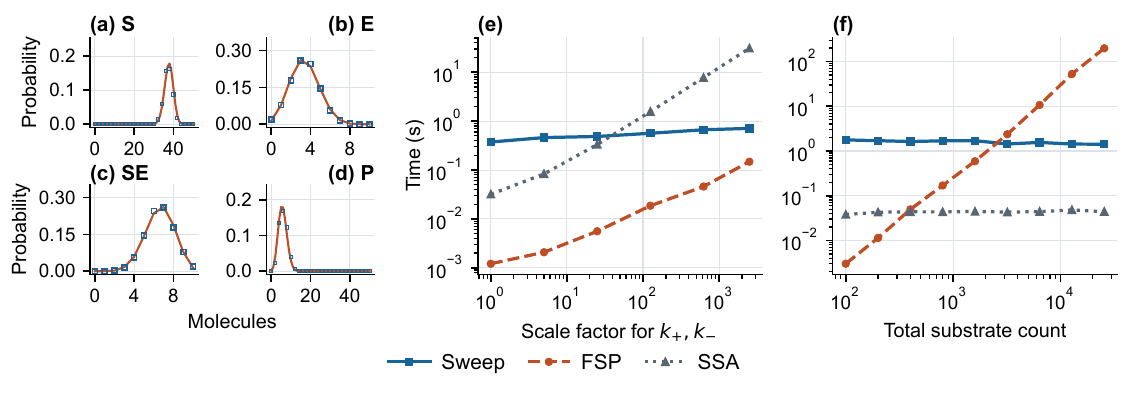} \vspace{-0.3in}
\caption{Michaelis--Menten validation and runtime scaling.
\Bullet{abcd} Marginal distributions of $S$, $E$, $SE$, and $P$ at $t=10$ from the full reachable-state reference and Laplace sweep reconstruction.
\Bullet{e} Runtime of SSA, FSP, and subnetwork sweeping as the binding and unbinding rates $k_{+}$ and $k_{-}$ are increased jointly.
\Bullet{f} Runtime of SSA, FSP, and subnetwork sweeping as the conserved substrate count $S_{\mathrm{tot}}$ (and hence the reachable state space) increases.}
\label{fig:michaelis-menten}
\end{figure}

In the Michaelis--Menten network, the substrate binds reversibly to the enzyme before catalysis produces the product.
\[
S+E \xrightleftharpoons[k_{-}]{k_{+}} SE \xrightarrow{k_c} P+E,
\qquad E+SE=E_{\mathrm{tot}},\qquad S+SE+P=S_{\mathrm{tot}}.
\]
At $t=10$, the reconstructed marginals differ from the reference by at most $2.72\times10^{-2}$ in absolute probability (\cref{fig:michaelis-menten}(a)--(d)).
For the reference and the two FSP timing tests, we enumerate the reachable states and apply the matrix exponential to the initial distribution.
The two scaling tests in \cref{fig:michaelis-menten}(e)--(f) isolate different costs.
Increasing $k_{+}$ and $k_{-}$ by a factor of 2,500 makes SSA sample more binding and unbinding cycles, while increasing $S_{\mathrm{tot}}$ from 100 to 25,600 enlarges the state space that FSP must propagate.
In panel~(e), each sweep integrates over binding and unbinding within a subnetwork at fixed product count.

We also checked reconstructed marginals against FSP for two larger models from biology, a MAPK signaling cascade and the bacteriophage-$\lambda$ regulatory switch~\cite{CaoTerebusLiang2016}. The reference calculations use 144,650 and 82,071 states, respectively (\cref{sec:biological-reaction-networks}).
A separate experiment on a bistable toggle switch shows how many internal jumps a sweep can bypass when trajectories are trapped in a metastable basin (\cref{sec:toggle-trajectories,fig:toggle-trajectories}).

\subsection{Sparse regime and simulation throughput (nucleic acid folding)}
\label{sec:reversible-laplacian}

\begin{figure} %[!htbp]
\centering
\includegraphics[width=\textwidth]{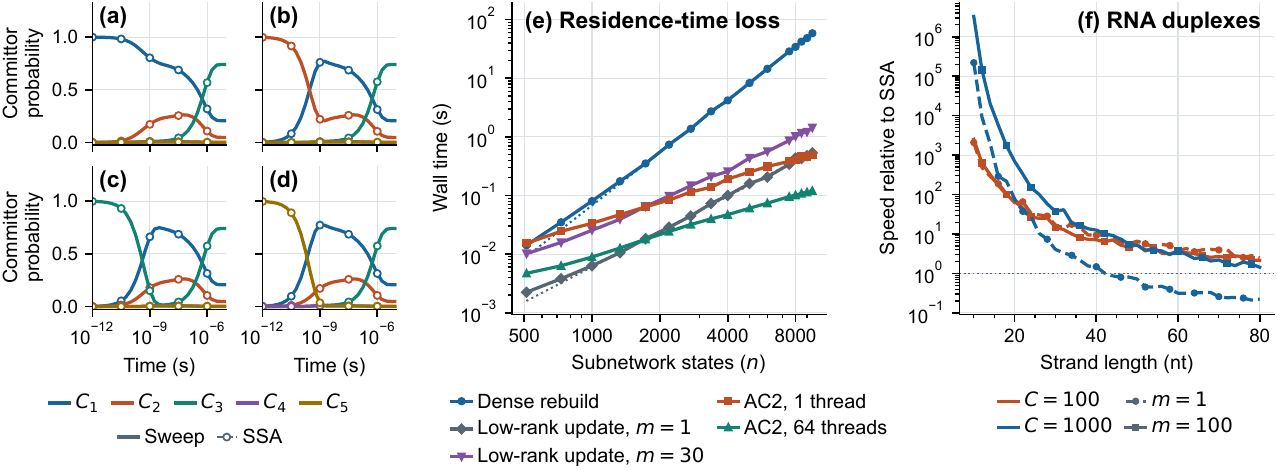}\vspace{-0.2in}
\caption{Reversible nucleic acid folding: validation, scalability, and simulation throughput.
\Bullet{abcd} Mean committor values over time for initial states in basins 1, 2, 3, and 5 of a five-macrostate DNA folding system, comparing Laplace reconstruction from subnetwork sweeps (solid curves) with SSA (dashed curves with open circles).
\Bullet{e} Wall time to evaluate single-state residence-time losses \eqref{eq:exact-cut-time} versus subnetwork size $n$, showing fitted scaling exponents for a dense rebuild ($2.89$), low-rank Woodbury updates with $m=1$ ($1.94$) and $m=30$ ($1.73$) walkers, and the randomized \textnormal{AC(2)} estimator with 1 ($1.20$) and 64 ($1.14$) threads (dotted lines: cubic and quadratic reference scaling).
\Bullet{f} Ratio of dense-sweep throughput to that of standard SSA (simulated physical time per second of wall time) versus strand length for random RNA duplexes across subnetwork capacities $C\in\{100,1{,}000\}$ and walker counts $m\in\{1,100\}$ (dotted line: equal throughput).
See \cref{sec:rna-details} for details.}
\label{fig:reversible-laplacian}
\end{figure}

On the five-macrostate reversible graph of \cite{Fornace2025}, we reconstruct the state distribution by Laplace inversion after six sweeps.
The resulting mean committor curves track both the early transfer between basins and the later redistribution, with a relative RMS difference from SSA of about $0.0045$ over the curves in \cref{fig:reversible-laplacian}(a)--(d).
\Cref{sec:rna-details} describes the DNA and RNA systems. The supplement gives the full set of macrostate comparisons in \cref{fig:reversible-laplacian-full} and a separate small-system test of Laplace inversion against a matrix exponential in \cref{fig:talbot-vs-fsp}.

On the DNA graph, reuse is most effective when few states change between sweeps. Low-rank updates save more work with the single replacement for one walker than with the larger changes observed for 30 walkers (\cref{fig:reversible-laplacian}(e)).
At 9,500 states, switching from a serial dense rebuild to the serial AC(2) estimator cuts the time by about a factor of 120, and running AC(2) on 64 threads cuts it by a further factor of four.

The RNA duplex benchmark compares how much simulated time each method advances per second of wall time. Sweeping advances its clock by the conditional mean duration of each sweep (\cref{fig:reversible-laplacian}(f)).
For short strands, a large subnetwork can cover most of a trapping basin and thereby advance the clock by a large amount in one sweep. For longer strands, the cost of the larger subnetwork can outweigh that gain when a single walker bears the full cost.
At 80 nucleotides, a single walker achieves $0.22$ times the SSA throughput with $C=1{,}000$ and $2.50$ times with $C=100$. Sharing the larger subnetwork across 100 walkers raises its throughput to $1.44$ times that of SSA.

\section{Discussion and conclusion}
\label{sec:discussion-conclusion}

Subnetwork sweeping bridges the gap between trajectory sampling and direct integration of the Kolmogorov forward equation by reducing continuous-time Markov chain simulation to a sequence of exact local first-exit problems. 
Like the stochastic simulation algorithm (SSA), the method tracks a population of walkers that explores the state space in an unbiased and sparse manner, avoiding the global enumeration that limits finite-state projection (FSP) when the reachable space is large. 
At the same time, like FSP, each sweep integrates analytically over all internal transitions within the active subnetwork, bypassing the rapid cycling and deep metastable basins that can cause step-by-step SSA trajectories to stall. 
Moreover, whereas FSP evolves a truncated distribution in physical time using matrix exponentials and treats exit mass as truncation error, subnetwork sweeping requires only linear and resolvent solves and uses the sampled exits to automatically adapt the active subnetwork to the probability flow.

% In a stiff or metastable chain, a trajectory can make many jumps before leaving a small region of the state space. A sweep accounts for those jumps in one exact first-exit sample. The Michaelis--Menten example illustrates the benefit when fast reversible reactions make individual jumps expensive to track in aggregate. The RNA duplex experiments show how the same idea applies to trapping basins, where a sweep can advance substantial physical time if the subnetwork covers most of the basin. In the Oregonator, sharing the local calculation across walkers reduces the cost per trajectory.

% The experiments give practical guidance on how to sample exits, track physical time, and choose the local linear algebra.
Our experiments provide practical guidance for matching the components of the framework to a given application.
For the sweep step itself, batched triangular solves are fastest when walkers are concentrated on a small number of initial states, while LU chain sampling is preferred once walkers spread across a substantial fraction of the subnetwork.
To track physical time, conditional mean sweep durations preserve expected hitting times under the hypotheses of \cref{thm:mean-time-hitting}. The Oregonator experiment illustrates how the same clock can approximate transient ensemble means.
On the other hand, when fluctuations must be resolved on timescales comparable to or shorter than a single sweep, Laplace reconstruction should be employed instead.
Finally, dense factorizations with low-rank updates are effective for small to intermediate subnetworks, block-tridiagonal factors exploit the $\pm1$ level structure common in reaction networks and master equations, and preconditioned solvers with randomized estimation scale the approach to large sparse graphs.

% How we account for time within a sweep depends on the quantity of interest. Under the conditions of \cref{thm:mean-time-hitting}, adding conditional mean sweep durations preserves the expected hitting time. The numerical examples show that this can also approximate transient ensemble means. When the distribution at a prescribed time is needed, we compose the local Laplace transforms and invert the result numerically.

As our benchmarks illustrate, a central practical tradeoff in subnetwork sweeping is between the physical residence time gained by enlarging a subnetwork and the linear-algebraic cost of factoring or preconditioning it. 
When a single walker traverses a high-degree landscape with short local residence times, a large subnetwork can cost more to factor than the steps it bypasses, whereas either reducing the capacity or amortizing the factorization across an ensemble of walkers restores a net speedup over SSA. 
Because our pruning procedure already evaluates both the expected residence time of the active subnetwork and the marginal contribution of each candidate state, a natural next step is to monitor the physical time advanced per wall-clock second in an online manner, adapting the subnetwork capacity and linear-algebra regime automatically during a simulation.

% A direct comparison with kinetic path sampling and superbasin kinetic Monte Carlo could measure the wall time needed to estimate the same observables at a prescribed accuracy.

% The RNA results also show why the largest subnetwork need not give the fastest simulation. The extra time gained by covering more of a basin must justify the additional work of building and factoring the subnetwork. That balance depends on how many walkers share the calculation and on the linear algebra available for the subnetwork. A natural next step is to estimate the physical time advanced per unit of computation and use that estimate to choose the capacity and solver during simulation.

\flushbottom
\ifincludesupplement
  \begingroup
\fi
\appendix
\boolfalse{STATING}
\section{Proofs of the main results}
\label{sec:proofs}

\begin{Proof}{lem:conditional-exit-time}
Starting at $i$, the density of an exit at time $u$ with last interior state $j$ is $(e^{-\truncR u})_{i,j}(\truncR\mathbf1)_j$.
Integrating to $t$ gives $(\occupation(I-e^{-\truncR t}))_{i,j}(\truncR\mathbf1)_j$.
Dividing by the probability of exit from $j$, namely $\occupation_{i,j}(\truncR\mathbf1)_j$, gives \eqref{eq:conditional-exit-time-distribution}.
\end{Proof}

\begin{Proof}{thm:mean-time-hitting}
Since the subnetworks exclude $x$ through sweep $K_x$, the first hit of $x$ occurs at the end of that sweep. Thus $\hittingtime_x=\sum_{r=1}^{K_x}\exittime_r$.
For each $r$, the event $\{K_x\geq r\}$ is known at entrance to sweep $r$. By the strong Markov property at entrance and \eqref{eq:conditional-sweep-duration}, the conditional mean of $\exittime_r$ given the history at entrance, the selected subnetwork, and the last interior state $j_r$ is $(\occupation_r^2)_{i_r,j_r}/(\occupation_r)_{i_r,j_r}$ on this event.
We write the stopped sum with indicators. Its terms are nonnegative, so we can exchange the sum and expectation and apply the tower property.
\begin{equation*}
\begin{aligned}
 \expectation[\hittingtime_x]
 &=\sum_{r\geq1}\expectation[\delta(K_x\geq r)\exittime_r] =\sum_{r\geq1}\expectation\!\left[\delta(K_x\geq r)
   \frac{(\occupation_r^2)_{i_r,j_r}}{(\occupation_r)_{i_r,j_r}}\right]
 =\expectation\!\left[\sum_{r=1}^{K_x}
   \frac{(\occupation_r^2)_{i_r,j_r}}{(\occupation_r)_{i_r,j_r}}\right].
\end{aligned}
\end{equation*}
Here the terms with $r>K_x$ are defined to be zero.
\end{Proof}

\begin{Proof}{thm:laplace-composition}
By the strong Markov property, each sweep starts afresh from its initial state $i_r$ in the selected subnetwork. At its last interior state $j_r$, the choice of exterior neighbor is independent of the interior path given $j_r$. Since the subsequent subnetwork choices depend only on boundary states and independent auxiliary randomness, conditioning on $\mathcal B_N$ renders the trajectory segments across sweeps independent, each following its local law conditioned on $(i_r,j_r)$ in $\I_r$.
Write $T_{q-1}=\sum_{r=1}^{q-1}\exittime_r$ for the time of entrance to sweep $q$. Splitting the integral at the sweep boundaries and changing variables to $u=t-T_{q-1}$ gives
{\small \begin{equation*}
 \begin{aligned}
 &\expectation\!\left[
  \int_{T_{q-1}}^{T_{q-1}+\exittime_q}e^{-st}f(X_t)\,\odif t
  \;\middle|\;\mathcal B_N
 \right] =
 \expectation\!\left[e^{-sT_{q-1}}
  \int_0^{\exittime_q}e^{-su}f(X_{T_{q-1}+u})\,\odif u
  \;\middle|\;\mathcal B_N\right]
 =\left(\prod_{r=1}^{q-1}G_r(s)\right)F_q(s).
 \end{aligned}
\end{equation*}}
Summing over $q$ gives \eqref{eq:trajectory-composition}.
\end{Proof}

\begin{Proof}{prop:truncated-rate-lu}
The nonnegative killed semigroup $e^{-\truncR t}$ has row sums $\Pr_i(\exittime>t)$ tending to zero. Since the subnetwork is finite, its infinity norm tends to zero and all eigenvalues of $\truncR$ have positive real part. Also, $\truncR^{-1}=\int_0^\infty e^{-\truncR t}\,\odif t\geq0$, so $\truncR$ is a nonsingular $M$-matrix.

Permute $\truncR$ in any order and partition the result as $N=\left[\begin{smallmatrix}a&b^{\t}\\c&D\end{smallmatrix}\right]$. Its inverse is nonnegative, so the $(1,1)$ entry of $NN^{-1}$ gives $1\leq a(N^{-1})_{1,1}$ and hence $a>0$. The Schur complement $S=D-ca^{-1}b^{\t}$ has nonpositive off-diagonal entries, and $S^{-1}$ is the nonnegative trailing block of $N^{-1}$. The new off-diagonal factor entries $b^{\t}$ and $c/a$ are nonpositive. Repeating the argument gives positive pivots and nonpositive off-diagonal entries in both factors.
\end{Proof}

\begin{Proof}{thm:factor-path-correspondence}
Let $Y=(Y_m)_{m\geq0}$ be the discrete-time jump chain obtained by removing the holding times before exit, and let $\partial$ be a cemetery state denoting exit from $\subnetwork$.
For $a=1,\ldots,n$, let $S^{[a]}$ be the Schur complement that remains after eliminating the indices $1,\ldots,a-1$ from $\truncR$.
The LU factorization without pivoting satisfies
\begin{equation}\label{eq:active-schur-factor-entries}
 S^{[a]}_{a,a}=\rawU_{a,a},
 \qquad
 S^{[a]}_{a,b}=\rawU_{a,b}\quad(b>a),
 \qquad
 S^{[b]}_{a,b}=\rawL_{a,b}\rawU_{b,b}\quad(a>b).
\end{equation}
Suppose that $a$ is the last index retained in $\uppath$.
Let $T_a=\inf\{m\geq1:Y_m\in\{a+1,\ldots,n\}\cup\{\partial\}\}$.
Eliminating the indices $1,\ldots,a-1$ from the first-step equations gives
\begin{equation*}
 \Pr(Y_{T_a}=b\mid Y_0=a)
 =\frac{-S^{[a]}_{a,b}}{S^{[a]}_{a,a}}
 =\frac{-\rawU_{a,b}}{\rawU_{a,a}},
 \qquad
 \Pr(Y_{T_a}=\partial\mid Y_0=a)=\frac{(\factorU\mathbf1)_a}{\factorU_{a,a}}.
\end{equation*}
Hence, for $\gamma^U=(a_0,\ldots,a_p)$,
\begin{equation}\label{eq:increasing-path-probability}
 \Pr(\uppath=\gamma^U\mid X_0=i)
 =\left(\prod_{r=0}^{p-1}
   \frac{-\factorU_{a_r,a_{r+1}}}{\factorU_{a_r,a_r}}\right)
  \frac{(\factorU\mathbf1)_{a_p}}{\factorU_{a_p,a_p}}
 =\Pr_U(\upchain=\gamma^U\mid \upchain_0=i).
\end{equation}

Fix $\gamma^U$ ending at $\ell$. By the strong Markov property at the first visit to $\ell$, the remaining path starts from $\ell$ and is conditioned to exit without visiting a higher index.
More generally, start at a descending index $a$ with this same condition at level $a$. Each departure from $a$ starts a trial that ends upon return to $a$, exit, or a visit above $a$.
Let $q_a$ be the probability that a trial returns to $a$. By the Markov property, $k$ returns followed by a given exit outcome of probability $w$ have probability $q_a^k w$. Summing over $k$ gives $w/(1-q_a)$. The common factor cancels when we condition on exit without visiting above $a$.

For $b<a$ to be the next descending index, the final trial must first reach $b$ through indices strictly below $b$ and then exit without visiting any index above $b$.
The first-step equations on the eliminated states give probability $-S^{[b]}_{a,b}/\truncR_{a,a}$ for the first part, since $b$ must be the first retained index reached after departure from $a$, before exit.
By the Markov property at that visit to $b$, the probability of the second part is $(\factorU\mathbf1)_b/\factorU_{b,b}$ by the preceding calculation. The remaining path from $b$ is then conditioned on this exit event, so the argument can be repeated.
For $b<a$, \eqref{eq:active-schur-factor-entries} gives $(-S^{[b]}_{a,b})(\factorU\mathbf1)_b/\factorU_{b,b}=-\rawL_{a,b}D_{b,b}=-\factorL_{a,b}$.
The other exit outcome of the final trial is a direct exit from $a$, with probability $(\truncR\mathbf1)_a/\truncR_{a,a}$.
After canceling the common $\truncR_{a,a}^{-1}$, the weights of the two types of outcome are $-\factorL_{a,b}$ and $(\truncR\mathbf1)_a$, respectively.
Since $\factorL\mathbf1=\truncR\mathbf1$, $\factorL_{a,a}=(\truncR\mathbf1)_a+\sum_{b\ne a}(-\factorL_{a,b})$ normalizes the weights. When some upper exit rates vanish, the possible descending indices lie in $\J$ and the normalization uses $\factorL_{\J,\J}\mathbf1=(\truncR\mathbf1)_\J$ as in \cref{sec:zero-factor-exits}.
Therefore, if $\gamma^L=(b_0,\ldots,b_q)$ with $b_0=\ell$ and $b_q=j$, then
\begin{equation}\label{eq:decreasing-path-probability}
\begin{split}
 &\Pr(\downpath=\gamma^L\mid\uppath=\gamma^U,X_0=i)
 =
 \left(\prod_{r=0}^{q-1}
  \frac{-\factorL_{b_r,b_{r+1}}}{\factorL_{b_r,b_r}}\right)
 \frac{(\truncR\mathbf1)_j}{\factorL_{j,j}}
 =\Pr_L(\downchain=\gamma^L\mid \downchain_0=\ell).
\end{split}
\end{equation}
Multiplying \eqref{eq:increasing-path-probability} and
\eqref{eq:decreasing-path-probability} proves
\eqref{eq:factor-path-correspondence}.
\end{Proof}

\begin{Proof}{thm:lu-factor-sampling}
Summing \eqref{eq:factor-path-correspondence} over all paths from $i$ to $\ell$ and then from $\ell$ to $j$ gives $\upboundary_{i,\ell}\downboundary_{\ell,j}$.
The definitions of $\factorU$ and $\factorL$ imply that
 $\upboundary_{i,\ell}=(\rawU^{-1})_{i,\ell}(\rawU\mathbf1)_\ell$
 and
 $\downboundary_{\ell,j}=(\rawU\mathbf1)_\ell^{-1}(\rawL^{-1})_{\ell,j}(\truncR\mathbf1)_j$.
Therefore,
\begin{equation*}
 \sum_{\ell=1}^n\upboundary_{i,\ell}\downboundary_{\ell,j}
 =\sum_{\ell=1}^n
 (\rawU^{-1})_{i,\ell}(\rawL^{-1})_{\ell,j}(\truncR\mathbf1)_j
 =\occupation_{i,j}(\truncR\mathbf1)_j.
\end{equation*}
Thus the last interior state has $(\truncR\mathbf1)_j>0$ almost surely.
Multiplying by $-\ratematrix_{j,k}/(\truncR\mathbf1)_j$ and summing over indices $j$ for which $(\truncR\mathbf1)_j>0$ gives $\bigl(-\occupation\ratematrix_{\subnetwork,\subnetwork^c}\bigr)_{i,k}$, as in \eqref{eq:lu-factor-sampling-distribution}, since $\ratematrix_{j,k}=0$ for exterior $k$ whenever $(\truncR\mathbf1)_j=0$.
\end{Proof}

\begin{Proof}{prop:factor-path-transform}
For real $s\geq0$, let $\kappa_s$ be an exponential random variable with rate $s$, independent of $X$, with $\kappa_0=\infty$.
Adding exit at rate $s$ changes the truncated rate matrix to $\truncR+sI$. By diagonal-scaling invariance we may use the normalized factors for this matrix, with the restriction in \cref{sec:zero-factor-exits} if some upper exit rates vanish.
The two triangular stages for this modified matrix give the probabilities of the increasing and decreasing paths, as in \cref{thm:factor-path-correspondence}. At the last interior state $j$, the original boundary still has total rate $(\truncR\mathbf1)_j$. Keeping only this part of the final exit rate gives the probability $p_s(\gamma)$ in \eqref{eq:factor-path-weight}.
Conditional on the original trajectory, the added clock has probability $e^{-s\exittime}$ of ringing after the original exit. Thus, for $\gamma=(\gamma^U,\gamma^L)$,
\begin{equation*}
\begin{aligned}
 p_s(\gamma)
 &=\Pr(\uppath=\gamma^U,\downpath=\gamma^L,
        \exittime<\kappa_s\mid X_0=i)\\
 &=\expectation[e^{-s\exittime}
        \delta(\uppath=\gamma^U,\downpath=\gamma^L)
        \mid X_0=i].
\end{aligned}
\end{equation*}
At $s=0$, this identity gives $p_0(\gamma)=\Pr(\uppath=\gamma^U,\downpath=\gamma^L\mid X_0=i)$. If $p_0(\gamma)=0$, the same identity gives $p_s(\gamma)=0$ for all real $s\geq0$, so these paths also contribute zero in the rational continuation.
Division by $p_0(\gamma)$ proves \eqref{eq:factor-path-conditional-transform}.

Average \eqref{eq:factor-path-conditional-transform} over the LU chain paths whose decreasing path ends at $j$.
Using \eqref{eq:lu-factor-sampling-distribution},
\begin{equation*}
\begin{aligned}
 &\expectation[\Lambda_s(\twopath)\mid
     \downchain\text{ exits at }j,\upchain_0=i] =
 \frac{\sum_{\gamma:\,\gamma^L\text{ ends at }j}p_s(\gamma)}
      {\sum_{\gamma:\,\gamma^L\text{ ends at }j}p_0(\gamma)}
 =\frac{((sI+\truncR)^{-1})_{i,j}(\truncR\mathbf1)_j}
        {\occupation_{i,j}(\truncR\mathbf1)_j}.
\end{aligned}
\end{equation*}
Equation~\eqref{eq:factor-path-transform} follows for real $s\geq0$.
Both sides are rational functions of $s$, so equality extends wherever the fixed-order factors exist.
The resolvent ratio itself is finite for $s\notin-\sigma(\truncR)$.
\end{Proof}

\begin{Proof}{prop:two-stage-lu-sweep}
First consider sampling each walker independently. Starting at its entrance $i$, a walker follows $\factorU$ until it stops at a highest index $\ell$, then follows $\factorL$ from $\ell$ until it stops at its last interior state $j$. The two stages have stopping probabilities $\upboundary_{i,\ell}$ and $\downboundary_{\ell,j}$. Summing over $\ell$ gives $\occupation_{i,j}(\truncR\mathbf1)_j$, the probability that the original chain makes its final interior visit at $j$. Conditional on this event, the first exterior state $k$ is drawn with probability $-\ratematrix_{j,k}/(\truncR\mathbf1)_j$. Thus the independent construction gives the first-exit distribution of the original chain for each walker, as in \cref{thm:lu-factor-sampling}.

In the upward pass, by the time we process a row, all walkers that can reach its index have arrived because every move comes from a smaller index. Given $q$ walkers at the row, their next choices are independent and have the same probabilities, regardless of where they entered. The numbers that stop at the row or move to each higher index therefore have the multinomial distribution with $q$ trials and those row probabilities. A single count draw consequently gives the same distribution of updated counts as $q$ separate draws. Applying this argument row by row gives the same highest-index counts as independent sampling. In the downward pass, all arrivals come from larger indices, so the same argument gives the last-interior-state counts. Finally, walkers with the same last interior state have the same probabilities of jumping to each exterior neighbor, so their exterior counts can also be drawn together. Given the entrance states, the resulting exterior population therefore has the same joint distribution of walker numbers as under independent first-exit sampling.

With the factors already available, the work per processed row is proportional to the number of outcomes in that row, counting each scalar random draw as one operation. We can draw a multinomial by a sequence of conditional binomial draws, one per outcome except the last, and add each resulting count to its destination in constant time per outcome. The upward and downward passes each visit a row at most once, so their combined cost is $O(\nnz(\factorL,\factorU))$, including the row overhead since the factors have nonzero diagonals. The exterior pass adds $O(\nnz(\ratematrix_{\I_r,\I_r^c}))$ work, one contribution per nonzero boundary rate. The bound has no additional factor for the number of occupied entrance states because each row is processed after combining all arrivals.
\end{Proof}

\begin{Proof}{lem:exact-cut-time}
Let $J=\subnetwork\setminus\{j\}$. Eliminating $(\truncR)_{J,j}$ between the $(J,J)$ and $(J,j)$ blocks of $\truncR Z=I$ gives
\[
 ((\truncR)_{J,J})^{-1}=Z_{J,J}-Z_{J,j}Z_{j,J}/Z_{j,j}.
\]
Since $\currentdistribution_j=0$, the difference of the two mean exit times in \eqref{eq:exact-cut-time} is
\[
 \currentdistribution_J^{\t}Z_{J,j}\bigl(1+Z_{j,J}\mathbf1_J/Z_{j,j}\bigr)
 = (\currentdistribution^{\t}Z)_j(Z\mathbf1)_j/Z_{j,j}.
\]
By \cref{lem:hitting-probability}, the first factor divided by $Z_{j,j}$ is the probability of hitting $j$ before exiting. The occupation identity gives $(Z\mathbf1)_j=\expectation_j[\exittime]$.
\end{Proof}

% \SubmodularPruningLoss*
\begin{Proof}{th:submodular}
Let $A\subseteq B\subseteq\subnetwork\setminus\operatorname{supp}(\rho)$ and let $j\in\subnetwork\setminus B$.
Couple all exit times using one realization of the original chain, and let $T_j$ be the first hitting time of $j$.
Removing $j$ from $\subnetwork\setminus A$ shortens the exit time by
\begin{equation}
 \exittime_{\subnetwork\setminus A}
 -\exittime_{\subnetwork\setminus(A\cup\{j\})}
 =
 \delta(T_j<\exittime_{\subnetwork\setminus A})
 \bigl(\exittime_{\subnetwork\setminus A}-T_j\bigr).
\end{equation}
Because $A\subseteq B$, we have $\exittime_{\subnetwork\setminus B}\leq\exittime_{\subnetwork\setminus A}$.
The event $\{T_j<\exittime_{\subnetwork\setminus B}\}$ is contained in $\{T_j<\exittime_{\subnetwork\setminus A}\}$.
After reaching $j$, the remaining time for $B$ is no larger than the remaining time for $A$.
Taking expectations and using $\ResidenceLoss(A)=\ResTime(\emptyset)-\ResTime(A)$ gives
\begin{equation}
 \ResidenceLoss(A\cup\{j\})-\ResidenceLoss(A)
 \geq
 \ResidenceLoss(B\cup\{j\})-\ResidenceLoss(B),
\end{equation}
which is submodularity.
Nonnegativity and monotonicity follow from $\exittime_{\subnetwork\setminus B}\leq\exittime_{\subnetwork\setminus A}$ whenever $A\subseteq B$.
Successive application to the elements of any finite added set yields the corresponding inequality for arbitrary nested removals.
\end{Proof}

\begin{Proof}{prop:laplace-reconstruction-bias}
Extend each sweep's vectors by zero. Applying $sI+\ratematrix^{\t}$ to $x^{(r)}(s)$ gives $b^{(r)}(s)$ on $\I_r$ and $-g^{(r)}(s)$ on $\I_r^c$. Form $b^{(N+1)}(s)$ from the sampled destinations of the last sweep using \eqref{eq:density-transform-recursion}. It represents when the walkers would enter the next subnetwork. Summing over the sweeps gives
\begin{equation*}
 (sI+\ratematrix^{\t})\widehat p_N(s)
 =\widehat\rho^{(1)}-b^{(N+1)}(s)
  +\sum_{r=1}^{N}\bigl(b^{(r+1)}(s)-g^{(r)}(s)\bigr).
\end{equation*}
Before drawing the exits of sweep $r$, the expected fraction exiting to $k$ is $g_k^{(r)}(0)$. The update therefore gives $b^{(r+1)}(s)$ conditional mean $g^{(r)}(s)$. Both weights vanish at destinations with zero exit probability. The event $\{N\geq r\}$ is known before drawing those exits, so the included terms in the sum have mean zero for any bounded stopping rule.

For finitely supported $y$, $\|\ratematrix^{\t}y\|_1\leq 2\sum_i |y_i|\ratematrix_{i,i}<\infty$. Integrating the backward equation gives $\Phi(s)^{\t}(sI+\ratematrix^{\t})y=y$ for $\operatorname{Re}s>0$. Applying this identity and taking expectations gives
\begin{equation*}
 \widehat p(s)-\expectation[\widehat p_N(s)]
 =\Phi(s)^{\t}\expectation[b^{(N+1)}(s)].
\end{equation*}
With a fixed $N$, or when the stopping decision is made before drawing the final exits, $\expectation[b^{(N+1)}(s)]=\expectation[g^{(N)}(s)]$.

The arrival-time weights in \eqref{eq:density-transform-recursion} are nonnegative in physical time and have total mass one. Convolving them with the local semigroup gives an occupation mass of at most one in each sweep at any time. These bounds justify exchanging expectation and the Laplace integral for bounded $N$. The convolution theorem and uniqueness give the first line of \eqref{eq:laplace-mean-bias}, with equality at every $t$ by continuity. The identity $P(t)\mathbf1=\mathbf1$ gives the second line. For stopping rules that use the final exits, the time distribution corresponding to $b^{(N+1)}(s)$ takes the place of $g^{(N)}$.

For almost surely finite $N$, apply the bounded result to $\min(N,L)$ and let $L\to\infty$. The occupation sums increase, and the terminal arrival-time distributions have unit mass and eventually coincide with the one at $N$. Monotone and bounded convergence give the result.
\end{Proof}

\begin{Proof}{prop:randomized-diagonal-main}
The columns of $Y=\tilde{\truncR}^{-1}S^{1/2}\Xi$ are independent centered Gaussian vectors with covariance
\[
 \tilde{\truncR}^{-1}S\tilde{\truncR}^{-\t}
 =\tfrac12(\tilde{\truncR}^{-1}+\tilde{\truncR}^{-\t}).
\]
Diagonal similarity with $\occupation$ gives the covariance diagonal $\diagvec(\occupation)$. Averaging the squares in row $j$ therefore gives $\expectation[\widehat d_j]=\occupation_{j,j}$. Applying \cite[Theorem~1]{Fornace2024} to this covariance gives the simultaneous bound.
\end{Proof}

\section*{Supplementary material}

The supplement contains a notation glossary, supplementary theory, computational methods, and extended numerical results (\cref{sec:notation,sec:supplementary-theory,sec:computational-details,sec:supplementary-experiments,sec:ai-review-corrections}).

\section*{Declarations}

\paragraph{Conflict of Interest}
The authors declare that they have no conflict of interest.

\paragraph{Data and Code Availability}
All algorithms were implemented in C++20 using KLU from SuiteSparse~\cite{Davis2010} for sparse direct solves, BLAS and LAPACK (via MKL) for dense linear algebra, and OpenMP for shared-memory parallelism.
The C++ implementation and benchmark examples are available in the Subsweep repository at \url{https://github.com/AdityaDendukuri/subsweep}.

\paragraph{Use of AI Tools}
Google's Gemini 4 Argon and Anthropic's Claude Opus 5.5 were used for proofreading, literature review, and textual revision before draft finalization.
More details on AI usage are in \cref{sec:ai-review-corrections}.
The authors have checked and verified the accuracy of all parts of this work and assume responsibility for all content.

\section*{Acknowledgments}

This work was supported in part by the Applied Mathematics Competitive Portfolios program and the Luis W. Alvarez Fellowship in Computing Sciences, both funded by the U.S. Department of Energy's Office of Advanced Scientific Computing Research under Contract No. DE-AC02-05CH11231.
This research used resources of the National Energy Research Scientific Computing Center (NERSC), a Department of Energy User Facility using NERSC award ASCR-ERCAP 0033070.

\bibliographystyle{siamplain}
\bibliography{bibliography}

\ifincludesupplement
  \clearpage
  \endgroup
  \boolfalse{STATING}
  \section*{Supplementary material}
  \setcounter{section}{0}
\setcounter{figure}{0}
\setcounter{table}{0}
\renewcommand{\thesection}{SM\arabic{section}}
\renewcommand{\thesubsection}{\thesection.\arabic{subsection}}
\renewcommand{\thesubsubsection}{\thesubsection.\arabic{subsubsection}}
\renewcommand{\theequation}{\thesection.\arabic{equation}}
\renewcommand{\thefigure}{SM.\arabic{figure}}
\renewcommand{\thetable}{SM.\arabic{table}}
\renewcommand{\thealgorithm}{\thesection.\arabic{algorithm}}

\section{Notation}
\label{sec:notation}

The following table collects the symbols used repeatedly in the main text and supplement; all matrices are indexed by the current subnetwork unless stated otherwise.

\begin{table}[H]
\caption{Notation used in the manuscript and supplement.}
\label{tab:notation}
\centering
\small
\begin{tabular}{>{$}l<{$} p{0.68\textwidth}}
\toprule
\text{Symbol} & \text{Meaning} \\
\midrule
\fullspace,\ \subnetwork & Full state space and current finite subnetwork.\\
% \subnetwork^c,\ -\ratematrix_{\subnetwork,\subnetwork^c},\ \truncR\mathbf1 & Exterior state set, boundary transition block, and interior exit-rate vector.\\
\ratematrix & Rate matrix in the $M$-matrix convention.\\
\truncR & Principal block of $\ratematrix$ on the subnetwork.\\
\occupation=\truncR^{-1} & Occupation matrix.\\
\exittime,\ X_{\exittime^-},\ X_{\exittime} & Exit time, last interior state, and first exterior state.\\
\hittingtime_x,\ K_x & First hitting time of state $x$ and sweep index of first exit to $x$.\\
\currentdistribution & Current distribution on the subnetwork.\\
\I_r,\ R^{(r)},\ \occupation_r & Subnetwork, truncated rate matrix, and occupation matrix at sweep $r$.\\
n,\ m,\ d & Subnetwork size $|\subnetwork|$, walker count, and number of occupied initial states.\\
% c_r,\ \widehat\rho^{(r)} & Walker count vector and empirical initial distribution $c_r/m$ at sweep $r$.\\
s,\ (sI+\truncR)^{-1} & Laplace shift parameter and shifted resolvent on the subnetwork.\\
\exittransform(s), \occupationtransform(s) & Conditional exit and occupation transforms.\\
b^{(r)}(s),\ x^{(r)}(s),\ g^{(r)}(s) & Weighted starting vector, occupation transform, and exit flux transform for sweep $r$.\\
\widehat p_N(s),\ p_N(t) & Transform and reconstructed distribution after $N$ sweeps.\\
\Contour,\ \Nq,\ (s_\nu,\omega_\nu) & Inversion contour, node count, and quadrature nodes and weights.\\
\rawL,\ \rawU & Unpivoted unit lower and upper triangular LU factors of $\truncR$.\\
\factorL,\ \factorU & Normalized LU factor rate matrices ($\truncR=\factorL\factorU$, $\factorU\mathbf1=\mathbf1$).\\
\twochain=(\upchain,\downchain) & LU chain with increasing stage $\upchain$ and decreasing stage $\downchain$.\\
\originalpath,\ \uppath,\ \downpath & Interior path and its increasing and decreasing running-maxima paths.\\
\highestindex,\ \J & Highest visited index before exit and support of $\rawU\mathbf1>0$.\\
% \upboundary,\ \downboundary & Stage-exit probability matrices for $\upchain$ and $\downchain$.\\
p_s(\gamma),\ \Lambda_s(\gamma) & Shifted LU path weight and resolvent path ratio $p_s(\gamma)/p_0(\gamma)$.\\
t^U_{i,\ell},\ t^L_{\ell,j} & Upper- and lower-factor conditional sweep-duration contributions.\\
\mathcal{T}(A),\ \mathcal{L}(A) & Expected residence time on $\subnetwork\setminus A$ and pruning loss $\mathcal{T}(\emptyset)-\mathcal{T}(A)$.\\
% \visitscore_j,\ \cutloss_j & Expected-visit score and exact single-state residence-time loss.\\
% u,\ q,\ r & Vectors $\truncR^{-\t}\currentdistribution$, $\truncR^{-1}\mathbf1$, and $\truncR^{-\t}\mathbf1$ used in pruning and scaling.\\
D,\ \tilde{\truncR},\ S & Balancing matrix $\Diag(\sqrt{r_j/q_j})$, $D\truncR D^{-1}$, and $\tfrac12(\tilde{\truncR}+\tilde{\truncR}^{\t})$.\\
% \tilde K,\ \tilde S & Approximate Cholesky factor of $S$ and preconditioned matrix $\tilde K^{-1}S\tilde K^{-\t}$.\\
% \Xi,\ h,\ \widehat d & Gaussian probe matrix, probe count, and randomized estimator of $\diagvec(\occupation)$.\\
% \Pi,\ H & Stationary diagonal $\Diag(\pi_{\subnetwork})$ and symmetric Laplacian $\Pi^{1/2}\truncR\Pi^{-1/2}$.\\
\Diag(x),\ \diagvec(A) & Diagonal matrix with diagonal $x$ and diagonal vector of $A$.\\
\nnz(\factorL,\factorU) & $\nnz(\factorL)+\nnz(\factorU)$.\\
\delta(A),\ \delta_i & $\{0,1\}$ indicator of condition $A$ and $i$th coordinate vector.\\
D_\infty,\ D_2,\ Z_2 & Maximum pointwise error, relative root-mean-square error, and root-mean-square difference standardized by sampling error.\\
\bottomrule
\end{tabular}
\end{table}

\section{Additional theoretical results}
\label{sec:supplementary-theory}

\subsection{Connecting sweeping with Gaussian elimination}

Sweeping is the probabilistic counterpart of eliminating the interior states of a subnetwork.
Indeed, the same sweep matrix appears in the block Gaussian elimination
\begin{equation}
 \ratematrix=
 \begin{bmatrix}
  I&0\\
  \ratematrix_{\subnetwork^c,\subnetwork}\occupation&I
 \end{bmatrix}
 \begin{bmatrix}
  \truncR&0\\
  0&\ratematrix_{\subnetwork^c,\subnetwork^c}
    -\ratematrix_{\subnetwork^c,\subnetwork}
     \occupation\ratematrix_{\subnetwork,\subnetwork^c}
 \end{bmatrix}
 \begin{bmatrix}
  I&\occupation\ratematrix_{\subnetwork,\subnetwork^c}\\
  0&I
 \end{bmatrix}.
\end{equation}
The upper-right factor contains the negative of the sweep matrix.

\subsection{Zero exit rows in the upper factor}
\label{sec:zero-factor-exits}

The main text assumes that $\rawU\mathbf1>0$ entrywise to avoid carrying a restricted index set through every statement.
For the general case, let
\begin{equation*}
 \J=\{a\in\{1,\ldots,n\}:(\rawU\mathbf1)_a>0\}.
\end{equation*}
Consider a positive diagonal matrix $D$ with $D_{a,a}=(\rawU\mathbf1)_a$ for $a\in\J$; its remaining diagonal entries may be any positive values.
With $\factorL=\rawL D$ and $\factorU=D^{-1}\rawU$, the rows of $\factorU$ sum to one on $\J$ and to zero outside $\J$.
The lower factor satisfies
\begin{equation*}
 \factorL_{\J,\J}\mathbf1=(\truncR\mathbf1)_\J.
\end{equation*}
The increasing chain exits at an index in $\J$.
Restricting the decreasing chain and all sums over the highest index to $\J$ gives the same path correspondence and first-exit distribution as in \MainCref{thm:factor-path-correspondence} and \MainCref{thm:lu-factor-sampling}.

\subsection{Conditional sweep duration from the LU chain}
\label{sec:factor-conditional-duration}

Conditional on the initial state $i$ and last interior state $j$, the highest visited index has distribution
\begin{equation}\label{eq:conditional-highest-index}
 \Pr(\highestindex=\ell\mid X_0=i,X_{\exittime^-}=j)
 =\frac{(\rawU^{-1})_{i,\ell}(\rawL^{-1})_{\ell,j}}{\occupation_{i,j}}.
\end{equation}

Consider $\truncR+sI=\rawL_s\rawU_s$ with $\rawL_s$ unit lower triangular.
Differentiating at $s=0$ and multiplying by the triangular inverses gives
\begin{equation}\label{eq:lu-factor-derivative-split}
 \begin{aligned}
 I
 &=\left.\odv{\rawL_s}{s}\right|_{s=0}\rawU
   +\rawL\left.\odv{\rawU_s}{s}\right|_{s=0},\\
 \rawL^{-1}\rawU^{-1}
 &=\left.\rawL^{-1}\odv{\rawL_s}{s}\right|_{s=0}
   +\left.\odv{\rawU_s}{s}\rawU^{-1}\right|_{s=0}.
 \end{aligned}
\end{equation}
Because $\rawL_s$ is unit lower triangular, the first term on the right in the second line is strictly lower triangular and the second is upper triangular.
Thus, these terms equal $\operatorname{tril}(\rawL^{-1}\rawU^{-1},-1)$ and $\operatorname{triu}(\rawL^{-1}\rawU^{-1})$, respectively.
Differentiation of the two inverses gives
\begin{equation}\label{eq:inverse-factor-derivatives}
 -\left.\odv{}{s}\rawU_s^{-1}\right|_{s=0}
 =\left.\rawU^{-1}\odv{\rawU_s}{s}\rawU^{-1}\right|_{s=0},
 \qquad
 -\left.\odv{}{s}\rawL_s^{-1}\right|_{s=0}
 =\left.\rawL^{-1}\odv{\rawL_s}{s}\rawL^{-1}\right|_{s=0}.
\end{equation}

The duration contributions $t^U_{i,\ell}$ and $t^L_{\ell,j}$ are defined in \MainEqref{eq:factor-duration-definitions}.
Substituting the triangular parts into \eqref{eq:inverse-factor-derivatives} gives formulas that use only the factors at $s=0$:
\begin{equation}\label{eq:two-stage-duration-contributions}
 \begin{aligned}
 t^{U}_{i,\ell}
 &=\frac{\bigl[\rawU^{-1}\operatorname{triu}(\rawL^{-1}\rawU^{-1})\bigr]_{i,\ell}}
   {(\rawU^{-1})_{i,\ell}},\\
 t^{L}_{\ell,j}
 &=\frac{\bigl[\operatorname{tril}(\rawL^{-1}\rawU^{-1},-1)\rawL^{-1}\bigr]_{\ell,j}}
   {(\rawL^{-1})_{\ell,j}}.
 \end{aligned}
\end{equation}
Here $\operatorname{triu}$ retains the upper triangular part, including the diagonal, and $\operatorname{tril}(\cdot,-1)$ retains the strictly lower triangular part.
Given $X_0=i$, highest visited index $\ell$, and last interior state $j$, these ratios give the expected physical times before and after the end of the last visit to $\ell$, respectively.
(They are not mean holding times of the auxiliary chains.)

To see this, split the trajectory at an observation time before exit and write $k$ and $m$ for the highest indices already visited and still to be visited, including the state at the observation time in both parts.
The expected occupation at state $a$ with past maximum $k$ is $(\rawU^{-1})_{i,k}(\rawL^{-1})_{k,a}$, obtained by subtracting the occupation matrix on the first $k-1$ states from that on the first $k$ states, extending both by zero.
The remaining path from $a$ has maximum $m$ and last state $j$ with probability $(\rawU^{-1})_{a,m}(\rawL^{-1})_{m,j}(\truncR\mathbf1)_j$ by \MainEqref{eq:factor-chain-exit-distributions}.
By the Markov property at the observation time, multiplying these factors and summing over $a$ gives the expected time with maxima $(k,m)$ and last state $j$:
\[
 (\rawU^{-1})_{i,k}(\rawL^{-1}\rawU^{-1})_{k,m}(\rawL^{-1})_{m,j}(\truncR\mathbf1)_j .
\]
Before the last departure from $\ell$ we have $k\leq m=\ell$, and afterward $m<k=\ell$.
Summing over these two regions and dividing by $(\rawU^{-1})_{i,\ell}(\rawL^{-1})_{\ell,j}(\truncR\mathbf1)_j$ gives the ratios in \eqref{eq:two-stage-duration-contributions}.

\begin{proof}[Proof of \MainCref{thm:factor-sweep-duration}]
Let $a_\ell(s)=(\rawU_s^{-1})_{i,\ell}(\rawL_s^{-1})_{\ell,j}$. We sum over $\ell$ with $a_\ell(0)>0$.
For real $s\geq0$, $a_\ell(s)(\truncR\mathbf1)_j$ is the probability of reaching highest index $\ell$ and leaving through the original boundary from $j$ before an independent rate-$s$ clock rings, by \MainEqref{eq:factor-chain-exit-distributions} applied with the added killing rate. Hence indices with $a_\ell(0)=0$ contribute zero to the derivative.
The product rule implies
\begin{equation*}
 \begin{aligned}
 -a_\ell'(0)
 &=-\left.\odv{}{s}(\rawU_s^{-1})_{i,\ell}\right|_{s=0}(\rawL^{-1})_{\ell,j}
   -(\rawU^{-1})_{i,\ell}\left.\odv{}{s}(\rawL_s^{-1})_{\ell,j}\right|_{s=0}\\
 &=a_\ell(0)\left(t^{U}_{i,\ell}+t^{L}_{\ell,j}\right).
 \end{aligned}
\end{equation*}
Differentiating $((\truncR+sI)^{-1})_{i,j}=\sum_\ell a_\ell(s)$ at $s=0$ and dividing by $\occupation_{i,j}$ gives
\begin{equation*}
 \frac{(\truncR^{-2})_{i,j}}{\occupation_{i,j}}
 =\sum_{\ell:\,a_\ell(0)>0}
 \frac{(\rawU^{-1})_{i,\ell}(\rawL^{-1})_{\ell,j}}{\occupation_{i,j}}
 \left(t^{U}_{i,\ell}+t^{L}_{\ell,j}\right).
\end{equation*}
The weights on the right are the probabilities in \eqref{eq:conditional-highest-index}.
By \MainEqref{eq:conditional-sweep-duration}, the left side is the expected time to leave the subnetwork given starting state $i$ and last interior state $j$.
\end{proof}

\begin{corollary}
\label{cor:factor-mean-time-hitting}
Under the assumptions of \MainCref{thm:mean-time-hitting}, let $\ell_r$ be the highest index sampled during sweep $r$.
Then
\begin{equation}\label{eq:factor-expected-hitting-time}
 \expectation[\hittingtime_x]
 =
 \expectation\!\left[
 \sum_{r=1}^{K_x}
 \left(t^U_{i_r,\ell_r}+t^L_{\ell_r,j_r}\right)
 \right].
\end{equation}
\end{corollary}

\begin{proof}
At the start of sweep $r$ we know whether the target has already been reached, so the event $\{K_x\geq r\}$ is determined before the exit is sampled. On that event, condition on the subnetwork and endpoints $i_r,j_r$. By \MainCref{thm:factor-sweep-duration}, the conditional mean of the two factor contributions is $(\occupation_r^2)_{i_r,j_r}/(\occupation_r)_{i_r,j_r}$. Taking expectations and summing gives
\[
 \expectation\!\left[\sum_{r=1}^{K_x}(t^U_{i_r,\ell_r}+t^L_{\ell_r,j_r})\right]
 =\expectation\!\left[\sum_{r=1}^{K_x}
       \frac{(\occupation_r^2)_{i_r,j_r}}{(\occupation_r)_{i_r,j_r}}\right]
 =\expectation[\hittingtime_x],
\]
where the last equality is \MainEqref{eq:expected-hitting-time}.
\end{proof}

For real $s>0$, let $\truncR+sI=\rawL_s\rawU_s$, where $\rawL_s$ is unit lower triangular.
Every entry of $\rawU_s\mathbf1$ is positive, so let
\begin{equation}
 D_s=\Diag(\rawU_s\mathbf1),
 \qquad
 \factorL_s=\rawL_sD_s,
 \qquad
 \factorU_s=D_s^{-1}\rawU_s.
\end{equation}
Then $\truncR+sI=\factorL_s\factorU_s$ and $\factorU_s\mathbf1=\mathbf1$.
Hence $\factorL_s\mathbf1=\truncR\mathbf1+s\mathbf1$.
At $s=0$, the corresponding identity is $\factorL_{\J,\J}\mathbf1=(\truncR\mathbf1)_\J$ when some upper exit rates vanish.
The additional exit rate $s$ represents absorption by the shift before the original boundary is reached.
For complex $s$, evaluate \MainEqref{eq:factor-path-weight} using the unscaled factors wherever the fixed-order factorization exists.

\subsection{Bridge and occupation identities}
\label{sec:conditional-bridges}

In this section, we prove several auxiliary results on the statistics of the sweeping process:
\begin{itemize}
  \item In \cref{lem:conditional-state-before-exit}, we characterize the distribution of a walker at an intermediate time given the sweep duration and initial state.
  \item In \cref{lem:conditional-occupation}, we compute the expected accumulated value of an observable given the initial and last interior states.
  \item In \cref{lem:conditional-occupation-covariance}, we give the joint second moment of two such accumulated observables, from which their conditional covariance follows.
  \item In \cref{lem:hitting-probability}, we derive the probabilities for a state in the subnetwork to be reached before exit.
\end{itemize}

\begin{lemma}
\label{lem:conditional-state-before-exit}
For $0\leq h<t$ and $(e^{-\truncR t})_{i,j}(\truncR\mathbf1)_j>0$,
\begin{equation}\label{eq:conditional-state-before-exit}
 \Pr(X_h=a\mid \exittime=t,X_{\exittime^-}=j,X_0=i)
 =\frac{(e^{-\truncR h})_{i,a}(e^{-\truncR(t-h)})_{a,j}}
        {(e^{-\truncR t})_{i,j}}.
\end{equation}
\end{lemma}

\begin{proof}
For a path starting at $i$, the factor $(e^{-\truncR h})_{i,a}$ is the probability of reaching $a$ at time $h$ before exit. Conditional on this event, the Markov property gives $(e^{-\truncR(t-h)})_{a,j}$ for the probability of being at $j$ at time $t$ while still inside. Multiplying by the exit rate at $j$, we obtain the joint density for the event $X_h=a$ and exit at time $t$ from $j$,
$(e^{-\truncR h})_{i,a}(e^{-\truncR(t-h)})_{a,j}(\truncR\mathbf1)_j$.
Summing over $a$ gives $(e^{-\truncR t})_{i,j}(\truncR\mathbf1)_j$, and division gives \eqref{eq:conditional-state-before-exit}.
\end{proof}

Consequently, the mean occupation of an observable along a bridge of duration $t$ is
\begin{equation}\label{eq:fixed-duration-bridge-occupation}
 \expectation\!\left[\left.
 \int_0^t f(X_h)\,\odif h
 \,\right|\exittime=t,X_{\exittime^-}=j,X_0=i\right]
 =
 \frac{\displaystyle
 \int_0^t
 \bigl(e^{-\truncR h}\Diag(f)e^{-\truncR(t-h)}\bigr)_{i,j}\,\odif h}
 {(e^{-\truncR t})_{i,j}}.
\end{equation}
Marginalizing over $\tau$ gives the following lemma.
\begin{lemma}
\label{lem:conditional-occupation}
Let $f\colon\subnetwork\to\mathbb R$, and suppose that $\Pr(X_{\exittime^-}=j\mid X_0=i)>0$.
Then
\begin{equation}\label{eq:conditional-occupation}
 \expectation\!\left[\left.\int_0^\exittime f(X_t)\,\odif t\,\right|\substack{X_0=i,\\X_{\exittime^-}=j}\right]
 =\frac{(\occupation\Diag(f)\occupation)_{i,j}}{\occupation_{i,j}}.
\end{equation}
\end{lemma}

\begin{proof}
Conditioning on $X_t=a$ and using the last-interior-state distribution gives
\begin{equation*}
\begin{aligned}
 &\expectation\!\left[\left.\int_0^\exittime f(X_t)\,\odif t\,\right|\substack{X_0=i,\\X_{\exittime^-}=j}\right]
 =\frac{1}{(\truncR\mathbf1)_j\occupation_{i,j}}
   \int_0^\infty\sum_{a\in\subnetwork}
   f(a)(e^{-\truncR t})_{i,a}(\truncR\mathbf1)_j\occupation_{a,j}\,\odif t,
\end{aligned}
\end{equation*}
which is \eqref{eq:conditional-occupation}.
\end{proof}

As a special case, taking $f(a)=\delta(a=b)$ in \eqref{eq:conditional-occupation} gives
\begin{equation}
 \expectation\!\left[\left.\int_0^\exittime\delta(X_t=b)\,\odif t\,\right|\substack{X_0=i,\\X_{\exittime^-}=j}\right]
 =\frac{\occupation_{i,b}\occupation_{b,j}}{\occupation_{i,j}}.
\end{equation}

Covariances of occupation times follow by similar logic.
\begin{lemma}
\label{lem:conditional-occupation-covariance}
For observables $f,g\colon\subnetwork\to\mathbb R$, define
$A_f=\int_0^\exittime f(X_t)\,\odif t$ and define $A_g$ analogously.
If $\Pr(X_{\exittime^-}=j\mid X_0=i)>0$, then
\begin{equation}\label{eq:conditional-occupation-second-moment}
 \expectation[A_fA_g\mid X_0=i,X_{\exittime^-}=j]
 =
 \frac{
 \bigl(
 \occupation\Diag(f)\occupation\Diag(g)\occupation
 +\occupation\Diag(g)\occupation\Diag(f)\occupation
 \bigr)_{i,j}}
 {\occupation_{i,j}}.
\end{equation}
The covariance follows by subtracting the product of the two means from
\eqref{eq:conditional-occupation}.
\end{lemma}

\begin{proof}
Let $P(t)=e^{-\truncR t}$ be the transition matrix for paths that have not yet exited. For $r<s$, weight the path by $f(X_r)g(X_s)$. The Markov property gives
\begin{equation*}
 \begin{aligned}
 &\expectation\!\left[f(X_r)g(X_s)\delta(s<\exittime,\,X_{\exittime^-}=j)\mid X_0=i\right] \\
 &\qquad=\bigl(P(r)\Diag(f)P(s-r)\Diag(g)\occupation\bigr)_{i,j}(\truncR\mathbf1)_j.
 \end{aligned}
\end{equation*}
Here $\occupation_{b,j}(\truncR\mathbf1)_j$ is the probability of a final interior visit at $j$ given that the path is at $b$ at time $s$ and has yet to exit. Integrate over $r>0$ and $s-r>0$ using $\int_0^\infty P(t)\,\odif t=\occupation$. The region $s<r$ gives the same product with $f$ and $g$ exchanged. Dividing the sum by the probability $\occupation_{i,j}(\truncR\mathbf1)_j$ of the conditioning event gives \eqref{eq:conditional-occupation-second-moment}.
\end{proof}

We finally characterize the probability of reaching a given state in the subnetwork before exit.
\begin{lemma}
\label{lem:hitting-probability}
For $i,a\in\subnetwork$,
\begin{equation}\label{eq:hitting-probability}
 \Pr(\hittingtime_a<\exittime\mid X_0=i)
 =\frac{\occupation_{i,a}}{\occupation_{a,a}}
\end{equation}
and, for $k \in \I^c$
\begin{equation}\label{eq:escape-before-hitting}
 \Pr(X_{\exittime}=k,\exittime<\hittingtime_a\mid X_0=i)
 =
 -\sum_{b\in\subnetwork}
 \left(
 \occupation_{i,b}
 -\frac{\occupation_{i,a}\occupation_{a,b}}{\occupation_{a,a}}
 \right)
 \ratematrix_{b,k}.
\end{equation}
\end{lemma}

\begin{proof}
The strong Markov property at $\hittingtime_a$ gives
\begin{equation*}
 \occupation_{i,a}
 =\Pr(\hittingtime_a<\exittime\mid X_0=i)\occupation_{a,a}.
\end{equation*}
Since $\occupation_{a,a}>0$, division proves \eqref{eq:hitting-probability}.

An exit to $k$ occurs either before or after the first hit of $a$, since $a\in\subnetwork$ and $k\in\I^c$.
Applying the strong Markov property at $\hittingtime_a$ on $\{\hittingtime_a<\exittime\}$ gives
\begin{equation*}
 \begin{aligned}
 \Pr(X_{\exittime}=k,\exittime<\hittingtime_a\mid X_0=i)
 &=\Pr(X_{\exittime}=k\mid X_0=i)\\
 &\quad-\Pr(\hittingtime_a<\exittime\mid X_0=i)
         \Pr(X_{\exittime}=k\mid X_0=a).
 \end{aligned}
\end{equation*}
Substituting the first-exit probabilities from \MainEqref{eq:exterior-exit-distribution}
and the hitting probability from \eqref{eq:hitting-probability} gives \eqref{eq:escape-before-hitting}.
\end{proof}

\section{Computational methods}
\label{sec:computational-details}

In \MainCref{sec:algorithms} of the main text, we state the matrix operations needed by the sweep algorithm without specifying how we handle repeated right-hand sides and changes between subnetworks.
In this supplement, we give those implementation details using factorizations, batched solves, and low-rank updates for $\occupation=\truncR^{-1}$ and the resolvent $(sI+\truncR)^{-1}$.
We use dense factors for small unstructured subnetworks, block factors when a level ordering gives narrow block bandwidth, and sparse preconditioned solves once either factor becomes too expensive to store.
Standard batched solves are preferable for a few occupied entrances in the dense and block regimes.
LU chain sampling is intended for populations spread over many entrances.

In the derivation, we treat local and boundary vectors as full-dimensional vectors supported on their current state sets.
We store only their nonzero entries and use state-index maps when accumulating the reconstructed distribution.
With this convention, we keep zero padding in $\fullspace$ out of the algorithms.

\subsection{LU chain algorithms}
\label{sec:factor-and-reuse-algorithms}
\label{sec:factor-implementation}

\paragraph{Standard and LU sweeping}
We contrast standard and LU sweeping procedures in \cref{alg:subsweep-standard,alg:subsweep-lu}, respectively.
In both algorithms, $q$ is the number of walkers at the state being processed, and $a\sim\mathrm{Mult}(q,p)$ allocates those walkers among the outcomes of $p$.
For standard sweeping, the first-exit probabilities from $x$ are given by \MainEqref{eq:exterior-exit-distribution}. We compute them by a transposed solve:
\begin{equation*}
 (R^{(r)})^{\t}v_x=\delta_x,
 \qquad p_x=-\ratematrix_{\I_r,\I_r^c}^{\t}v_x.
\end{equation*}
For either triangular factor $F\in\{\factorU,\factorL\}$, the allocation at row $x$ uses
\begin{equation*}
 p_x^F(y)=\frac{-F_{x,y}}{F_{x,x}}\quad(y\ne x),
 \qquad p_x^F(\text{stop})=\frac{(F\mathbf1)_x}{F_{x,x}}.
\end{equation*}
At each occupied row, we combine all arrivals before drawing the allocation and send each group to its sampled destination. The groups that stop in the upward pass start the downward pass. For walkers that stop in the downward pass at $x$, the probability of exiting to $k\in\I_r^c$ is $p_x^{\mathrm{ext}}(k)=-\ratematrix_{x,k}/(R^{(r)}\mathbf1)_x$, as in \MainCref{thm:lu-factor-sampling}.

% \begin{nolinenumbers}
\par\smallskip\noindent
\begin{minipage}[t]{0.48\linewidth}
\vspace{0pt}
\let\sweepnumber\thealgorithm
\renewcommand{\thealgorithm}{\sweepnumber a}
\let\sweepanchor\theHalgorithm
\renewcommand{\theHalgorithm}{\sweepanchor.a}
\begin{algorithm}[H]
\caption{Standard sweeping}
\label{alg:subsweep-standard}
\raggedright
\begin{algorithmic}[1]
\REQUIRE Initial walker states and a stopping rule
\STATE $r\gets1$.
\WHILE{the stopping rule is not met}
  \STATE Choose $\I_r$ and form $R^{(r)}$.
  \STATE Prepare or update the factorization.
  \FOR{each occupied entrance $x$}
    \STATE Compute $p_x$ by a transposed solve.
    \STATE Draw $a\sim\mathrm{Mult}(q,p_x)$ to allocate walkers to exterior states.
  \ENDFOR
  \STATE Move walkers to the sampled states.
  \STATE $r\gets r+1$.
\ENDWHILE
\end{algorithmic}
\end{algorithm}
\end{minipage}\hfill%
\begin{minipage}[t]{0.48\linewidth}
\vspace{0pt}
\addtocounter{algorithm}{-1}
\let\sweepnumber\thealgorithm
\renewcommand{\thealgorithm}{\sweepnumber b}
\let\sweepanchor\theHalgorithm
\renewcommand{\theHalgorithm}{\sweepanchor.b}
\begin{algorithm}[H]
\caption{Two-stage LU sweeping}
\label{alg:subsweep-lu}
\raggedright
\begin{algorithmic}[1]
\REQUIRE Initial walker states and a stopping rule
\STATE $r\gets1$.
\WHILE{the stopping rule is not met}
  \STATE Choose $\I_r$ and form $R^{(r)}$.
  \STATE Prepare or update $\factorL,\factorU$.
  \STATE Group walkers by entrance state.
  \STATE Upward pass $a\sim\mathrm{Mult}(q,p_x^{\factorU})$.
  \STATE Downward pass $a\sim\mathrm{Mult}(q,p_x^{\factorL})$.
  \STATE At each occupied last interior state $x$, draw $a\sim\mathrm{Mult}(q,p_x^{\mathrm{ext}})$.
  \STATE Move walkers to the sampled states.
  \STATE $r\gets r+1$.
\ENDWHILE
\end{algorithmic}
\end{algorithm}
\end{minipage}\par\smallskip
% \end{nolinenumbers}

In more detail, \cref{alg:two-stage-factor-sweep} implements the LU chain sampling as described in \MainCref{sec:factor-sampling} for walkers stored individually or as counts.
At one state index, per-walker storage uses independent categorical draws.
Count storage uses the equivalent multinomial draw.
The multinomial draw has the count distribution obtained from the corresponding independent categorical draws, even though it does not retain individual walker labels.

\begin{algorithm}[H]
\caption{Sweeping using LU chain sampling}
\label{alg:two-stage-factor-sweep}
\begin{algorithmic}[1]
\REQUIRE Triangular factors $\factorU,\factorL$ and $\J$ from \cref{sec:zero-factor-exits}, and entrance trajectories grouped by state index
\STATE Store each group either by individual walker identities or by its count.
\STATE Let $a$ contain the entrance groups, and set the highest-index groups $h\leftarrow0$.
\FOR{$r=1,\ldots,n$}
  \STATE Allocate $a_r$ among exit at $r$ and moves to $b>r$ using the rates in row $r$ of $\factorU$, by categorical draws for individual trajectories or one multinomial draw for a count.
  \STATE Add the exiting group to $h_r$, add each moving group to $a_b$, and clear $a_r$.
\ENDFOR
\STATE $a\leftarrow h$ and set the last-interior-state groups $c\leftarrow0$.
\FOR{$r\in\J$ in decreasing order}
  \STATE Allocate $a_r$ among exit at $r$ and moves to $b\in\J$ with $b<r$ using row $r$ of $\factorL_{\J,\J}$, by categorical draws for individual trajectories or one multinomial draw for a count.
  \STATE Add the exiting group to $c_r$, add each moving group to $a_b$, and clear $a_r$.
\ENDFOR
\STATE Retain the highest index $\ell$ and the transitions of the two chains only when needed.
\RETURN The last interior state of each retained trajectory or the counts $c$.
\end{algorithmic}
\end{algorithm}

Finally, \cref{alg:factor-path-transform} evaluates conditional transforms on the paths retained by the two triangular passes.

\begin{algorithm}[H]
\caption{Conditional transforms from the two triangular chains}
\label{alg:factor-path-transform}
\begin{algorithmic}[1]
\REQUIRE $m$ LU chain paths, each stored with its initial state $i$, last interior state $j$, and triangular transitions
\REQUIRE Laplace shifts $s_1,\ldots,s_{\Nq}$ outside $\mathcal E_{\mathrm{LU}}$ from \MainCref{sec:factor-sampling}
\FOR{$\nu=1,\ldots,\Nq$}
  \STATE Factor $\truncR+s_\nu I=\rawL_{s_\nu}\rawU_{s_\nu}$ and evaluate \MainEqref{eq:factor-path-weight} with the unscaled factors.
  \FOR{each stored path $\gamma$ with entrance $i$ and last interior state $j$}
    \STATE Add $\Lambda_{s_\nu}(\gamma)$ to the sample sum for $(i,j)$.
  \ENDFOR
  \STATE Divide each sum by the number of stored paths with the corresponding pair $(i,j)$.
\ENDFOR
\RETURN Estimates of $\exittransform(s_\nu)$ for the observed entrance and last interior pairs $(i,j)$.
\end{algorithmic}
\end{algorithm}

\subsection{Multiple current states}
\label{sec:multiple-current-states}

We now describe in more detail how we implement standard sweeping with multiple walkers.
We group their distinct current states and use one factorization for the entire collection.
Let $i_1,\ldots,i_d$ be these states.
From two batched transpose solves, we obtain
\begin{equation}\label{eq:current-state-block-solves}
\begin{aligned}
 \truncR^{\t} Y&=\begin{bmatrix}\delta_{i_1}&\cdots&\delta_{i_d}\end{bmatrix},\\
 \truncR^{\t} W&=Y.
\end{aligned}
\end{equation}
The entries satisfy $Y_{j,k}=\occupation_{i_k,j}$ and $W_{j,k}=(\occupation^2)_{i_k,j}$.
Hence, for $k=1,\ldots,d$,
\begin{equation}
 \Pr(X_{\exittime^-}=j\mid X_0=i_k)=(\exitR\mathbf1)_j Y_{j,k},
 \qquad
 \expectation[\exittime\mid X_0=i_k,X_{\exittime^-}=j]=\frac{W_{j,k}}{Y_{j,k}}.
\end{equation}
The two solves compute the required columns of $\occupation^{\t}$ and $(\occupation^2)^{\t}$.

When several walkers have the same current state, we reuse the same columns of $Y$ and $W$ within the sweep.
Across sweeps, we can instead update a current-state row, as measured in panel (c) of \cref{fig:computational-scaling}.

\FloatBarrier
\subsection{Randomized inverse-diagonal estimator}
\label{sec:sparse-inverse-diagonal}

To estimate residence-time losses in the sparse regime, we scale $\truncR$ so that its symmetric part is positive definite and express each inverse diagonal entry as a squared row norm.
We establish both facts in this subsection.
Let
\begin{equation}\label{eq:m-matrix-diagonal-scaling}
\begin{aligned}
 q&\Eq\truncR^{-1}\mathbf1,
 &r&\Eq\truncR^{-\t}\mathbf1,
 &W&\Eq\Diag(r_j/q_j),\\
 D&\Eq\Diag\!\left(\sqrt{r_j/q_j}\right),
 &\tilde{\truncR}&\Eq D\truncR D^{-1},
 &S&\Eq\tfrac12(\tilde{\truncR}+\tilde{\truncR}^{\t}).
\end{aligned}
\end{equation}
Both $q$ and $r$ are positive because $\truncR$ is a nonsingular $M$-matrix.

\begin{lemma}
\label{lem:m-matrix-diagonal-scaling}
The symmetric matrix $S$ in \eqref{eq:m-matrix-diagonal-scaling} is positive definite.
\end{lemma}

\begin{proof}
Let $A=W\truncR+\truncR^{\t}W$.
Since $Wq=r$,
\begin{equation*}
 Aq=W\mathbf1+\truncR^{\t}r=W\mathbf1+\mathbf1>0.
\end{equation*}
The matrix $A$ is a symmetric $Z$-matrix, so the existence of a positive $q$ with $Aq>0$ makes it a nonsingular symmetric $M$-matrix and hence positive definite.
The identity $2DSD=A$ proves the result by congruence.
\end{proof}

We compute an approximate Cholesky factor $S\approx\tilde K\tilde K^{\t}$ and let
\begin{equation}\label{eq:approximate-cholesky-s}
 \tilde{S}\Eq\tilde K^{-1}S\tilde K^{-\t}.
\end{equation}
Although the factor is approximate, $S=\tilde K\tilde S\tilde K^{\t}$ holds exactly by construction.
Hence
\begin{equation}\label{eq:implicit-inverse-factorization}
 \tilde{\truncR}^{-1}S\tilde{\truncR}^{-\t}
 =\left(\tilde{\truncR}^{-1}\tilde K\tilde{S}^{1/2}\right)
  \left(\tilde{\truncR}^{-1}\tilde K\tilde{S}^{1/2}\right)^{\t}.
\end{equation}
Taking row norms in \eqref{eq:implicit-inverse-factorization} and applying a standard Gaussian vector gives
\begin{equation}\label{eq:randomized-diagonal-identity}
 \occupation_{j,j}
 =\left\|\delta_j^{\t}\tilde{\truncR}^{-1}
             \tilde K\tilde{S}^{1/2}\right\|_2^2
 =\expectation_z\!\left[
   \left(\delta_j^{\t}\tilde{\truncR}^{-1}
         \tilde K\tilde{S}^{1/2}z\right)^2\right],
 \qquad z\sim\mathcal N(0,I).
\end{equation}

For $h$ independent probes collected in $\Xi$, let
\begin{equation}\label{eq:randomized-diagonal-estimator}
 Y\Eq\tilde{\truncR}^{-1}\tilde K\tilde S^{1/2}\Xi,
 \qquad
 \widehat d\Eq\frac1hY^{\otwo}\mathbf1,
 \qquad
 \Xi_{j,k}\overset{\mathrm{iid}}{\sim}\mathcal N(0,1).
\end{equation}
The columns of $\tilde K\tilde S^{1/2}\Xi$ are independent centered Gaussians with covariance $\tilde K\tilde S\tilde K^{\t}=S$. Thus the exact preconditioned construction has the same distribution as the sketch using $S^{1/2}\Xi$ in \MainCref{prop:randomized-diagonal-main}.
In the symmetric specialization $\tilde{\truncR}=S$, the implicit inverse factor reduces to
\begin{equation}\label{eq:symmetric-matrix-free-factor}
 S^{-1}\tilde K\tilde{S}^{1/2}
 =\tilde K^{-\t}\tilde{S}^{-1/2}.
\end{equation}

With $S=(\tilde{\truncR}+\tilde{\truncR}^{\t})/2$, we obtain
\begin{equation*}
 \tilde{\truncR}^{-1}S\tilde{\truncR}^{-\t}
 =\frac12\left(\tilde{\truncR}^{-1}
                       +\tilde{\truncR}^{-\t}\right).
\end{equation*}
Diagonal similarity leaves the diagonal of the inverse unchanged.
Therefore the matrix in \eqref{eq:implicit-inverse-factorization} has diagonal $\diagvec(\occupation)$.
Applying $\expectation[\Xi\Xi^{\t}]=hI$ to \eqref{eq:randomized-diagonal-estimator} gives the unbiasedness in \MainCref{prop:randomized-diagonal-main}.

For every $j$, $h\widehat d_j/\occupation_{j,j}$ has a chi-square distribution with $h$ degrees of freedom.
The standard chi-square tail bound and a union bound give the concentration guarantee in \MainCref{prop:randomized-diagonal-main}.
Increasing $h$ adds right-hand sides and retains the scaling and approximate Cholesky factorization.

\subsubsection{Lanczos application of the matrix square root}
\label{sec:lanczos-square-root}

To construct the estimator, we must apply $\tilde{S}^{1/2}$ to Gaussian probes, but forming this matrix function would destroy sparsity.
Lanczos instead approximates the action using only products with the symmetric positive-definite matrix $\tilde{S}$ of the form
\begin{equation}\label{eq:preconditioned-matvec}
 v\longmapsto\tilde{S}v
 =\tilde K^{-1}S\tilde K^{-\t}v.
\end{equation}
We compute each product using two sparse triangular solves and one sparse multiplication by $S$.

For one probe $z$, let $v_0=0$, $\beta_0=0$, and $v_1=z/\|z\|_2$.
The $\ell$-step Lanczos recurrence is
\begin{equation}\label{eq:lanczos-recurrence}
\begin{aligned}
 w_t&=\tilde{S}v_t-\beta_{t-1}v_{t-1},\\
 \alpha_t&=v_t^{\t}w_t,\\
 w_t&\leftarrow w_t-\alpha_tv_t,\\
 \beta_t&=\|w_t\|_2,
 &v_{t+1}&=w_t/\beta_t,
 \qquad t=1,\ldots,\ell.
\end{aligned}
\end{equation}
In finite precision, we reorthogonalize the Lanczos vectors when needed.
Let $V_\ell=[v_1,\ldots,v_\ell]$ and let $T_\ell$ be the symmetric tridiagonal matrix with diagonal $\alpha_t$ and off-diagonal $\beta_t$.
For $f(x)=x^{1/2}$ in the general construction and $f(x)=x^{-1/2}$ in the symmetric specialization, the Lanczos approximation is
\begin{equation}\label{eq:lanczos-matrix-function}
 f(\tilde{S})z
 \approx \|z\|_2V_\ell f(T_\ell)e_1.
\end{equation}
We use a dense eigendecomposition to evaluate the small matrix function $f(T_\ell)$.
The columns of $\Xi$ may be processed independently or together with block Lanczos to share the sparse operations.

If the spectrum of $\tilde{S}$ lies in $[a,b]\subset(0,\infty)$, the Lanczos error satisfies the best-polynomial-approximation bound
\begin{equation}\label{eq:lanczos-matrix-function-error}
 \left\|f(\tilde{S})z
  -\|z\|_2V_\ell f(T_\ell)e_1\right\|_2
 \leq 2\|z\|_2
 \min_{p\in\Pi_{\ell-1}}
 \max_{x\in[a,b]}|f(x)-p(x)|.
\end{equation}
When the approximate Cholesky factor is effective, the spectrum of $\tilde{S}$ is clustered near one.
In the implementation, we compare the relative change between approximations at successive checkpoints and cap the number of Lanczos steps.

\subsection{Pruning implementations}
\label{sec:shedding-algorithms}

We use the single-state residence-time losses from \MainCref{sec:state-shedding} to choose which unoccupied states to remove.
In the three routines below, we protect $P=\operatorname{supp}(\currentdistribution)$ and reuse the available batched solves for the current states.
In \cref{alg:exact-shedding}, we evaluate the identity in \MainCref{lem:exact-cut-time}.
In \cref{alg:symmetric-shedding}, we estimate the same losses with the sparse randomized construction in \cref{sec:sparse-inverse-diagonal}.
In \cref{alg:entry-shedding}, we apply a cheaper scoring in \eqref{eq:expected-visit-score}.

\paragraph{Expected-visits heuristic}
The optional expected-visits score uses a single occupation solve to rank states by the number of jumps into them before exit. The residence-time loss benchmark in \MainCref{fig:reversible-laplacian}(e) uses the randomized estimator.
The expected number of jumps into $j$ from other states is
\begin{equation}\label{eq:expected-visit-score}
 (\truncR)_{j,j}(\currentdistribution^{\t}\occupation)_j
 -\currentdistribution_j.
\end{equation}
Here $(\currentdistribution^{\t}\occupation)_j$ is the expected time spent in $j$, and each visit lasts on average $1/(\truncR)_{j,j}$.
We subtract the trajectories that begin at $j$.

For $j\notin\operatorname{supp}(\currentdistribution)$, the exact loss in \MainEqref{eq:exact-cut-time} can be written as
\begin{equation}\label{eq:visits-exact-relation}
 \frac{(\currentdistribution^{\t}\occupation)_j
       (\occupation\mathbf1)_j}
      {\occupation_{j,j}}
 =\bigl((\truncR)_{j,j}
        (\currentdistribution^{\t}\occupation)_j\bigr)
  \frac{(\occupation\mathbf1)_j}
       {(\truncR)_{j,j}\occupation_{j,j}}.
\end{equation}
In the heuristic, we retain the first factor and omit the expected-duration correction in the second factor.
We therefore favor states receiving little traffic, but we can underrate a rarely entered state followed by a long remaining lifetime.

\begin{algorithm}[H]
\caption{State removal using exact residence-time losses}
\label{alg:exact-shedding}
\begin{algorithmic}[1]
\REQUIRE Truncated rate matrix $\truncR$, current distribution $\currentdistribution$, protected set $P$, removal count $k$
\STATE Solve $\truncR^{\t}u=\currentdistribution$ and $\truncR q=\mathbf1$.
\STATE Obtain $d=\diagvec(\truncR^{-1})$ from the current factorization, or by the Woodbury update \eqref{eq:woodbury-inverse-diagonal} when a retained base is available.
\FOR{each $j\notin P$}
  \STATE $\cutloss_j\leftarrow u_jq_j/d_j$.
\ENDFOR
\RETURN the $k$ eligible states with smallest $\cutloss_j$.
\end{algorithmic}
\end{algorithm}

\begin{algorithm}[H]
\caption{State removal using randomized residence-time loss estimates}
\label{alg:symmetric-shedding}
\begin{algorithmic}[1]
\REQUIRE Truncated rate matrix $\truncR$, $\currentdistribution$, protected set $P$, probes $h$, Lanczos depth $\ell$, removal count $k$
\STATE Solve $\truncR^{\t}u=\currentdistribution$, $\truncR q=\mathbf1$, and
       $\truncR^{\t}r=\mathbf1$.
\STATE Form $D=\Diag(\sqrt{r_j/q_j})$,
       $\tilde{\truncR}=D\truncR D^{-1}$, and
       $S=(\tilde{\truncR}+\tilde{\truncR}^{\t})/2$.
\STATE Compute $S\approx\tilde K\tilde K^{\t}$ and use
       $\tilde{S}=\tilde K^{-1}S\tilde K^{-\t}$.
\STATE Draw $\Xi\in\mathbb R^{|\subnetwork|\times h}$ with independent
       standard Gaussian entries.
\STATE Use $\ell$-step block Lanczos to approximate
       $W=\tilde{S}^{1/2}\Xi$ via \eqref{eq:lanczos-matrix-function}.
\STATE Solve $\tilde{\truncR}Y=\tilde K W$.
\STATE $\widehat d_j\leftarrow h^{-1}\|Y_{j,:}\|_2^2$, $j\notin P$.
\STATE $\widehat{\cutloss}_j\leftarrow u_jq_j/\widehat d_j$, $j\notin P$.
\RETURN the $k$ eligible states with smallest $\widehat{\cutloss}_j$.
\end{algorithmic}
\end{algorithm}

For a reversible chain, use the symmetric matrix $H=\Pi^{1/2}\truncR\Pi^{-1/2}$ from \eqref{eq:reversible-truncated-generator} in place of $\tilde{\truncR}$ and $S$.
The two systems with $H$ and right-hand sides $\Pi^{-1/2}\currentdistribution$ and $\Pi^{1/2}\mathbf1$ give $\Pi^{-1/2}u$ and $\Pi^{1/2}q$, respectively.
For the probes, \eqref{eq:symmetric-matrix-free-factor} replaces the matrix action and solve by Lanczos applied to $\tilde S^{-1/2}\Xi$ followed by a triangular solve with $\tilde K^{\t}$.
In the reversible benchmark, we apply AC(2) to $\Pi^{1/2}H\Pi^{1/2}=\Pi\truncR$, which is symmetric with nonnegative row sums $\Pi\truncR\mathbf1$.
We reuse this factor for the two preconditioned CG solves and for the Lanczos and triangular solves used to process the probes.
In the general nonreversible construction, one can apply approximate Cholesky to $WSW$ with $W=\Diag(\sqrt{q_jr_j})$. Its row sums are $(q+r)/2$, and scaling the factor by $W^{-1}$ gives a factor for $S$.
\MainCref{fig:reversible-laplacian}(e) times the reversible specialization.

\begin{algorithm}[H]
\caption{Expected-visit pruning}
\label{alg:entry-shedding}
\begin{algorithmic}[1]
\REQUIRE Truncated rate matrix $\truncR$, $\currentdistribution$, protected set $P$, removal count $k$
\STATE Solve $\truncR^{\t}u=\currentdistribution$.
\STATE $\visitscore_j\leftarrow(\truncR)_{j,j}u_j-\currentdistribution_j$, $j\notin P$.
\RETURN the $k$ eligible states with smallest $\visitscore_j$.
\end{algorithmic}
\end{algorithm}

\FloatBarrier

\subsection{Factor reuse}
\label{sec:factor-reuse}

Consecutive subnetworks often share many states, and the form of the overlap determines which factors we can reuse.
If only a few state indices change, we use a low-rank correction to the previous factorization.
If the subnetworks have the same size and share their leading blocks, we retain the factors of those blocks and refactor the rest.

\paragraph{Changes confined to a few indices}
Let $\truncR_b$ be the last matrix we factored from scratch, and write the current matrix in the same ordering as $\truncR_r=R^{(r)}=\truncR_b+\Delta$.
Suppose that only $k$ state indices change, and let $E\in\mathbb R^{n\times k}$ select those indices.
The matrix $\Delta$ is zero outside the corresponding rows and columns, so
\begin{equation}\label{eq:changed-index-factorization}
 \Delta
 =EE^{\t}\Delta+(I-EE^{\t})\Delta EE^{\t}
 =\underbrace{\begin{bmatrix}E&(I-EE^{\t})\Delta E\end{bmatrix}}_{P}
  \underbrace{\begin{bmatrix}E^{\t}\Delta\\E^{\t}\end{bmatrix}}_{Q^{\t}}.
\end{equation}
Thus $\truncR_r=\truncR_b+PQ^{\t}$ with update rank $p\leq2k$.

Set $Z_b=\truncR_b^{-1}$ and form
\begin{equation}
 K=Z_bP,\qquad B=Q^{\t}Z_b,\qquad G=I+Q^{\t}K.
\end{equation}
The Woodbury formula then gives
\begin{equation}\label{eq:woodbury-factor-reuse}
 Z_r=\truncR_r^{-1}=Z_b-KG^{-1}B,
 \qquad
 Z_rF=Z_bF-KG^{-1}Q^{\t}Z_bF.
\end{equation}
The retained factors of $\truncR_b$ give the solves of size $n$, and we factor the $p\times p$ matrix $G$ for the correction.
With dense factors, setup costs $O(n^2p+np^2+p^3)$, and applying the correction to $h$ right-hand sides costs $O(n^2h+nph+p^2h)$.
A complete rebuild costs $O(n^3)$.
During successive sweeps, we track all state indices changed since the last full factorization.
We rebuild if the subnetwork size changes, more than 64 indices have changed, or the reduced Woodbury system is singular or fails a conditioning check.
The check requires $\kappa_{\mathrm{Skeel}}(G^{\t})\,\epsilon_{\mathrm{mach}}\leq 10^{-8}$ for the reduced system formed for the transposed solve, where $\kappa_{\mathrm{Skeel}}(A)=\lVert |A^{-1}|\,|A|\rVert_\infty$ and $\epsilon_{\mathrm{mach}}$ is machine epsilon.
In floating-point arithmetic, computing exit rates as row sums can lose relative accuracy when exit rates are much smaller than the internal rates. Subtraction-free elimination can use the boundary rates supplied separately~\cite{GrassmannTaksarHeyman1985}.

The same correction gives the inverse diagonal required for exact pruning:
\begin{equation}\label{eq:woodbury-inverse-diagonal}
 \diagvec(Z_r)=\diagvec(Z_b)-\diagvec(KG^{-1}B).
\end{equation}
We compute and cache $\diagvec(Z_b)$ by solving with batches of identity columns and retaining the diagonal entries.
For each update, we evaluate only the diagonal of the correction.
With sparse symmetric factors, Takahashi selected inversion is an alternative for computing the base diagonal~\cite{LinYangMezaLuYingE2011}.
Some entrance states may remain occupied in the next sweep.
For the $d_c$ persistent entrances, let $E_c$ be their selector and cache
\begin{equation}
 \mathcal Y_b=E_c^{\t}Z_b,\qquad
 \mathcal W_b=E_c^{\t}Z_b^2.
\end{equation}
Applying \eqref{eq:woodbury-factor-reuse} to $Z_b$ and $Z_b^2$ gives
\begin{equation}\label{eq:cached-current-state-update}
\begin{aligned}
 C&=\mathcal Y_bPG^{-1},&
 \mathcal Y_r&=\mathcal Y_b-CB,\\
 D&=Q^{\t}Z_b^2,&
 H&=\mathcal W_b-CD,&
 \mathcal W_r&=H-(HPG^{-1})B.
\end{aligned}
\end{equation}
The resulting matrices are the transposes of the two solution blocks in \eqref{eq:current-state-block-solves}.
New entrance states still require fresh solves.
The update is most useful when the number of persistent entrances exceeds the update rank.

\paragraph{Unchanged block prefix}
\label{sec:block-factorization}
Suppose that blocks $1,\ldots,j_r-1$ and the couplings between them are unchanged in the level ordering.
These leading blocks form the \emph{prefix}. The \emph{suffix} consists of blocks $j_r$ through the last level of the current subnetwork.
With $A$ the prefix matrix and $D$ the suffix matrix, write
\begin{equation}
 \truncR_r=
 \begin{bmatrix}A&B\\C&D\end{bmatrix},
 \qquad
 \begin{bmatrix}A&B\\C&D\end{bmatrix}
 =
 \begin{bmatrix}I&0\\CA^{-1}&I\end{bmatrix}
 \begin{bmatrix}A&B\\0&S\end{bmatrix},
 \qquad S=D-CA^{-1}B.
\end{equation}
We retain the factorization of the prefix matrix $A$ and use it to compute the interface term $A^{-1}B$.
We resume block elimination at the suffix Schur complement $S$ and use the resulting factors for forward and backward substitution.
For a block-tridiagonal matrix, this is precisely the recurrence
\begin{equation}
 S_1=R_{1,1},\qquad
 S_{j+1}=R_{j+1,j+1}-R_{j+1,j}S_j^{-1}R_{j,j+1};
\end{equation}
all Schur complements before the first changed level are retained verbatim.

For level sizes $n_1,\ldots,n_{N_{\mathrm{lev}}}$, a complete factorization costs
\begin{equation}\label{eq:block-regime-cost}
 O\!\left(\sum_{j=1}^{N_{\mathrm{lev}}}n_j^3
 +\sum_{j=1}^{N_{\mathrm{lev}}-1}(n_j^2n_{j+1}+n_jn_{j+1}^2)\right).
\end{equation}
Let $w=\max_j n_j$ and $N_{j_r}=\sum_{j=j_r}^{N_{\mathrm{lev}}}n_j$.
Refactoring the suffix costs $O(N_{j_r}w^2)$.
A solve with $h$ right-hand sides costs $O(hnw)$.
If the prefix ordering changes, we set $j_r=1$ and rebuild.

\subsection{Reversible systems}
\label{sec:reversible-computation}
\label{sec:reversible-factors}

For a reversible chain, we use diagonal similarity to replace the nonsymmetric local systems by symmetric positive-definite systems.
Let $\Pi=\Diag(\pi_{\subnetwork})$ for a positive stationary measure $\pi$.
Let $H$ denote the grounded symmetric Laplacian, so that
\begin{equation}\label{eq:reversible-truncated-generator}
 \truncR=\Pi^{-1/2}H\Pi^{1/2}.
\end{equation}
Consequently,
\begin{equation}\label{eq:reversible-shifted-resolvent}
 (sI+\truncR)^{-1}
 =\Pi^{-1/2}(sI+H)^{-1}\Pi^{1/2},
 \qquad
 (sI+\truncR^{\t})^{-1}
 =\Pi^{1/2}(sI+H)^{-1}\Pi^{-1/2}.
\end{equation}

Suppose that $H=CC^{\t}$ and let $\Delta=\Diag(C_{1,1},\ldots,C_{n,n})$.
The unscaled factors induced by the Cholesky factorization are
\begin{equation}
 \rawL=\Pi^{-1/2}C\Delta^{-1}\Pi^{1/2},
 \qquad
 \rawU=\Pi^{-1/2}\Delta C^{\t}\Pi^{1/2}.
\end{equation}
The opposite diagonal scalings in \MainEqref{eq:factor-chain-rate-matrices} give $\factorL$ and $\factorU$ without changing their product.

For a reversible chain, we therefore use a symmetric positive-definite occupation solve.
For small subnetworks, an eigendecomposition of $H$ is also an option for evaluating the matrix exponential in \MainEqref{eq:conditional-exit-time-distribution} at several times.
The resolvent matrix $sI+H$ remains symmetric and is positive definite for nonnegative real $s$.
We use the first identity for row-oriented trajectory formulas and the second for the local resolvent solve in \MainCref{sec:laplace-reconstruction}.
Without a supplied reversible measure, the computation proceeds directly with the original truncated rate matrix.

\section{Experimental details and additional results}
\label{sec:supplementary-experiments}

The main-text scaling measurements were run on a single CPU node on the Perlmutter cluster (AMD EPYC 7763); serial measurements use one OpenMP and one BLAS thread, and the parallel study uses up to 64 OpenMP threads.

\subsection{Experimental setup and error measures}
\label{sec:numerical-error-measures}

For observable--time pairs $\alpha\in\mathcal A$, we compare $\widehat g_\alpha$ and $g_\alpha$ by
\begin{equation}\label{eq:numerical-error-measures}
 D_\infty=\max_{\alpha\in\mathcal A}|\widehat g_\alpha-g_\alpha|,
 \qquad
 D_2=\left(
 \frac{\sum_{\alpha\in\mathcal A}(\widehat g_\alpha-g_\alpha)^2}
 {\sum_{\alpha\in\mathcal A}g_\alpha^2}
 \right)^{1/2}.
\end{equation}
When both curves are empirical means, we also use
\begin{equation}\label{eq:standardized-rms-difference}
 Z_2=\left(
 \frac{1}{|\mathcal A|}
 \sum_{\alpha\in\mathcal A}
 \frac{(\widehat g_\alpha-g_\alpha)^2}
 {\operatorname{se}(\widehat g_\alpha)^2+\operatorname{se}(g_\alpha)^2}
 \right)^{1/2},
\end{equation}
where $\operatorname{se}$ denotes the Monte Carlo standard error.
A value $Z_2\approx1$ means that the observed differences have the scale expected from sampling error.

\begin{table}[htbp]
\caption{Numerical experiments. $C$ is the subnetwork capacity, $N$ the number of sweeps, and $\Nq$ the number of quadrature nodes.}
\label{tab:experiment-setup}
\centering
\small
\setlength{\tabcolsep}{3.0pt}
\begin{tabular}{@{}llll@{}}
\toprule
Problem & Samples & Sweep parameters & Reference calculation \\
\midrule
Oregonator mean-time & 1000 trajectories & $C=120$, seed 42 & 2000 SSA trajectories \\
Toggle mean-time & 50 trajectories & $C=600$ & 50 SSA trajectories \\
Michaelis--Menten kinetics & 60 walkers & $C=60$, $N=30$, $\Nq=24$ & matrix exponential \\
DNA committor validation & 5 initial basins & 6 sweeps, 500--6000 states & SSA \\
Talbot inversion & 120 states & $\Nq=4,\ldots,32$ & matrix exponential \\
Oregonator resolvent & $2\times10^5$ paths & 1316 states; 32--1312 entrances & direct solves \\
Oregonator factors & 100--8000 states & dense / block tridiagonal & serial slopes \\
Residence-time loss & 512--9,500 states & dense update / sparse AC(2) & dense rebuild \\
DNA committor functions & 10,250 states & block tridiagonal  & matrix exponential \\
RNA duplex simulation & 50 trajectories & dense update  & 250 SSA trajectories \\
\bottomrule
\end{tabular}
\end{table}

For the Oregonator, we start from $(500,1000,2000)$ and evaluate both ensembles at 601 observation times on $[0,1.5]$.
For Michaelis--Menten, the baseline rates are $(k_+,k_-,k_c)=(0.01,0.1,0.1)$, with $E_{\mathrm{tot}}=10$ and initial state $(S_{\mathrm{tot}},10,0,0)$. The marginal and rate-scaling tests use $S_{\mathrm{tot}}=50$. All three tests use the horizon $t=10$. The reference calculations enumerate the reachable states and apply the matrix exponential to the initial distribution.
Each rate-scaling timing point uses 5,000 SSA trajectories.
The rate-scaling sweep uses the same trajectory count and takes the full binding class at the current product count. The population-scaling reconstruction uses $C=60$, 50,000 walkers, $N=100$, and $\Nq=24$.
For the reversible graph, we initialize at the state maximizing the corresponding committor and grow the first subnetwork to 500 states by adding exterior neighbors in order of stationary weight.
At each handoff, we carry the full distribution of exits into the next sweep. We keep every exit destination and retain old states in descending order of stationary weight up to the 6,000-state target.
We use a 14-node Talbot rule to reconstruct the distribution after six sweeps. We then take its inner product with each committor without renormalizing.
The reconstructed distribution retains at least $99.87\%$ of the probability at $t=10^{-5}$ s. We compare the means with the SSA reference over $10^{-12}\leq t\leq10^{-5}$ s.

\subsection{Biologically derived reaction networks}
\label{sec:biological-reaction-networks}

We have presented simulations of Michaelis--Menten kinetics in the main text to promote ease of interpretation.
However, we also tested the method on two more complicated biochemical networks from Cao, Terebus, and Liang \cite{CaoTerebusLiang2016}.
The first is a low-copy-number MAPK cascade, and the second is the phage-$\lambda$ lysogeny--lysis switch.
We describe each system briefly and then treat it as a chemical reaction network with mass-action or guarded propensities.

\begin{table}[htbp]
\caption{Published biochemical networks used for supplementary validation.}
\label{tab:biological-networks}
\centering
\small
\setlength{\tabcolsep}{4pt}
\begin{tabular}{@{}lllll@{}}
\toprule
Network & Species & Reactions & Initial state & Reference calculation \\
\midrule
MAPK cascade & 16 & 35 & $(0,1,3,0,\ldots,0)$ & FSP on 144,650 states \\
Phage-$\lambda$ switch & 11 & 50 & $(21,0,0,0,1,1,1,0,0,0,0)$ & FSP on 82,071 states \\
\bottomrule
\end{tabular}
\end{table}

\paragraph{Low-copy-number MAPK cascade}
This model describes double phosphorylation of ERK by MEK and dephosphorylation by MKP3, including the transient enzyme--substrate complexes and feedback from doubly phosphorylated ERK to MEK production.
Write the state as
\[
\begin{aligned}
X={}&(M,F,K,K_Y,K_T,K_{YT},K{:}M_Y,K{:}M_T,\\
    &K_Y{:}M,K_T{:}M,K_{YT}{:}F,K_Y{:}F,K_T{:}F_Y,
      K_T{:}F_T,K{:}F_T,K{:}F_Y),
\end{aligned}
\]
where $M$ is MEK, $F$ is MKP3, and $K$ is ERK.
The 35 reaction channels have the following CRN structure:
\[
\begin{aligned}
&0 \xrightleftharpoons{} M, \qquad K_{YT}\longrightarrow K_{YT}+M,
\qquad 0\longrightarrow K,\qquad K_q\longrightarrow 0,\\
&K+M \xrightleftharpoons{} K{:}M_q \longrightarrow K_q+M,
\qquad K_q+M \xrightleftharpoons{} K_q{:}M \longrightarrow K_{YT}+M,\\
&K_{YT}+F \xrightleftharpoons{} K_{YT}{:}F \longrightarrow K_T{:}F_Y
\longrightarrow K_T+F,\\
&K_q+F \xrightleftharpoons{} K_q{:}F \longrightarrow K{:}F_q
\longrightarrow K+F,
\qquad q\in\{Y,T\}.
\end{aligned}
\]
Parallel complexes distinguish which phosphorylation site is modified first.
Association propensities are bimolecular and all other propensities are first or zeroth order; the channel rates are those in the original model \cite{CaoTerebusLiang2016}.
We initialize at $X_0=(0,1,3,0,\ldots,0)$.
For the absorbing target $X_*=(0,1,0,0,0,2,0,\ldots,0)$, FSP gives
$\Pr\{T_{X_*}\leq10\}=6.018\times10^{-9}$, within $0.5\%$ of the published value $6.047\times10^{-9}$.
For the transient validation at $t=2000$, the reconstruction uses $C=300$, 2,000 walkers, $N=80$, and $\Nq=24$. Its maximum pointwise difference from FSP across the four ERK marginals is $2.14\times10^{-2}$.

\paragraph{Phage-$\lambda$ regulatory switch}
The switch is controlled by competing CI and Cro repressors that bind three operator sites and regulate one another's production.
Let
\[
X=(C_I,C_R,O_1,O_2,O_3,R_1,R_2,R_3,D_1,D_2,D_3),
\qquad O_i+R_i+D_i=1,\quad i=1,2,3,
\]
where $R_i$ and $D_i$ denote operator $i$ bound by CI and Cro, respectively.
The 50 channels reduce to four CRN families:
\[
\begin{aligned}
&0\xrightarrow{\ k_I(X)\ }C_I,\qquad
0\xrightarrow{\ k_R(X)\ }C_R,\\
&C_I\xrightarrow{0.0026\alpha}0,\qquad
C_R\xrightarrow{0.0025}0,\\
&C_I+O_i\xrightarrow{0.021}R_i,\qquad
C_R+O_i\xrightarrow{0.021}D_i,\\
&R_i\xrightarrow{d^I_i(X)}C_I+O_i,\qquad
D_i\xrightarrow{d^R_i(X)}C_R+O_i,\qquad i=1,2,3.
\end{aligned}
\]
The synthesis propensities are $k_I=0.0069$ in configurations $(O_3,O_2)$ and $(O_3,D_2)$, $k_I=0.069$ in $(O_3,R_2)$, and $k_R=0.0929$ in $(O_1,O_2)$; they vanish in all other configurations.
The dissociation propensities $d^I_i$ and $d^R_i$ are first order in the occupied site, with the neighboring-site-dependent constants tabulated in the original 50-reaction model \cite{CaoTerebusLiang2016}.
Thus the biological description becomes an ordinary finite-reaction CTMC with state-dependent propensities.

We start from the lysogenic state in \cref{tab:biological-networks} and reconstruct the distribution at $t=1000$.
The published parameter set uses $\alpha=1$.
We also use $\alpha=0.6$, which makes CI degradation slower and the lytic event rarer.
The lytic set is defined by total CI count at most 5 and total Cro count at least 4.
For $\alpha=1$, FSP gives probability $3.650\times10^{-3}$ at $t=1000$; for $\alpha=0.6$, it gives $1.936\times10^{-4}$.
The maximum error among the four displayed CI and Cro marginals is $7.3\times10^{-4}$ in the published regime and $4.9\times10^{-4}$ in the rarer regime.
In the rarer regime, the sweep estimate also has lower empirical variance and lower wall time than SSA across the measured walker counts, as shown in \cref{fig:phage-lambda}.

\begin{figure}[htbp]
\centering
\includegraphics[width=0.99\textwidth]{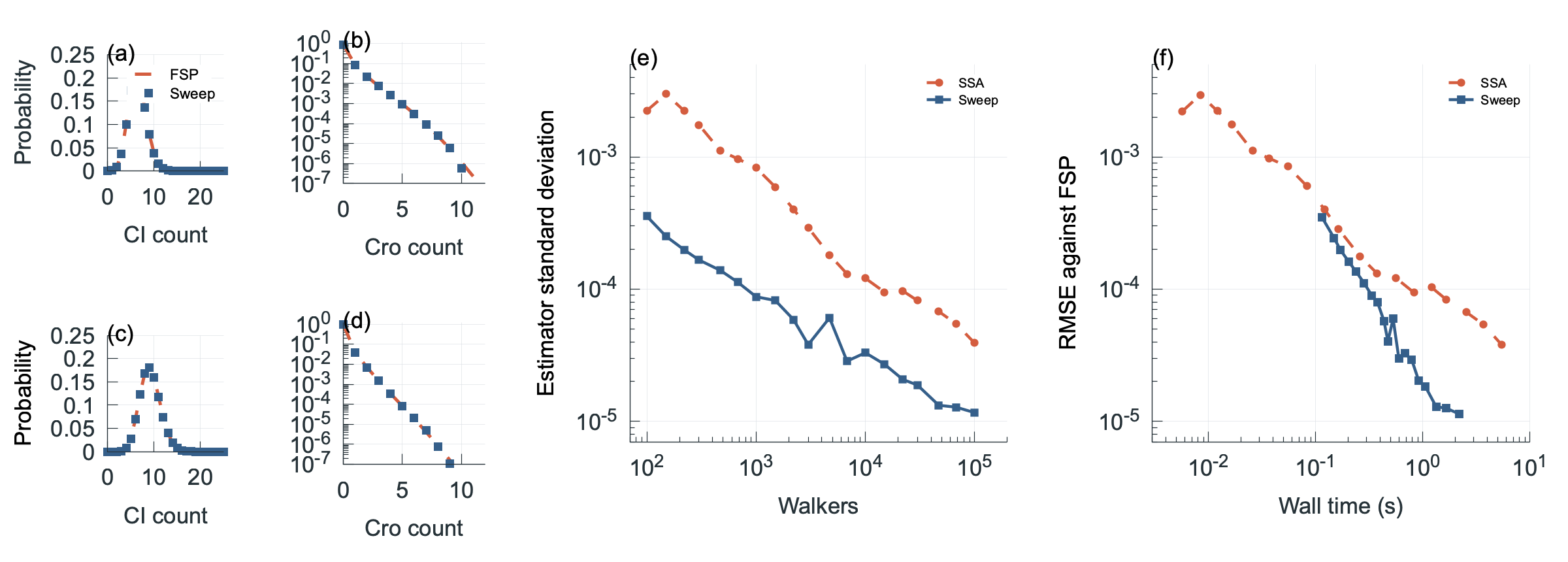}
\caption{Validation and estimator efficiency for the phage-$\lambda$ switch.
\Bullet{ab} Total CI and Cro marginals for the published parameter set.
\Bullet{cd} The same marginals after reducing the CI degradation rate by a factor of $0.6$.
Dashed curves are FSP references and markers are sweep reconstructions from 100,000 walkers with $C=2{,}000$, $N=25$, and $\Nq=14$.
\Bullet{e} Empirical standard deviation of the estimated lytic probability in the rarer regime.
\Bullet{f} Root-mean-square error against FSP versus wall time for the same estimates. Panels (ef) use $m=100,150,220,300,470,680$ and the same values multiplied by 10 and 100, plus 100,000 walkers.}
\label{fig:phage-lambda}
\end{figure}

\subsection{Additional scaling results}
\label{sec:factor-reuse-experiment}

For the Oregonator block factorizations, the level is $\lfloor(X+Y+Z)/2\rfloor$, which changes by at most one in each reaction.
The walker-sharing benchmark in \MainCref{fig:oregonator-summary}(d) uses $C=120$ and a limit of 12 sweeps, with no physical-time cutoff.
Panel (e) uses $s=10^4$. Its error is $|\widehat G-G|/|G|$, where $G$ is the direct exit-time transform averaged over the benchmark entrance population. The figure reports the mean and a 95\% interval based on the standard error across repeats.
For each capacity in $\{60,120,240,360,480,600\}$, the reuse experiment starts from $(500,1000,2000)$ and performs 1,000 sweeps.
We compare recomputing every block factor with retaining the unchanged prefix and refactoring the suffix.
Both calculations use the same subnetworks and solves, and each reported time is the median of three runs with the same random seed.
Prefix reuse gives a $1.50$-fold reduction at capacity 600 in \cref{fig:computational-scaling}(a).
Panel (b) attributes the reduction to factorization, whose time is more than halved.
Subnetwork construction sets the remaining cost floor.
Panel (c) compares fresh solutions of \eqref{eq:current-state-block-solves} with exact updates after a rank-two change in the final block of a 600-state, 20-block matrix.
When all $d$ entrance states persist from the preceding sweep, updating becomes consistently faster at $d=16$ and reaches a factor of $3.57$ at $d=128$.

\begin{figure}[htbp]
\centering
\includegraphics[width=0.9\textwidth]{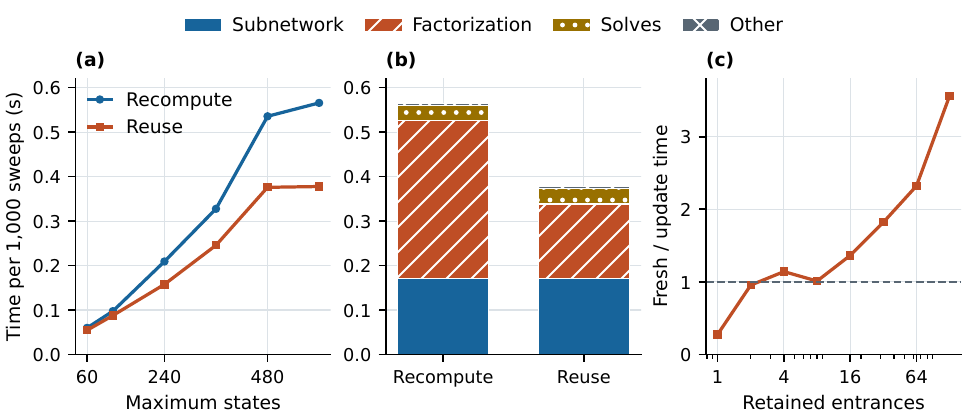}
\caption{Measured effects of retaining previous computations.
\Bullet{a} Total time for 1000 Oregonator sweeps when every block factor is recomputed and when only the suffix beginning with the first changed block is recomputed.
\Bullet{b} The same capacity-600 runs separated into subnetwork construction, block factorization, the two solves used to compute exit probabilities and conditional sweep durations, and all remaining work.
\Bullet{c} Fresh solutions of \eqref{eq:current-state-block-solves} compared with updating the previous current-state solutions after a rank-two matrix change.
Values above one mean that updating is faster.
We report medians of three runs with seed 42 in panels (a) and (b).
Each timing sample in panel (c) is an average of 20 calculations, and each point is the median of 31 samples.}
\label{fig:computational-scaling}
\end{figure}

\paragraph{Scaling of residence-time loss evaluation}
\label{sec:cut-time-scaling}

Panel (e) of \MainCref{fig:reversible-laplacian} uses nested neighborhoods of the 10,250-state DNA folding graph including 512--9,500 states.
The dense baseline rebuilds a Cholesky factor and inverse diagonal.
The low-rank updates retain the Cholesky factor and update the inverse actions and inverse diagonal for the changes induced by populations of one and 30 walkers.
Each low-rank timing starts with a precomputed base factor and inverse diagonal and measures one update. We time the fresh rebuild separately.
The sparse calculation reuses one AC(2) factor for two conjugate-gradient solves and 80 Gaussian probes, with at most 32 Lanczos steps per probe.
The tolerance $10^{-2}$ applies to the relative change in the Lanczos approximation at successive checkpoints and to the relative residual in each preconditioned conjugate-gradient solve.
These stopping criteria control the numerical iterations. Accuracy of the estimated residence-time losses also depends on the sampling error of the probes.
The dense rebuild and low-rank update runs are serial. We report mean wall times over the changed subnetworks for these runs and median wall times for AC(2) with one and 64 OpenMP threads.

\subsection{Additional validation results}

\subsubsection*{Laplace inversion}
\label{sec:laplace-inversion-experiment}

The test in \cref{fig:talbot-vs-fsp} inverts the resolvent of a single 120-state rate matrix generated from an Erd\H{o}s--R\'enyi graph with edge probability $0.08$ and seed 12345. 
The initial distribution is a point mass at the first state. 
The rapid decay of error with increasing contour nodes is clear.
Fourteen Talbot nodes keep the $D_\infty$ inversion error below $10^{-8}$ over $10^{-2}\leq t\leq 10$.

\begin{figure}[htbp]
\centering
\includegraphics[width=0.8\textwidth]{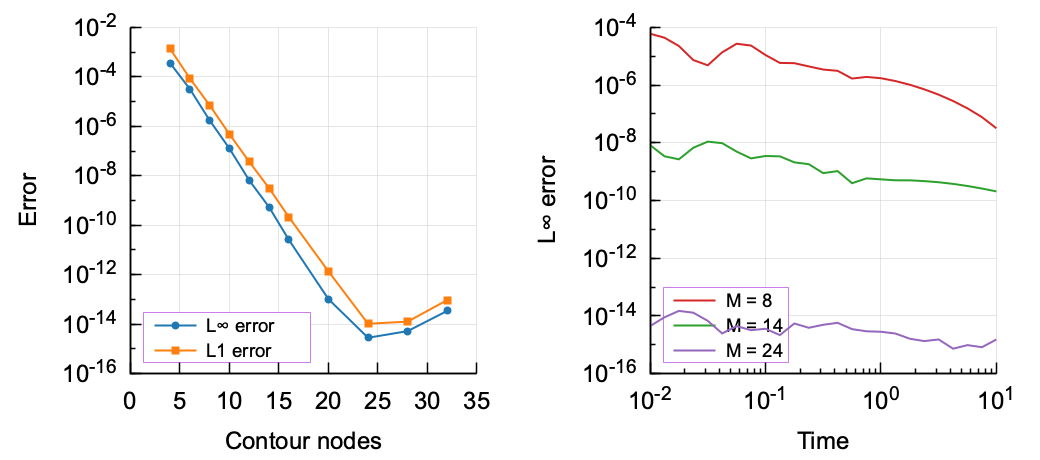}
\caption{Talbot inversion against a matrix-exponential reference for a 120-state rate matrix.
\Bullet{a} Error versus contour nodes at $t=1$.
\Bullet{b} $D_\infty$ error versus time.}
\label{fig:talbot-vs-fsp}
\end{figure}

\FloatBarrier
\subsubsection*{Nucleic acid secondary structure kinetics}
\label{sec:five-basin-reversible-experiment}
\label{sec:rna-details}
For our results in \MainCref{sec:reversible-laplacian}, we simulated a number of different reversible CTMCs.
We focused on nucleic acid secondary structure kinetics, for which a number of reversible Markov chain rate functions have been proposed.
\begin{itemize}
  \item Panels (a-d): The five committor functions and DNA system were taken from System~2 of \cite{Fornace2025} (for a random 28 nt DNA sequence with 10,250 possible states, Kawasaki rate function \cite{Schaeffer2015-stochastic}, \texttt{dna04} parameters and \texttt{nostacking} ensemble in NUPACK 4.0.1 \cite{Fornace2026-nupack}, and default conditions).
  \item Panel (e): We use the same DNA folding graph as in panels (a-d).
  As in the first subnetwork of the committor validation, we begin at the state with the largest basin 1 committor.
  At each step, we add the state with the highest stationary weight among the neighbors of the current subnetwork that lie outside it.
  Stopping at each target size gives nested starting subnetworks.
  The AC(2) timings use these subnetworks directly. For the dense timings, we start from the same subnetworks and use the state replacements generated by sweeps with one or 30 walkers.
  \item Panel (f): CTMCs for secondary structure folding kinetics were constructed by random generation of RNA duplexes.
  For simplicity, the Kawasaki rate function \cite{Schaeffer2015-stochastic} with unimolecular and bimolecular rate prefactors set to 1 $s^{-1}$ at concentration 1 $\mu$M was used, in conjunction with the \texttt{rna06} model (\texttt{stacking} ensemble) by extension of the NUPACK C++ codebase \cite{Fornace2026-nupack}.
  Trajectories were started from the duplex state after a warmup phase of 5000 SSA steps.
  Means over 50 trajectories per setting were used to benchmark the speeds of the sweeping calculations; 250 trajectories were used for SSA calculations.
  The baseline in panel (f) is standard SSA, labeled \texttt{ssa-medium} in the RNA benchmark data.
  Each plotted ratio divides the mean throughput of dense sweeping by the mean throughput of this SSA baseline at the same strand length and walker count.
\end{itemize}
For full detail, \cref{fig:reversible-laplacian-full} extends the comparison to all five initial basins.

\begin{figure}[htbp]
\centering
\includegraphics[width=0.8\textwidth]{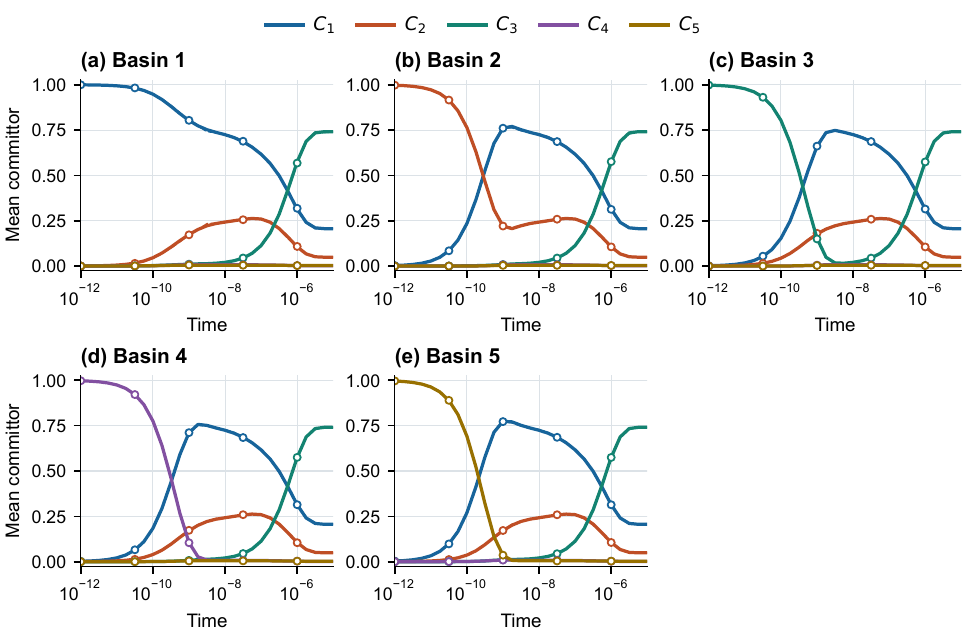}
\caption{Mean committor values over time for initial states in basins 1--5. Solid curves show the Laplace reconstruction from subnetwork sweeps. Dashed curves with open circles show the SSA references.}
\label{fig:reversible-laplacian-full}
\end{figure}

\FloatBarrier
\subsubsection*{Toggle-switch trajectories}
\label{sec:toggle-trajectories}

The benchmark uses the mutual-repression architecture of the genetic toggle switch~\cite{GardnerCantorCollins2000}. In our model, the production channels are $\emptyset\to U$ and $\emptyset\to V$ with rates $a(V)$ and $a(U)$, where $a(z)=4+80/(1+(z/20)^3)$. The degradation channels $U\to\emptyset$ and $V\to\emptyset$ have rates $(12/11)U$ and $V$. We start at $(U_0,V_0)=(17,1)$.
The process spends long intervals in either the $U$-dominant or $V$-dominant basin and switches through rare fluctuations.
Individual SSA paths therefore contain many reaction events despite few basin changes.
In \cref{fig:toggle-trajectories}, we compare 50 SSA and 50 mean-time sweep trajectories through $t=500$.
One SSA trajectory and three sweep trajectories reach the $V$-dominant basin.
SSA records $4.35\times10^6$ reaction transitions.
The sweeps record $3.73\times10^4$ subnetwork exits.

\begin{figure}[htbp]
\centering
\includegraphics[width=0.98\textwidth]{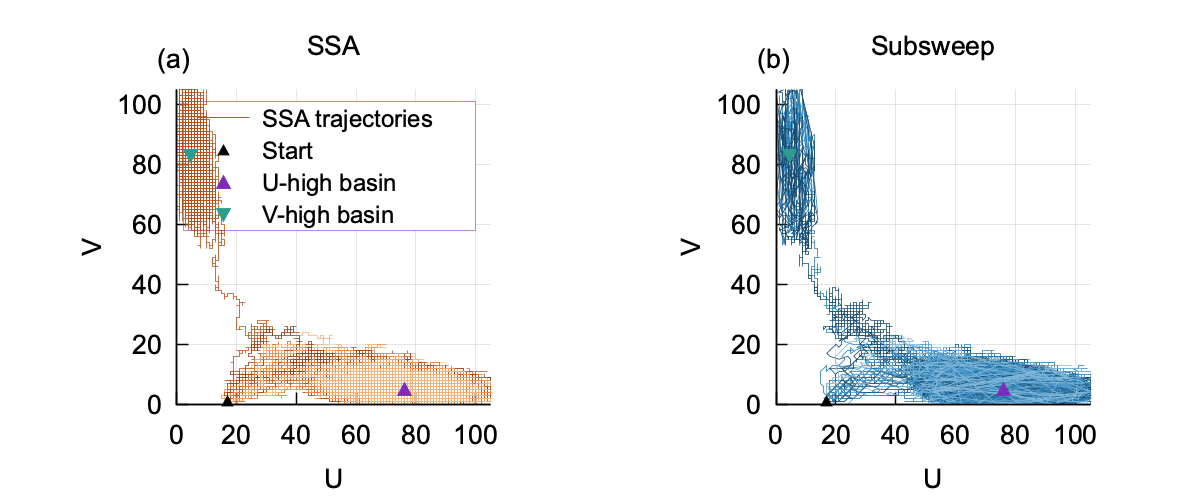}
\caption{High-barrier toggle-switch trajectories from SSA and mean-time sweeps.}
\label{fig:toggle-trajectories}
\end{figure}

\FloatBarrier
\section{Details on AI usage}
\label{sec:ai-review-corrections}

All mathematical theory, algorithms, software, and numerical experiments in this study were developed by the authors.
After completing an initial draft of the manuscript, the authors used Google Gemini 4 Argon and Anthropic Claude Opus 5.5 for pre-submission technical auditing, literature and notation checks, and interactive prose revision:
\begin{itemize}
    \item \textbf{Proof and algorithm auditing:}
    An AI-assisted review of the draft identified edge cases and implicit hypotheses in the presentation of LU chain
    sampling and Laplace reconstruction.
    In particular, in \MainCref{sec:factor-sampling} and \cref{alg:two-stage-factor-sweep,alg:factor-path-transform}, we made explicit the restriction of the downward LU pass when entries of $\rawU\mathbf1$ vanish and showed that the diagonal-scaling invariance of \MainEqref{eq:factor-path-weight} permits evaluation with unscaled shifted factors; in \MainCref{thm:mean-time-hitting}, \MainCref{thm:laplace-composition}, and \MainCref{sec:laplace-reconstruction}, we clarified the subnetwork-selection conditioning, the total elapsed time carried by the Laplace recursion \MainEqref{eq:density-transform-recursion}, and the scope of the missing-mass identity \MainEqref{eq:laplace-mean-bias}.
    \item \textbf{Editorial and consistency revision:} AI assistance was also used to cross-check notation and experimental parameter tables between the main text and supplement, organize \cref{tab:notation}, and iteratively refine wording,
    headings, and figure captions for clarity.
\end{itemize}
The authors verified the mathematical and factual accuracy of all revisions and take full responsibility for the manuscript.

\fi

\end{document}